\documentclass[10pt]{amsart}

\usepackage[utf8]{inputenc}
\usepackage[T1]{fontenc}
\usepackage[a4paper, margin=2.7cm]{geometry}
\usepackage{amsmath, amsthm, amsfonts, amssymb}
\usepackage{mathrsfs}
\usepackage[colorlinks=true,linkcolor=blue,citecolor=blue,urlcolor=blue,breaklinks]{hyperref}
\usepackage{url}

\newcommand{\norm}[1]{\left\Vert#1\right\Vert}

\DeclareMathOperator{\Res}{Res}
\DeclareMathOperator{\ord}{ord}

\newcommand{\R}{{\mathbb R}}
\newcommand{\C}{{\mathbb C}}
\newcommand{\N}{{\mathbb N}}
\newcommand{\Z}{{\mathbb Z}}
\newcommand{\Q}{{\mathbb Q}}

\theoremstyle{plain}
\newtheorem{theorem}{Theorem}[section]
\newtheorem{proposition}[theorem]{Proposition}
\newtheorem{lemma}[theorem]{Lemma}
\newtheorem{corollary}[theorem]{Corollary}

\theoremstyle{definition}
\newtheorem{definition}[theorem]{Definition}

\newtheorem{remark}[theorem]{Remark}

\numberwithin{equation}{section}
\begin{document}

\title[Summation formulae for convolutions of sums of squares and divisor functions]{Truncated summation formulae and lattice points for Dirichlet convolutions of sums of squares and divisor functions}

\author{Antonio Pulido Iniesta}
\address{Departamento de Matem\'aticas, Universidad Aut\'onoma de Madrid, 28049 Madrid, Spain}
\email{antonio.pulidoi@estudiante.uam.es}


\begin{abstract}
We study the lattice point problem associated with Dirichlet convolutions of the functions $r_{k}(n)$, the number of representations of $n$ as a sum of $k$ squares, and the divisor function $d(n)$; for instance, $\sum_{n\le x}(r_{2}\ast r_{3})(n)$ counts the integer points satisfying $(x_{1}^{2}+x_{2}^{2})(y_{1}^{2}+y_{2}^{2}+y_{3}^{2})\le x$. First, we prove a general truncated summation formula of Voronoi type for these sums. When some $r_{i}$ with $i\ge 3$ is involved, the corresponding functional equation is not balanced and the results of Chandrasekharan--Narasimhan and Friedlander--Iwaniec do not apply; we express the dual integrals as Meijer $G$-functions and evaluate them explicitly, and we treat the sphere problem as an example. Second, combining mean values on the critical line with the Dirichlet hyperbola method and Jarn\'ik's mean square estimates, we obtain asymptotic formulae whose error term is smaller than every non-constant main term. For example, we obtain the exponent $1117/1402\approx 0.7967$ for $r_{2}\ast r_{3}$ and $r_{3}\ast d$, the exponent $5/4$ for $r_{4}\ast r_{3}$, and the optimal error term $O(x^{i/2-1})$ for convolutions of $r_{i}$, $i\ge 5$, with factors $r_{j}$, $j\le i-3$, and $d$.
\end{abstract}

\maketitle

\tableofcontents

\section{Introduction}\label{sec:1}

In \cite[Chapter~3]{ivic1985riemann}, the truncated summation formula for the divisor function $d(n)$ is obtained from Perron's formula, the functional equation of $\zeta^{2}(s)$ and estimates for exponential integrals. Reading that argument, we asked ourselves how we could generalize this method by reducing it only to the essential ingredients: a Dirichlet series with coefficients growing like a power of $n$, a functional equation for the meromorphic extension of this function and a suitable order of growth on vertical segments, which depends strongly on having the functional equation in order to apply afterwards the Phragmén--Lindelöf principle in the remaining strip. On the other hand, we would like the partial sum of the coefficients of the series to have a geometric meaning, that is, to represent a lattice point problem on some variety. To this end, we consider the Dirichlet convolution of functions $r_{k}(n)$ and the divisor function $d(n)$, $a(n)=r_{i_{1}}\ast \cdots \ast r_{i_{k}}\ast d_{2j}(n)$, whose partial sums with $n\le x$ correspond to lattice point problems. Indeed, the Dirichlet convolution is associated with the variety given by the product of the respective equations. For example, $r_{2}\ast r_{3}(n)$ counts the number of points with integer coordinates satisfying $(x_{1}^{2}+x_{2}^{2})(y_{1}^{2}+y_{2}^{2}+y_{3}^{2})=n$. Moreover, $a(n)$ grows like a power of $n$ and, if we define $F(s)=\sum_{n=1}^{\infty}a(n)n^{-s}$, then $F$ satisfies a functional equation, as we will see in Section~\ref{sec:2}.

Summation formulae of this type for general Dirichlet series satisfying a functional equation with gamma factors go back to Chandrasekharan and Narasimhan \cite{chandrasekharan_narasimhan1962,chandrasekharan_narasimhan1963}, who considered functional equations of the form $\Delta(s)\varphi(s)=\Delta(\delta-s)\psi(\delta-s)$, with the same gamma factor $\Delta(s)$ on both sides, and obtained, among other results, identities for Riesz means and an approximate functional equation for this class. More recently, Friedlander and Iwaniec \cite{friedlander_iwaniec2005} established a truncated summation formula of Voronoi type for Dirichlet series with coefficients $a(n), b(n)\ll n^{\varepsilon}$ satisfying a functional equation of the form $A(1-s)=w\gamma(s)B(s)$, with a gamma factor of integral weight. It is important to notice that, as soon as some $r_{i}$ with $i\ge 3$ appears in $a(n)$, neither of these frameworks applies to our problem: the coefficients $a(n)$ grow like a power of $n$, $F(s)$ has several poles and its functional equation \eqref{eq:2.1} relates $F(s)$ to a different Dirichlet series $G(1-s)$, with different gamma factors on each side (see Remark~\ref{rem:2.9}). Our first result, Theorem~\ref{thm:2.2}, is a truncated summation formula in this unbalanced setting, in which the dual integrals are Meijer $G$-functions (Remark~\ref{rem:2.3}). In Theorem~\ref{thm:2.8} we evaluate them explicitly, which gives a truncated summation formula with an explicit dual sum, and in Subsection~\ref{sub:2.7} we illustrate the method with the sphere problem.

Several particular cases of our problem have been studied before. Since $r_{2}=4(1\ast\chi_{4})$, the convolutions $r_{2}\ast\cdots\ast r_{2}$ are, up to a power of $4$, the coefficients of the powers of the Dedekind zeta function of $\Q(i)$, that is, they correspond to the Piltz divisor problem in the Gaussian integers studied by Lelechenko \cite{lelechenko2018}; the powers $\zeta^{2j}$ correspond to the classical Piltz divisor problem (see \cite[Chapter~13]{ivic1985riemann}); and the powers of $Z_{i}$, $i\ge 3$, are the divisor problems related to the Epstein zeta function studied by Sankaranarayanan \cite{sankaranarayanan1995}, Lü, Wu and Zhai \cite{lu_wu_zhai2012} and Sono \cite{sono2013}. We compare our results with these in Remark~\ref{rem:4.7}.

The rest of the paper is organized as follows. In Section~\ref{sec:2} we prove the truncated summation formula. In Section~\ref{sec:3} we prove, by means of an approximate functional equation, the mean square estimates on the critical line that we need for each factor $\zeta^{2}$ and $Z_{i}$. In Section~\ref{sec:4} we combine them with Perron's formula to obtain asymptotic formulae for all the convolutions of $d$, $r_{2}$, $r_{3}$ and $r_{4}$ (Corollary~\ref{cor:4.5}). Finally, in Section~\ref{sec:5} we improve these exponents, whenever a factor $r_{i}$ with $i\ge 3$ appears and the $r_{i}$ of maximal index appears only once, by means of the Dirichlet hyperbola method and the mean square estimates of Jarník for the errors of the corresponding lattice point problems (Theorems~\ref{thm:5.9} and \ref{thm:5.15}). In particular, we obtain the optimal error term when a factor $r_{i}$ with $i\ge 5$ appears together with factors $r_{j}$ with $j\le i-3$ and $d$.

\section{A general truncated summation formula}\label{sec:2}

\subsection{Analytic preliminaries}\label{sub:2.1}

Let $Z_{i}(s)=\sum_{n=1}^{\infty}r_{i}(n)n^{-s}$ and $F(s)=\sum_{n=1}^{\infty}a(n)n^{-s}=\prod_{l=1}^{k}Z_{i_{l}}^{a_{l}}(s)\zeta^{2j}(s)$ with $k\ge 0$, $a_{l}\ge 1$, $j\in \N$ and $2\le i_{1}<i_{2}<\cdots <i_{k}$, where we assume that $(k,j)\ne(0,0)$, so that $F$ is not constant (if $k=0$, the product is empty and $F(s)=\zeta^{2j}(s)$). Using that $r_{i}(n)\ll n^{i/2-1+\varepsilon}$, it follows that $Z_{i}(s)$ defines a meromorphic function on the complex plane with a unique simple pole at $s=i/2$ with residue $\frac{\pi^{i/2}}{\Gamma(i/2)}$. Moreover, it satisfies a functional equation of the form $\pi^{-s}\Gamma(s)Z_{i}(s)=\pi^{s-i/2}\Gamma(i/2-s)Z_{i}(i/2-s)$. Next, we are going to define a large number of variables that we will use at different moments throughout the whole argument. Let $I=\sum_{l=1}^{k}a_{l}i_{l}$, $D=\sum_{l=1}^{k}a_{l}$, $m=2D+2j$ (which we will call the degree of $F(s)$), $\mu=I/2-D$, $C=4^{D}$, $\Tilde{Z}_{i}(s)=Z_{i}(s+i/2-1)$ and $G(s)=\prod_{l=1}^{k}\Tilde{Z}_{i_{l}}^{a_{l}}(s)\zeta^{2j}(s)$. Note that $G(s)$ defines a holomorphic function on the whole complex plane except at $s=1$, where it has a pole, and that the Dirichlet series defining it converges absolutely in $\Re(s)>1$. In this way, combining all the functional equations of the functions involved, we obtain that:
\begin{equation}\label{eq:2.1}
    \Delta_{1}(s)F(s)=\pi^{D-I/2}\Delta_{2}(1-s)G(1-s),
\end{equation}
where
\begin{equation}\label{eq:2.2}
    \Delta_{1}(s)=\pi^{-(D+j)s}\Gamma(s/2)^{2j}\Gamma(s)^{D} \quad \text{and} \quad \Delta_{2}(s)=\pi^{-(D+j)s}\Gamma(s/2)^{2j}\prod_{l=1}^{k}\Gamma(s+i_{l}/2-1)^{a_{l}}.
\end{equation}
Note that the functional equation is only symmetric, that is, the Gamma factors are only centred at the same point when $i_{l}=2$ for all $l$ or $k=0$, in which cases we obtain $\Delta_{1}(s)=\Delta_{2}(s)$, $\pi^{D-I/2}=1$ and $G(s)=F(s)$, or if $j=0$ and $i_{1}=\cdots=i_{k}=i\ne 2$, where we would obtain a functional equation centred around $i/2$. In any other case, the Gamma factors will not, in general, be centred at the same point and we will have some asymmetry.

On the other hand, it is worth noting that $|Z_{i}(\sigma+iT)|\ll T^{\mu_{i}(\sigma)+\varepsilon}$, where $\mu_{i}(\sigma)=\max(0,i/2-\sigma,i/2-2\sigma)$, and $|\zeta(\sigma+iT)|\ll T^{\mu_{0}(\sigma)+\varepsilon}$ with $\mu_{0}(\sigma)=\max(0,(1-\sigma)/2,1/2-\sigma)$. The functions $\mu_{i}$ are convex functions, so on bounded intervals they attain their maximum at one of the endpoints; this will be crucial later in order to bound the horizontal integrals after moving the region of integration. In short, we obtain that $|F(\sigma+iT)|\ll T^{\mu(\sigma)+\varepsilon}$ with $\mu(\sigma)=\sum_{l=1}^{k}a_{l}\mu_{i_{l}}(\sigma)+2j\mu_{0}(\sigma)$, which is also convex.

With all these ingredients we can now start the proof. We are going to apply Perron's lemma following the notation of \cite[(A.10)]{ivic1985riemann}. To this end, we take $a=i_{k}/2$ if $k\ge 1$ and $a=1$ if $k=0$, $b=a+\frac{1}{\log x}$ ($x^{b}\asymp x^{a})$, $u=1-a$, $\alpha=\ord_{s=a}F(s)$, that is, $\alpha=a_{k}+2j\,\delta_{i_{k},2}$ if $k\ge 1$ and $\alpha=2j$ if $k=0$, $\Phi(x)=x^{\varepsilon}$ and $T=2\pi ((N+1/2)xC^{-1})^{1/m}$ with $1\ll N\ll x^{A}$ for some $A>0$. In this way, we have that:
\begin{equation}\label{eq:2.3}
    \sideset{}{'}\sum_{n\le x}a(n)=(2\pi i)^{-1}\int_{b-iT}^{b+iT}F(s)x^{s}s^{-1}ds+O(x^{a+\varepsilon}T^{-1})+O(x^{a-1+\varepsilon}).
\end{equation}
Let $c>0$ and let us move the contour to the segment $-c\pm iT$. To this end, we bound the horizontal integrals as follows:
\[\int_{-c}^{b}|F(\sigma+iT)|x^{\sigma}T^{-1}d\sigma \ll \max_{\sigma \in [-c,b]}f(\sigma), \quad \text{with $f(\sigma)=T^{\mu(\sigma)-1+\varepsilon}x^{\sigma}$.}\]
Now, since $\log f(\sigma)=(\mu(\sigma)-1+\varepsilon)\log T+\sigma \log x$ is a convex function of $\sigma$ because $\mu(\sigma)$ is, it follows that $\max_{\sigma \in [-c,b]}f(\sigma)=\max(f(-c),f(b))\le f(-c)+f(b)$. Since $\mu(b)=0$ and $\mu(-c)=I/2+j+mc$, we obtain that:
\[\int_{-c\pm iT}^{b\pm iT}F(s)x^{s}s^{-1}ds=O(T^{I/2+mc+j-1+\varepsilon}x^{-c})+O(x^{a+\varepsilon}T^{-1}).\]
Therefore, if we denote by $\rho$ the poles of $F(s)x^{s}s^{-1}$ in $\Re(s)\ge -c$ (that is, $s=i_{l}/2$, $s=1$ if $j\ge 1$, and $s=0$), then:
\begin{equation}\label{eq:2.4}
\begin{aligned}
    \sideset{}{'}\sum_{n\le x}a(n)-\sum_{\rho}\Res_{s=\rho}\big(F(s)x^{s}s^{-1}\big)=(2\pi i)^{-1}\int_{-c-iT}^{-c+iT}F(s)x^{s}s^{-1}ds&\\
    +O(T^{-1}x^{a+\varepsilon})+O(x^{a-1+\varepsilon})+O(T^{I/2+mc+j-1}x^{-c+\varepsilon}).
\end{aligned}
\end{equation}
Applying the functional equation \eqref{eq:2.1} and, since on $\Re(s)=-c$ we have $\Re(1-s)=1+c>1$, so that the series of $G(1-s)=\sum_{n\ge 1}b(n)n^{s-1}$ converges absolutely and we can take it out of the integral, \eqref{eq:2.4} becomes:
\begin{equation}\label{eq:2.5}
\begin{aligned}
    \sideset{}{'}\sum_{n\le x}a(n)-\sum_{\rho}\Res_{s=\rho}\big(F(s)x^{s}s^{-1}\big)=(2\pi i)^{-1}\sum_{n=1}^{\infty}b(n)n^{-1}
    \int_{-c-iT}^{-c+iT}\Tilde{\Delta}(s)(nx)^{s}s^{-1}ds&\\
    +O(T^{-1}x^{a+\varepsilon})+O(x^{a-1+\varepsilon})+O(T^{I/2+mc+j-1}x^{-c+\varepsilon}),
\end{aligned}
\end{equation}
with
\begin{equation}\label{eq:2.6}
    \Tilde{\Delta}(s)=\pi^{D-I/2}\pi^{(D+j)(2s-1)}\frac{\prod_{l=1}^{k}\Gamma(i_{l}/2-s)^{a_{l}}\Gamma\Big(\frac{1-s}{2}\Big)^{2j}}{\Gamma(s)^{D}\Gamma(s/2)^{2j}}
\end{equation}
and
\begin{equation}\label{eq:2.7}
    b(n)=(r_{i_{1}}(n)n^{1-i_{1}/2})^{\ast a_{1}}\ast \cdots \ast (r_{i_{k}}(n)n^{1-i_{k}/2})^{\ast a_{k}}\ast d_{2j}(n),
\end{equation}
where $f^{\ast a}$ denotes the Dirichlet convolution of $f$ with itself $a$ times. Finally, let us observe that, since $r_{i}(n)\ll n^{i/2-1+\varepsilon}$ for all $i\ge 2$, we have $b(n)\ll n^{\varepsilon}$, a fact that we will use repeatedly.

\subsection{Asymptotic behaviour of $\Tilde{\Delta}(s)$}\label{sub:2.2}

In order to be able to apply the same arguments as in \cite[Chapter~3]{ivic1985riemann}, we need to know the behaviour of $\Tilde{\Delta}(\sigma+it)$ as $t\to\infty$.

\begin{lemma}\label{lem:2.1}
Let $s=\sigma+it$ with $\sigma$ in a bounded interval and $t\ge t_{0}>0$. Then:
\begin{equation}\label{eq:2.8}
    \Tilde{\Delta}(\sigma+it)=\pi^{-\mu}t^{\mu}\Big(\frac{(2\pi)^{m}}{Ct^{m}}\Big)^{s-1/2}e^{i(mt+\pi(j-\mu)/2)}\big(1+O(t^{-1})\big).
\end{equation}
In particular, $|\Tilde{\Delta}(\sigma+it)|\asymp t^{m(1/2-\sigma)+\mu}$. Moreover, by the symmetry of the $\Gamma$ function, we have $\Tilde{\Delta}(\overline{s})=\overline{\Tilde{\Delta}(s)}$, which gives us the asymptotic behaviour for $t\le -t_{0}$.
\end{lemma}

\begin{proof}
Stirling's formula tells us that, for bounded $\sigma$ and $t\to\infty$, we have:
\[\Gamma(\sigma\pm it)=\sqrt{2\pi}\,t^{\sigma-1/2}e^{-\pi t/2}e^{\pm i(t\log t-t+\frac{\pi}{2}(\sigma-\frac{1}{2}))}\big(1+O(t^{-1})\big).\]
Applying it to each quotient we obtain that:
\[\frac{\Gamma(i_{l}/2-s)}{\Gamma(s)}=t^{i_{l}/2-2\sigma}e^{-i(2t\log t-2t+\frac{\pi}{2}(\frac{i_{l}}{2}-1))}\big(1+O(t^{-1})\big),\]
\[\frac{\Gamma\big(\frac{1-s}{2}\big)}{\Gamma\big(\frac{s}{2}\big)}=\Big(\frac{t}{2}\Big)^{1/2-\sigma}e^{-i(t\log\frac{t}{2}-t-\frac{\pi}{4})}\big(1+O(t^{-1})\big).\]
Multiplying, the modulus is:\[\pi^{D-I/2}\pi^{m(\sigma-1/2)}2^{-j(1-2\sigma)}t^{I/2+j-m\sigma}=\pi^{-\mu}(2\pi)^{m(\sigma-1/2)}C^{1/2-\sigma}t^{m(1/2-\sigma)+\mu},\]where we have used that $I/2+j=m/2+\mu$. On the other hand, the part of the phase depending on $t$ is:
\[mt\log\pi-2Dt\log t+2Dt-2jt\log\frac{t}{2}+2jt=-mt\log\frac{t}{2\pi}-t\log C+mt,\]
while the constant part of the phase is $-\frac{\pi}{2}\sum_{l=1}^{k}a_{l}\big(\frac{i_{l}}{2}-1\big)+\frac{j\pi}{2}=\frac{\pi}{2}(j-\mu)$. Finally, putting everything together and observing that $\big(\frac{(2\pi)^{m}}{Ct^{m}}\big)^{it}=e^{-it(m\log\frac{t}{2\pi}+\log C)}$, we obtain \eqref{eq:2.8}.
\end{proof}

Using Lemma \ref{lem:2.1} and writing $s^{-1}=-it^{-1}(1+O(t^{-1}))$, it follows that, for $s=\sigma+it$ with $t\ge t_{0}$, the integrand of \eqref{eq:2.5} is:
\begin{equation}\label{eq:2.9}
    \Tilde{\Delta}(s)(nx)^{s}s^{-1}=-i\,\psi_{n,\sigma}(t)e^{i\varphi_{n}(t)}\big(1+O(t^{-1})\big),
\end{equation}
with:
\[\psi_{n,\sigma}(t)=\pi^{-\mu}\Big(\frac{(2\pi)^{m}}{C}\Big)^{\sigma-1/2}(nx)^{\sigma}\,t^{m(1/2-\sigma)+\mu-1} \ \text{and} \ \varphi_{n}(t)=t\log(nx)-mt\log\frac{tC^{1/m}}{2\pi}+mt+\frac{\pi}{2}(j-\mu).\]
Differentiating, one sees that:
\begin{equation}\label{eq:2.10}
    \varphi_{n}'(t)=\log\Big(\frac{(2\pi)^{m}nx}{Ct^{m}}\Big),
\end{equation}
so that $\varphi_{n}'$ is monotonically decreasing and $\varphi_{n}$ has a unique critical point at $t_{n}=2\pi(nx/C)^{1/m}$. By the choice of $T$, we have $t_{n}>T$ if $n>N$ and $t_{n}<T$ if $n\le N$. Moreover, we have that:
\begin{equation}\label{eq:2.11}
    \varphi_{n}'(T)=\log\Big(\frac{n}{N+1/2}\Big).
\end{equation}
In what follows we will use the following two results:
\begin{itemize}
    \item Second mean value theorem for integrals: If $\psi$ is monotonic on $[\alpha,\beta]$, then $\big|\int_{\alpha}^{\beta}\psi(t)e^{i\varphi(t)}dt\big|\le 2\max(|\psi(\alpha)|,|\psi(\beta)|)\max_{\xi}\big|\int_{\alpha}^{\xi}e^{i\varphi(t)}dt\big|$, and analogously with $\int_{\xi}^{\beta}$.
    \item Stationary phase lemma: If $\varphi'$ is monotonic and $|\varphi'(t)|\ge\lambda>0$ on $[\alpha,\beta]$, then $\big|\int_{\alpha}^{\beta}e^{i\varphi(t)}dt\big|\le 4/\lambda$.
\end{itemize}

\subsection{The terms with $n>N$}\label{sub:2.3}

In this case we integrate directly over the segment $\Re(s)=-c$, $|t|\le T$. Note that, on $\Re(s)=-c$, the integrand $\Tilde{\Delta}(s)(nx)^{s}s^{-1}$ has no poles. Indeed, the poles associated with $\Gamma(i_{l}/2-s)$ are of the form $s=i_{l}/2+\nu $ with $\nu\in \N$, while, if $j\ge 1$, the poles associated with $\Gamma((1-s)/2)$ are of the form $s=1+2\nu$ with $\nu \in \N$. In turn, at $s=0$ there is no pole because $1/(s\Gamma(s)^{D}\Gamma(s/2)^{2j})$ is entire, since $D+2j\ge 1$. In any case, the possible poles of this function lie in $\Re(s)\ge 1$, far from the segment over which we are integrating. Therefore, the part of the integral with $|t|\le t_{0}$ is trivially bounded by $\ll (nx)^{-c}$ and, when summing over $n>N$, this sum contributes $\ll x^{-c}\sum_{n>N}b(n)n^{-1-c}\ll x^{-c}N^{-c+\varepsilon}$, which is negligible. On the other hand, by symmetry, it suffices to treat the case $t_{0}\le t\le T$.

The function $\psi_{n,-c}(t)\asymp (nx)^{-c}t^{I/2+j-1+mc}$ is monotonically increasing, since $I/2+j-1\ge D+j-1\ge 0$ (recall that $I/2\ge D$ and $D+j\ge 1$) and $mc>0$. Moreover, by \eqref{eq:2.10} and \eqref{eq:2.11}, $\varphi_{n}'(t)\ge\varphi_{n}'(T)=\log\big(\frac{n}{N+1/2}\big)>0$ on $[t_{0},T]$. Therefore, applying the second mean value theorem and the stationary phase lemma, it follows that:
\[\Big|\int_{t_{0}}^{T}\psi_{n,-c}(t)e^{i\varphi_{n}(t)}dt\Big|\ll \frac{\psi_{n,-c}(T)}{\log\big(\frac{n}{N+1/2}\big)}\ll \frac{(nx)^{-c}T^{I/2+j-1+mc}}{\log\big(\frac{n}{N+1/2}\big)}.\]
The error term $O(t^{-1})$ of \eqref{eq:2.9} is trivially bounded by $\ll (nx)^{-c}T^{I/2+j-1+mc}$, which, when summed over $n>N$, will give us the same bound that we are going to obtain next. Thus, the contribution of the $n>N$ to \eqref{eq:2.5} is:
\[\ll x^{-c}T^{I/2+j-1+mc}\sum_{n>N}\frac{b(n)n^{-1-c}}{\log\big(\frac{n}{N+1/2}\big)}.\]
We split into two cases. If $n>2N$, then $\log\big(\frac{n}{N+1/2}\big)\gg 1$ and, since $b(n)\ll n^{\varepsilon}$, the sum is bounded by $\sum_{n>2N}b(n)n^{-1-c}\ll N^{-c+\varepsilon}$. On the other hand, if $N<n\le 2N$, we write $n=N+k$ with $k=1,\dots,N$, so that $\log\big(\frac{n}{N+1/2}\big)=\log\big(1+\frac{k-1/2}{N+1/2}\big)\asymp\frac{k}{N}$ and the sum is $\ll N^{-1-c+\varepsilon}\sum_{k=1}^{N}\frac{N}{k}\ll N^{-c+\varepsilon}\log N$. In short, since $T^{m}\asymp Nx$, we have $x^{-c}N^{-c}T^{mc}\asymp 1$ and the contribution of the $n>N$ is:
\begin{equation}\label{eq:2.12}
    \ll x^{-c}N^{-c+\varepsilon}T^{I/2+j-1+mc}\ll T^{I/2+j-1}x^{\varepsilon}.
\end{equation}

\subsection{The terms with $n\le N$}\label{sub:2.4}

Now $t_{n}<T$, that is, the phase has a critical point inside $[-T,T]$, so we cannot apply the stationary phase lemma directly. As in \cite{ivic1985riemann}, we move the integral to a line $\Re(s)=\beta$, with $\beta$ to be chosen conveniently below. In any case, we take $\beta$ so that it does not lie exactly on a pole of $\Tilde{\Delta}(s)$. Thus, we write:
\begin{equation}\label{eq:2.13}
\begin{aligned}
    \int_{-c-iT}^{-c+iT}=\int_{\beta-i\infty}^{\beta+i\infty}-\int_{\beta+iT}^{\beta+i\infty}-\int_{\beta-i\infty}^{\beta-iT}+\int_{-c-iT}^{\beta-iT}+\int_{\beta+iT}^{-c+iT}-2\pi i\sum_{\rho'}\Res_{s=\rho'}\Big(\Tilde{\Delta}(s)(nx)^{s}s^{-1}\Big),
\end{aligned}
\end{equation}
where $\rho'$ runs over the poles of $\Tilde{\Delta}(s)(nx)^{s}s^{-1}$ with $-c<\Re(\rho')<\beta$. As we have already mentioned, observe that $s=0$ is not a pole, since $1/(s\Gamma(s)^{D}\Gamma(s/2)^{2j})$ is entire and that the poles of $\Tilde{\Delta}(s)$ are those of $\Gamma(i_{l}/2-s)$, at $s=i_{l}/2+\nu$, and, if $j\ge 1$, those of $\Gamma((1-s)/2)$, at $s=1+2\nu$, with $\nu \in\N$. In particular, all of them lie on the real axis and in $\Re(s)\ge 1$, so the sum over $\rho'$ is empty if $\beta<1$.

\emph{Choice of $\beta$.} We impose:
\begin{equation}\label{eq:2.14}
    \beta>\frac{I/2+j-1}{m}=\frac{1}{2}+\frac{\mu-1}{m},
\end{equation}
so that the exponent $m(1/2-\beta)+\mu-1$ of $\psi_{n,\beta}(t)$ is negative and $\psi_{n,\beta}$ is monotonically decreasing. This also guarantees that $\int_{\beta-i\infty}^{\beta+i\infty}$ converges (conditionally), as follows from the very bound for the tails that we carry out below. Thus, we define:
\begin{equation}\label{eq:2.15}
    I_{n}(x)=(2\pi i)^{-1}\int_{\beta-i\infty}^{\beta+i\infty}\Tilde{\Delta}(s)(nx)^{s}s^{-1}ds-\sum_{\rho'}\Res_{s=\rho'}\Big(\Tilde{\Delta}(s)(nx)^{s}s^{-1}\Big).
\end{equation}
Note that, if we take $\beta_{1}<\beta_{2}$ such that neither of them lies on a pole of $\Tilde{\Delta}(s)$ and both satisfy \eqref{eq:2.14}, then by the residue theorem the integral over the line $\beta_{1}\pm i\infty$ is equal to the integral over $\beta_{2}\pm i\infty$ minus the sum of the residues of $\Tilde{\Delta}(s)$ in $\beta_{1}<\Re(s)<\beta_{2}$. Therefore, it follows that $I_{n}(x)$ does not depend on $\beta$ as long as this parameter satisfies \eqref{eq:2.14} and does not lie on a pole of $\Tilde{\Delta}(s)$.

\emph{Vertical integrals.} We bound the one going from $\beta+iT$ to $\beta+i\infty$; the other one is analogous. By \eqref{eq:2.10} and \eqref{eq:2.11}, for $t\ge T$ we have $|\varphi_{n}'(t)|\ge|\varphi_{n}'(T)|=\log\big(\frac{N+1/2}{n}\big)>0$. Since $\psi_{n,\beta}$ is decreasing, applying the second mean value theorem and the stationary phase lemma we obtain that:
\[\Big|\int_{T}^{\infty}\psi_{n,\beta}(t)e^{i\varphi_{n}(t)}dt\Big|\ll\frac{\psi_{n,\beta}(T)}{\log\big(\frac{N+1/2}{n}\big)}\ll\frac{(nx)^{\beta}T^{m(1/2-\beta)+\mu-1}}{\log\big(\frac{N+1/2}{n}\big)}.\]
The error term $O(t^{-1})$ of \eqref{eq:2.9} gives $\ll(nx)^{\beta}\int_{T}^{\infty}t^{m(1/2-\beta)+\mu-2}dt\ll(nx)^{\beta}T^{m(1/2-\beta)+\mu-1}$, which is of the same order as the above, but without the logarithm. Summing over $n\le N$ we deduce that:
\[\sum_{n\le N}b(n)n^{-1}\Big|\int_{\beta+iT}^{\beta+i\infty}\Big|\ll x^{\beta}T^{m(1/2-\beta)+\mu-1}\sum_{n\le N}\frac{b(n)n^{\beta-1}}{\log\big(\frac{N+1/2}{n}\big)}.\]
For $n\le N/2$, the logarithm is bounded from below and the sum is $\ll N^{\beta+\varepsilon}$. If $N/2<n\le N$, we write $n=N-k$ with $0\le k<N/2$, so that $\log\big(\frac{N+1/2}{N-k}\big)=\log\big(1+\frac{k+1/2}{N-k}\big)\asymp\frac{k+1/2}{N}$ and the sum is $\ll N^{\beta-1+\varepsilon}\sum_{0\le k<N/2}\frac{N}{k+1/2}\ll N^{\beta+\varepsilon}\log N$. Since $T^{m}\asymp Nx$, we have $x^{\beta}N^{\beta}T^{-m\beta}\asymp 1$, so:
\begin{equation}\label{eq:2.16}
    \sum_{n\le N}b(n)n^{-1}\Big(\Big|\int_{\beta+iT}^{\beta+i\infty}\Big|+\Big|\int_{\beta-i\infty}^{\beta-iT}\Big|\Big)\ll T^{m/2+\mu-1}x^{\varepsilon}=T^{I/2+j-1}x^{\varepsilon}.
\end{equation}

\emph{Horizontal integrals.} For $s=\sigma\pm iT$ with $-c\le\sigma\le\beta$, we use Lemma \ref{lem:2.1} to obtain:
\[|\Tilde{\Delta}(s)(nx)^{s}s^{-1}|\ll T^{m(1/2-\sigma)+\mu-1}(nx)^{\sigma}.\]
Integrating in $\sigma$ and interchanging with the sum over $n\le N$ we have that:
\[\sum_{n\le N}b(n)n^{-1}\int_{-c}^{\beta}T^{m(1/2-\sigma)+\mu-1}(nx)^{\sigma}d\sigma\ll\int_{-c}^{\beta}T^{m/2+\mu-1}\Big(\frac{x}{T^{m}}\Big)^{\sigma}\Big(\sum_{n\le N}b(n)n^{\sigma-1}\Big)d\sigma.\]
If $\sigma\ge 0$, the inner sum is $\ll N^{\sigma+\varepsilon}$ and $(xN/T^{m})^{\sigma}\asymp 1$. If $-c\le\sigma<0$, the inner sum is $\ll N^{\varepsilon}$ and $(x/T^{m})^{\sigma}\asymp N^{|\sigma|}\le N^{c}$. In both cases, the integrand is $\ll T^{m/2+\mu-1}N^{c+\varepsilon}$, so that:
\begin{equation}\label{eq:2.17}
    \sum_{n\le N}b(n)n^{-1}\Big(\Big|\int_{-c-iT}^{\beta-iT}\Big|+\Big|\int_{\beta+iT}^{-c+iT}\Big|\Big)\ll T^{I/2+j-1}N^{c+\varepsilon}.
\end{equation}

\subsection{The truncated summation formula}\label{sub:2.5}

Combining \eqref{eq:2.5}, \eqref{eq:2.12}, \eqref{eq:2.13}, \eqref{eq:2.16} and \eqref{eq:2.17} and taking $c=\varepsilon$, we obtain the following result.

\begin{theorem}\label{thm:2.2}
Let $F(s)$, $a(n)$, $b(n)$, $\Tilde{\Delta}$, $I$, $D$, $j$, $m$, $\mu$, $C$ and $a$ be as in Subsection~\ref{sub:2.1}. Let $I_{n}(x)$ be as in \eqref{eq:2.15}, with $\beta$ satisfying \eqref{eq:2.14}. Then, for every $\varepsilon>0$, $x\ge 2$ and $1\le N\ll x^{A}$, we have that:
\begin{equation}\label{eq:2.18}
\begin{aligned}
    \sideset{}{'}\sum_{n\le x}a(n)-\sum_{\rho}\Res_{s=\rho}\big(F(s)x^{s}s^{-1}\big)=\sum_{n\le N}b(n)n^{-1}I_{n}(x)
    &+O\big(x^{a-1/m+\varepsilon}N^{-1/m}\big)\\
    &+O\big(x^{a-1+\varepsilon}\big)+O\big((Nx)^{(I/2+j-1)/m+\varepsilon}\big),
\end{aligned}
\end{equation}
where $\rho$ runs over the poles $s=i_{l}/2$ ($l=1,\dots,k$), $s=1$ (if $j\ge 1$) and $s=0$. In turn, the implied constants depend on $\varepsilon$, $A$ and on the parameters $i_{l}$, $a_{l}$ and $j$.
\end{theorem}

\begin{remark}\label{rem:2.3}
Suppose that $\mu<m/2+1$, so that we can take $\beta<1$ in \eqref{eq:2.14} and the sum over $\rho'$ in \eqref{eq:2.15} is empty. Making the change $s=2w$, applying Legendre's duplication formula to $\Gamma(i_{l}/2-2w)$ and to $\Gamma(2w)^{D}$, and writing $w\Gamma(w)=\Gamma(w+1)$ for one of the $D+2j\ge 1$ factors $\Gamma(w)$ of the denominator, all the Gamma factors in the numerator become of the form $\Gamma(b-w)$ and all those in the denominator of the form $\Gamma(1-b+w)$. Specifically, there are $m$ of each type. Grouping the powers of $2$, $\pi$ and $nx$, we obtain that:
\begin{equation}\label{eq:2.19}
    I_{n}(x)=2^{I/2}\pi^{-(I/2+j)}\,G^{m,0}_{0,2m}\left(\Big(\frac{\pi^{m}nx}{C}\Big)^{2}\,\middle|\,\begin{matrix}-\\ b_{1},\dots,b_{m};\,b_{m+1},\dots,b_{2m}\end{matrix}\right),
\end{equation}
where $G^{m,0}_{0,2m}$ is the Meijer $G$-function (see \cite[\S16.17]{nist_dlmf}). On the one hand, $b_{1},\dots,b_{m}$ are the numbers $i_{l}/4$ and $i_{l}/4+1/2$, each one repeated $a_{l}$ times, together with $1/2$ repeated $2j$ times. On the other hand, $b_{m+1},\dots,b_{2m}$ correspond to $1$ repeated $D-1+2j$ times, $1/2$ repeated $D$ times and $0$ once. Finally, note that the line $\Re(w)=\beta/2<1/2$ leaves on its right all the poles of $\Gamma(b_{h}-w)$, $1\le h\le m$, since $b_{h}\ge 1/2$ because $i_{l}\ge 2$ and that, since $p+q=2(m+n)$ in the notation of \cite[\S16.17]{nist_dlmf}, the integral over this line converges only conditionally, which is guaranteed by \eqref{eq:2.14}.
\end{remark}

\begin{remark}\label{rem:2.4}
Suppose again that $\mu<m/2+1$, so that we can take $\beta=\frac{I/2+j-1}{m}+\varepsilon<1$ for some $\varepsilon>0$ and thus reduce $I_{n}(x)$ to the corresponding integral. In that case, let us see how we can bound the sum over the $n\le N$ in order to obtain afterwards the error when approximating the partial sums of $a(n)$ by the sum of the residues of $F(s)x^{s}s^{-1}$. To this end, we must study the function $\Tilde{\Delta}(s)(nx)^{s}s^{-1}$ on $\beta \pm i\infty$, something we have already done before in certain ranges. First, for $|t|\le t_{0}$, $\Tilde{\Delta}(s)(nx)^{s}s^{-1}\ll (nx)^{\beta}$. On the other hand, if $t_{n}=2\pi (nx/C)^{1/m}$ is the critical point of $\varphi_{n}(t)$, then for $t\in [t_{0},t_{n}/2]\cup [2t_{n},+\infty)$ we have $|\varphi'_{n}(t)|\ge m\log 2\gg 1$, so applying the second mean value theorem and the stationary phase lemma we have that:
\begin{equation}\label{eq:2.20}
    \int_{t_{0}}^{t_{n}/2}\psi_{n,\beta}(t)e^{i\varphi_{n}(t)}dt+\int_{2t_{n}}^{\infty}\psi_{n,\beta}(t)e^{i\varphi_{n}(t)}dt\ll \psi_{n,\beta}(t_{0})+\psi_{n,\beta}(2t_{n})\ll (nx)^{\beta}+(nx)^{\frac{I/2+j-1}{m}}\ll (nx)^{\beta}.
\end{equation}
On the other hand, on $[t_{n}/2,2t_{n}]$, $|\varphi''_{n}(t)|=\frac{m}{t}\asymp t_{n}^{-1}$, so, using the second mean value theorem for integrals combined with van der Corput's second derivative test, we deduce that:
\begin{equation}\label{eq:2.21}
    \int_{t_{n}/2}^{2t_{n}}\psi_{n,\beta}(t)e^{i\varphi_{n}(t)}dt\ll \psi_{n,\beta}(t_{n}/2)t_{n}^{1/2}\asymp (nx)^{\frac{I/2+j-1}{m}+\frac{1}{2m}}=(nx)^{\frac{I+2j-1}{2m}}.
\end{equation}
Therefore, $I_{n}(x)\ll (nx)^{\frac{I+2j-1}{2m}}$. Consequently, the error of the sum over $n\le N$ in \eqref{eq:2.18} is $O((Nx)^{\frac{I+2j-1}{2m}+\varepsilon})$. Equating this error with $O(x^{a-1/m+\varepsilon}N^{-1/m})$, it follows that we must take $N=x^{\frac{2ma-I-2j-1}{I+2j+1}}$, obtaining a total error of $O(x^{a-\frac{2a}{I+2j+1}+\varepsilon})$. Note that, if $k\ge 1$, then $2ma-I-2j-1\ge 2Di_{k}+2ji_{k}-Di_{k}-2j-1=Di_{k}+2j(i_{k}-1)-1>0$, while, if $k=0$, then $2ma-I-2j-1=2j-1>0$. Finally, observe that the condition $\mu<m/2+1$ always holds if $i_{l}\le 4$ for all $l$ and, if some $i_{l}\ge 5$, it only holds in some cases.
\end{remark}

\subsection{Explicit evaluation of the dual integral}\label{sub:2.6}

In this subsection we compute the asymptotic behaviour of $I_{n}(x)$ and thus obtain an explicit version of Theorem \ref{thm:2.2}, in which the dual sum is a sum of sines with explicit amplitudes and frequencies, analogous to that of Friedlander and Iwaniec \cite[Theorem~1.2]{friedlander_iwaniec2005} for series with a balanced functional equation. Note that, by \eqref{eq:2.15}, $I_{n}(x)$ only depends on the product $X=nx$, so we will write $J(X):=I_{n}(x)$. We fix $\beta$ satisfying \eqref{eq:2.14} which is not a pole of $\Tilde{\Delta}(s)$, and we set
\[
\kappa=m\Big(\frac{1}{2}-\beta\Big)+\mu-1<0,\quad A_{\beta}=\pi^{-\mu}\Big(\frac{(2\pi)^{m}}{C}\Big)^{\beta-1/2},\quad \Phi(t)=-mt\log\frac{t}{2\pi}-t\log C+mt+\frac{\pi}{2}(j-\mu),
\]
and, for $X>0$, $t_{X}=2\pi(X/C)^{1/m}$, which is the critical point of the phase of \eqref{eq:2.9} (see \eqref{eq:2.10}).

We begin by proving a lemma similar to Lemma~\ref{lem:2.1}, but with the difference that we will need to know how the derivatives of the error term behave. To this end, we will need a formula for $\Tilde{\Delta}$ in a certain sector of the complex plane, in order to then apply Cauchy's inequalities to the error term. Later on, we will see that these bounds for the derivatives are needed both to integrate by parts away from the stationary point and to apply the stationary phase lemma (Lemma~\ref{lem:2.6}).

\begin{lemma}\label{lem:2.5}
There exist $t_{1}>0$ and a function $\epsilon(t)$ defined on $[t_{1},\infty)$ such that, for $t\ge t_{1}$,
\begin{equation}\label{eq:2.22}
\frac{\Tilde{\Delta}(\beta+it)}{\beta+it}=-i\,A_{\beta}\,t^{\kappa}e^{i\Phi(t)}\big(1+\epsilon(t)\big),
\qquad \epsilon^{(k)}(t)\ll_{k}t^{-1-k},\quad k \in \N.
\end{equation}
\end{lemma}

\begin{proof}
Throughout the proof, $\log$ denotes the principal branch of the logarithm on $\C\setminus(-\infty,0]$. We use Stirling's formula in the following form \cite[(5.11.1)]{dlmf_gamma}: for every $\delta>0$ there exists $c_{\delta}>0$ such that, if $|\arg w|\le\pi-\delta$ and $|w|\ge 1$, then
\begin{equation}\label{eq:2.23}
\Gamma(w)=\sqrt{2\pi}\exp\Big(\big(w-\tfrac12\big)\log w-w+R(w)\Big),\qquad |R(w)|\le c_{\delta}|w|^{-1},
\end{equation}
where $R$ is holomorphic in that region. For $R_{0}>0$ let $S_{R_{0}}=\{z\in\C:\ |\arg z|<1/2,\ |z|>R_{0}\}$.

\emph{Step 1: Stirling's formula in the directions $c\pm iz$.} Let $c\in\R$ be fixed. We claim that, if $R_{0}$ is large enough, then for $z\in S_{R_{0}}$
\begin{equation}\label{eq:2.24}
\begin{aligned}
\Gamma(c+iz)&=\sqrt{2\pi}\exp\Big(\big(c-\tfrac12+iz\big)\big(\log z+\tfrac{i\pi}{2}\big)-iz+r_{+}(z)\Big),\\
\Gamma(c-iz)&=\sqrt{2\pi}\exp\Big(\big(c-\tfrac12-iz\big)\big(\log z-\tfrac{i\pi}{2}\big)+iz+r_{-}(z)\Big),
\end{aligned}
\end{equation}
with $r_{\pm}$ holomorphic in $S_{R_{0}}$ and $r_{\pm}(z)\ll|z|^{-1}$. We prove the first identity; the second one is analogous. If $z\in S_{R_{0}}$, then $\arg(iz)=\arg z+\pi/2\in(\pi/2-1/2,\pi/2+1/2)$, and adding the real constant $c$ changes the argument by $O(|z|^{-1})$, so for $R_{0}$ large enough $w=c+iz$ satisfies $|\arg w|\le\pi/2+1=\pi-\delta$ with $\delta=\pi/2-1>0$, and $|w|\ge|z|-|c|\ge|z|/2$. Hence \eqref{eq:2.23} applies and $R(w)\ll|z|^{-1}$. Next, we write $c+iz=iz(1+u)$ with $u=c/(iz)$, so that $|u|\le 1/2$ if $|z|\ge 2|c|$. Since $\arg(iz)\in(\pi/2-1/2,\pi/2+1/2)$ and $|\arg(1+u)|\le\pi/6$, we have $\log(c+iz)=\log(iz)+\log(1+u)$, and $\log(iz)=\log z+i\pi/2$ because $\arg z+\pi/2\in(-\pi,\pi)$. Moreover, $\log(1+u)=u+O(|u|^{2})$ for $|u|\le 1/2$, and $iz\,u=c$, so
\[
\big(c-\tfrac12+iz\big)\log(1+u)=\big(c-\tfrac12+iz\big)u+O(|z|\,|u|^{2})=c+O(|z|^{-1}).
\]
Substituting all this in \eqref{eq:2.23}, the constant $c$ cancels with the $-c$ coming from $-w=-c-iz$, and we obtain the first identity of \eqref{eq:2.24}, with
\[
r_{+}(z)=R(c+iz)+\Big(c-\tfrac12\Big)\frac{c}{iz}+\Big(c-\tfrac12+iz\Big)\big(\log(1+u)-u\big),
\]
which is holomorphic in $S_{R_{0}}$ and $O(|z|^{-1})$, since $|\log(1+u)-u|\le|u|^{2}$ for $|u|\le 1/2$.

\emph{Step 2: the quotients appearing in $\Tilde{\Delta}$.} Let $s=\beta+iz$ with $z\in S_{R_{0}}$. Applying \eqref{eq:2.24} with $c=i_{l}/2-\beta$ to $\Gamma(i_{l}/2-s)$ and with $c=\beta$ to $\Gamma(s)$, and subtracting the exponents, we obtain
\[
\frac{\Gamma(i_{l}/2-s)}{\Gamma(s)}=\exp\Big(\big(\tfrac{i_{l}}{2}-2\beta\big)\log z-2iz\log z+2iz-\tfrac{i\pi}{2}\big(\tfrac{i_{l}}{2}-1\big)+O(|z|^{-1})\Big),
\]
since the terms in $i\pi/2$ give $-\frac{i\pi}{2}\big(\frac{i_{l}}{2}-\beta-\frac12-iz\big)-\frac{i\pi}{2}\big(\beta-\frac12+iz\big)=-\frac{i\pi}{2}\big(\frac{i_{l}}{2}-1\big)$. In the same way, applying \eqref{eq:2.24} with $z/2\in S_{R_{0}/2}$ instead of $z$ and with $c=(1-\beta)/2$ and $c=\beta/2$,
\[
\frac{\Gamma\big(\frac{1-s}{2}\big)}{\Gamma\big(\frac{s}{2}\big)}=\exp\Big(\big(\tfrac12-\beta\big)\log\tfrac{z}{2}-iz\log\tfrac{z}{2}+iz+\tfrac{i\pi}{4}+O(|z|^{-1})\Big).
\]
Moreover, $\pi^{D-I/2}\pi^{(D+j)(2s-1)}=\exp\big((D-\frac{I}{2}+\frac{m}{2}(2\beta-1))\log\pi+imz\log\pi\big)$ and, since $\beta+iz=iz(1+\beta/(iz))$,
\[
\frac{1}{\beta+iz}=-i\exp\Big(-\log z-\log\big(1+\tfrac{\beta}{iz}\big)\Big)=-i\exp\big(-\log z+O(|z|^{-1})\big).
\]
All the remainders $O(|z|^{-1})$ in these formulas are holomorphic in $S_{R_{0}}$. (Observe that for real $z=t$ these are exactly the expansions used in the proof of Lemma \ref{lem:2.1}.)

\emph{Step 3: putting everything together.} Multiplying the $a_{l}$ quotients of the first type, the $2j$ quotients of the second type, the power of $\pi$ and $1/s$, the exponents add up. The coefficient of $\log z$ (outside the terms containing $iz$) is $\sum_{l}a_{l}(\frac{i_{l}}{2}-2\beta)+2j(\frac12-\beta)-1=\frac{I}{2}+j-m\beta-1=\kappa$, because $\frac{I}{2}+j=\frac{m}{2}+\mu$. The real constants are $(D-\frac{I}{2}+\frac{m}{2}(2\beta-1))\log\pi-2j(\frac12-\beta)\log 2=\log\big(\pi^{-\mu}\pi^{m(\beta-1/2)}2^{2j(\beta-1/2)}\big)=\log A_{\beta}$, since $\big(\frac{(2\pi)^{m}}{C}\big)^{\beta-1/2}=\pi^{m(\beta-1/2)}2^{(m-2D)(\beta-1/2)}$ and $m-2D=2j$. The imaginary constants are $-\frac{i\pi}{2}\sum_{l}a_{l}(\frac{i_{l}}{2}-1)+2j\frac{i\pi}{4}=\frac{i\pi}{2}(j-\mu)$, apart from the factor $-i$ coming from $1/s$. Finally, the terms containing $z$ are $-2iDz\log z+2iDz-2ijz\log\frac{z}{2}+2ijz+imz\log\pi=i\big(-mz\log z+mz\log\pi+2jz\log 2+mz\big)$, which equals $i\Phi(z)-\frac{i\pi}{2}(j-\mu)$, since $-mz\log\frac{z}{2\pi}-z\log C=-mz\log z+mz\log 2\pi-2Dz\log 2$ and $m-2D=2j$. Therefore, for $z\in S_{R_{0}}$,
\begin{equation}\label{eq:2.25}
\frac{\Tilde{\Delta}(\beta+iz)}{\beta+iz}=-iA_{\beta}\,z^{\kappa}e^{i\Phi(z)}e^{\varrho(z)},
\end{equation}
where $z^{\kappa}=e^{\kappa\log z}$ is correctly defined and $\varrho$ is the sum of all the remainders, so that $\varrho$ is holomorphic in $S_{R_{0}}$ and $|\varrho(z)|\le c_{1}|z|^{-1}$ for some constant $c_{1}$ and $|z|$ sufficiently large. Note that no question of branches arises, since every factor has been written as an exponential and the identity \eqref{eq:2.25} is an identity between products of exponentials.

\emph{Step 4: the function $\epsilon$.} Let $E(z)=e^{\varrho(z)}-1$, which is holomorphic in $S_{R_{0}}$. If $|\varrho(z)|\le 1$, then $|E(z)|\le|\varrho(z)|e^{|\varrho(z)|}\le e\,c_{1}|z|^{-1}$; enlarging $R_{0}$ if necessary, this holds in the whole of $S_{R_{0}}$. In short, we define $\epsilon(t)=E(t)$ for real $t>R_{0}$, so that \eqref{eq:2.22} holds with $\epsilon(t)\ll t^{-1}$.

\emph{Step 5: the derivatives.} Let $t_{1}=2R_{0}$ and $t\ge t_{1}$. The disc $D(t,t/4)$ is contained in $S_{R_{0}}$: its points $w$ satisfy $|w|\ge 3t/4>R_{0}$. Moreover, $\Re w>3t/4>0$ and the distance from $t$ to the line through $0$ and $w$ is $t|\sin(\arg w)|\le|w-t|\le t/4$, so $|\arg w|\le\arcsin(1/4)<1/2$. On this disc, $|E(w)|\le e\,c_{1}|w|^{-1}\le\frac{4e\,c_{1}}{3}t^{-1}$. Since $E$ is holomorphic in $S_{R_{0}}$, by Cauchy's inequalities, we have
\[
|\epsilon^{(k)}(t)|=|E^{(k)}(t)|\le\frac{k!\,\sup_{D(t,t/4)}|E|}{(t/4)^{k}}\le k!\,4^{k}\,\frac{4e\,c_{1}}{3}\,t^{-1-k},
\]
that is, $\epsilon^{(k)}(t)\ll_{k}t^{-1-k}$, which completes the proof.
\end{proof}

\begin{lemma}[Stationary phase]\label{lem:2.6}
Let $h(u)=u-u\log u$. For every $a\in C^{4}(\R)$ with support in $[1/2,2]$ and every $\lambda\ge 1$ we have that
\[
\int_{\R}a(u)e^{i\lambda h(u)}\,du=\sqrt{\frac{2\pi}{\lambda}}\,e^{i(\lambda-\pi/4)}a(1)+O\Big(\lambda^{-3/2}\sum_{k=0}^{4}\norm{a^{(k)}}_{\infty}\Big),
\]
with an absolute implied constant.
\end{lemma}

\begin{proof}
We use \cite[Theorem~7.7.5]{hormander1990}, which states the following. Let $K\subset\R^{n}$ be compact, $X$ an open neighbourhood of $K$ and $k$ a positive integer. If $u\in C^{2k}_{0}(K)$, $f\in C^{3k+1}(X)$, $\Im f\ge 0$ in $X$, $\Im f(x_{0})=0$, $f'(x_{0})=0$, $\det f''(x_{0})\ne 0$ and $f'\ne 0$ in $K\setminus\{x_{0}\}$, then
\[
\Big|\int u(x)e^{i\omega f(x)}dx-e^{i\omega f(x_{0})}\Big(\det\big(\omega f''(x_{0})/2\pi i\big)\Big)^{-1/2}\sum_{j<k}\omega^{-j}L_{j}u\Big|\le C\omega^{-k}\sum_{|\alpha|\le 2k}\sup|D^{\alpha}u|,\qquad \omega>0,
\]
where $L_{j}$ is a differential operator of order at most $2j$ acting on $u$ at $x_{0}$, whose coefficients depend only on $f$, with $L_{0}u=u(x_{0})$, and $C$ depends only on $f$, $K$ and $k$. We apply it with $n=1$, $K=[1/2,2]$, $X=(1/4,4)$, $f=h$, $x_{0}=1$, $\omega=\lambda$, $u=a$ and $k=2$. Indeed, $h$ is real and $C^{\infty}$ on $(0,\infty)$, $h'(u)=-\log u$ only vanishes at $u=1$ and $h''(1)=-1\ne 0$. Since $h''(1)=-1$, we have $\big(\lambda h''(1)/2\pi i\big)^{-1/2}=\sqrt{2\pi/\lambda}\,e^{-i\pi/4}$ (with the usual determination of the square root for real symmetric matrices, $(2\pi/\omega)^{n/2}|\det f''(x_{0})|^{-1/2}e^{i\pi\operatorname{sgn}f''(x_{0})/4}$), and $h(1)=1$, so the term with $j=0$ is $\sqrt{2\pi/\lambda}\,e^{i(\lambda-\pi/4)}a(1)$. Since $h$ is fixed and $L_{1}$ is a differential operator of order at most $2$, the term with $j=1$ is
\[
\sqrt{2\pi/\lambda}\,\lambda^{-1}L_{1}a=O\Big(\lambda^{-3/2}\sum_{k\le 2}\norm{a^{(k)}}_{\infty}\Big),
\]
while the remainder of Hörmander's estimate (its right-hand side, with $k=2$) is $O(\lambda^{-2}\sum_{k\le 4}\norm{a^{(k)}}_{\infty})$, with absolute constants because $h$ and $K$ are fixed. Finally, since $\sum_{k\le 2}\norm{a^{(k)}}_{\infty}\le\sum_{k\le 4}\norm{a^{(k)}}_{\infty}$ and, as $\lambda\ge 1$, $\lambda^{-2}\le\lambda^{-3/2}$, both terms are $O(\lambda^{-3/2}\sum_{k\le 4}\norm{a^{(k)}}_{\infty})$, which gives the result.
\end{proof}

\begin{proposition}\label{prop:2.7}
For every $X\ge 1$ we have that:
\begin{equation}\label{eq:2.26}
J(X)=\mathcal{M}(X)+O_{\beta}\big(X^{\beta}\big),\qquad
\mathcal{M}(X)=\frac{2^{\mu}C^{\frac{1/2-\mu}{m}}}{\pi\sqrt{m}}\,X^{\frac{I+2j-1}{2m}}\sin\Big(2\pi m\Big(\frac{X}{C}\Big)^{1/m}+\frac{\pi}{2}(j-\mu)-\frac{\pi}{4}\Big).
\end{equation}
In particular, since $\beta$ can be taken arbitrarily close to $\frac{I/2+j-1}{m}=\frac{I+2j-1}{2m}-\frac{1}{2m}$, the term $\mathcal{M}(X)$ is the main term of $J(X)$ and the error is smaller by a factor $X^{1/(2m)-\varepsilon}$.
\end{proposition}

\begin{proof}
\emph{Step 1: reduction to $t\ge 0$.} Writing $s=\beta+it$ in \eqref{eq:2.15} and using that $\Tilde{\Delta}(\overline{s})=\overline{\Tilde{\Delta}(s)}$ (Lemma \ref{lem:2.1}) and that $X>0$, the integrand at $-t$ is the conjugate of the integrand at $t$. Moreover, the poles $\rho'$ are real and $\Tilde{\Delta}$ is real on the real axis, so the residues in \eqref{eq:2.15} are real. Thus,
\begin{equation}\label{eq:2.27}
J(X)=\frac{1}{\pi}\,\Re\int_{0}^{\infty}\frac{\Tilde{\Delta}(\beta+it)}{\beta+it}X^{\beta+it}\,dt-\sum_{\rho'}\Res_{s=\rho'}\Big(\Tilde{\Delta}(s)X^{s}s^{-1}\Big),
\end{equation}
where the integral is improper and its convergence is proved in Step 3. By definition, each $\rho'$ satisfies $\rho'<\beta$, and if $\rho'$ is a pole of order $k$, its residue is $\ll X^{\rho'}(\log X)^{k-1}\ll_{\beta}X^{\beta}$. On the other hand, since $\beta>0$ (because $\mu\ge 0$ and $m\ge 2$) and $\beta$ is not a pole, the integrand is bounded by $\ll X^{\beta}$ on $[0,t_{1}]$, so that part contributes $O(X^{\beta})$.

\emph{Step 2: the phase.} By Lemma \ref{lem:2.5}, for $t\ge t_{1}$ the integrand of \eqref{eq:2.27} is $-iA_{\beta}X^{\beta}t^{\kappa}(1+\epsilon(t))e^{i\varphi(t)}$ with $\varphi(t)=t\log X+\Phi(t)$. Differentiating, $\varphi'(t)=\log\frac{(2\pi)^{m}X}{Ct^{m}}=-m\log\frac{t}{t_{X}}$ and $\varphi''(t)=-m/t$. Moreover, since $m\log\frac{t_{X}C^{1/m}}{2\pi}=\log X$, the change $t=t_{X}u$ gives
\begin{equation}\label{eq:2.28}
\varphi(t_{X}u)=\lambda\,h(u)+\frac{\pi}{2}(j-\mu),\qquad \lambda=m\,t_{X},\quad h(u)=u-u\log u .
\end{equation}

\emph{Step 3: partition of the integral.} Enlarging $t_{1}$ if necessary, we may assume that $t_{1}\ge 1$. Suppose first that $X\ge X_{0}$, with $X_{0}$ such that $t_{X_{0}}\ge 2t_{1}$, that is, the stationary point satisfies $t_{X}\ge 2t_{1}$. The hypothesis $X\ge X_{0}$ is needed because Lemma \ref{lem:2.5} only describes the integrand for $t\ge t_{1}$, so the whole region around the stationary point that we are going to isolate, namely $[t_{X}/2,2t_{X}]$, must be contained in $[t_{1},\infty)$, which holds since $t_{X}/2\ge t_{1}$. In this way, the amplitude $a(u)$ of the integral $S_{2}$ below is defined on the whole of $[1/2,2]$, its derivatives can be bounded by means of Lemma \ref{lem:2.5}, it is a $C^{4}$ function with support in $[1/2,2]$ (the cut at $t_{1}$ does not meet it) and $\lambda=mt_{X}\ge 2mt_{1}\ge 1$, so that Lemma \ref{lem:2.6} can be applied. We fix $w\in C^{\infty}(\R)$ with $0\le w\le 1$, support in $[1/2,2]$ and $w=1$ on $[3/4,3/2]$, and we decompose $\int_{t_{1}}^{\infty}=S_{1}+S_{2}$, where $S_{1}$ carries the weight $1-w(t/t_{X})$ and $S_{2}$ the weight $w(t/t_{X})$. Note that, since $t_{1}\le t_{X}/2$, the weight $w(t/t_{X})$ vanishes near $t_{1}$.

\emph{The integral $S_{1}$ (no stationary point).} Let $G_{1}(t)=-iA_{\beta}X^{\beta}t^{\kappa}(1+\epsilon(t))(1-w(t/t_{X}))$. On the support of $G_{1}$ we have $t/t_{X}\notin(3/4,3/2)$, so $|\varphi'(t)|\ge m\log(4/3)$ and $(1/\varphi')'=m/(t\varphi'(t)^{2})\ll t^{-1}$. Moreover, $G_{1}(t)\ll X^{\beta}t^{\kappa}$ and $G_{1}'(t)\ll X^{\beta}t^{\kappa-1}$ uniformly in $X$, since $\epsilon'(t)\ll t^{-2}$ and the term with $w'$ is supported in $t\le 2t_{X}$, where $t_{X}^{-1}\le 2t^{-1}$. Integrating by parts on $[t_{1},U]$, separating the two intervals on which $G_{1}\neq 0$ (at whose interior endpoints $G_{1}$ vanishes), we get
\[
\int_{t_{1}}^{U}G_{1}(t)e^{i\varphi(t)}dt=\Big[\frac{G_{1}(t)e^{i\varphi(t)}}{i\varphi'(t)}\Big]_{t_{1}}^{U}-\frac{1}{i}\int_{t_{1}}^{U}\Big(\frac{G_{1}}{\varphi'}\Big)'(t)\,e^{i\varphi(t)}dt .
\]
The boundary term at $U$ is $\ll X^{\beta}U^{\kappa}\to 0$ as $U\to\infty$ because $\kappa<0$, and the last integrand is $\ll X^{\beta}t^{\kappa-1}$, which is integrable on $[t_{1},\infty)$. Therefore, $S_{1}$ converges (which, since in $S_{2}$ the integrand has compact support, proves the convergence of the improper integral in \eqref{eq:2.27}) and $S_{1}\ll X^{\beta}t_{1}^{\kappa}\ll X^{\beta}$.

\emph{The integral $S_{2}$ (stationary point).} By \eqref{eq:2.28},
\[
S_{2}=-iA_{\beta}X^{\beta}t_{X}^{\kappa+1}e^{\frac{i\pi}{2}(j-\mu)}\int_{\R}a(u)e^{i\lambda h(u)}du,\qquad a(u)=w(u)u^{\kappa}\big(1+\epsilon(t_{X}u)\big).
\]
For $u\in[1/2,2]$ we have $t_{X}u\ge t_{X}/2\ge t_{1}$ and $\frac{d^{k}}{du^{k}}\epsilon(t_{X}u)=t_{X}^{k}\epsilon^{(k)}(t_{X}u)\ll t_{X}^{-1}$ by Lemma \ref{lem:2.5}, so $\norm{a^{(k)}}_{\infty}\ll 1$ for $k\le 4$ uniformly in $X$, and $a(1)=1+O(t_{X}^{-1})$. By Lemma \ref{lem:2.6},
\[
S_{2}=-iA_{\beta}X^{\beta}t_{X}^{\kappa+1}\sqrt{\frac{2\pi}{mt_{X}}}\,e^{i\theta_{X}}\big(1+O(t_{X}^{-1})\big),\qquad \theta_{X}=mt_{X}+\frac{\pi}{2}(j-\mu)-\frac{\pi}{4}.
\]
Since $t_{X}^{m}=(2\pi)^{m}X/C$, we have $A_{\beta}X^{\beta}t_{X}^{\kappa+1}=\pi^{-\mu}X^{1/2}t_{X}^{\mu}$, which no longer depends on $\beta$. Therefore,
\[
S_{2}=-i\,\pi^{-\mu}\sqrt{\frac{2\pi}{m}}\,X^{1/2}t_{X}^{\mu-1/2}e^{i\theta_{X}}+O\big(X^{1/2}t_{X}^{\mu-3/2}\big).
\]

\emph{Step 4: conclusion for $X\ge X_{0}$.} Since $\Re(-ie^{i\theta})=\sin\theta$, putting the previous steps together in \eqref{eq:2.27} we obtain
\[
J(X)=\frac{\pi^{-\mu}}{\pi}\sqrt{\frac{2\pi}{m}}\,X^{1/2}t_{X}^{\mu-1/2}\sin\theta_{X}+O\big(X^{1/2}t_{X}^{\mu-3/2}\big)+O_{\beta}\big(X^{\beta}\big).
\]
Substituting $t_{X}=2\pi(X/C)^{1/m}$, the coefficient is $\pi^{-1-\mu}(2\pi/m)^{1/2}(2\pi)^{\mu-1/2}(X/C)^{(\mu-1/2)/m}X^{1/2}=\frac{2^{\mu}}{\pi\sqrt{m}}C^{\frac{1/2-\mu}{m}}X^{\frac{1}{2}+\frac{\mu-1/2}{m}}$, and $\frac{1}{2}+\frac{\mu-1/2}{m}=\frac{I+2j-1}{2m}$ because $\frac{m}{2}+\mu=\frac{I}{2}+j$. This is $\mathcal{M}(X)$. Finally, $X^{1/2}t_{X}^{\mu-3/2}\asymp X^{\frac{I+2j-3}{2m}}\ll X^{\beta}$, since $\beta>\frac{I+2j-2}{2m}$ by \eqref{eq:2.14}. This proves \eqref{eq:2.26} for $X\ge X_{0}$.

\emph{Step 5: the case $1\le X<X_{0}$.} In this case $t_{X}<t_{X_{0}}$, so the stationary point may lie in $[0,t_{1}]$ or too close to $t_{1}$, where Lemma \ref{lem:2.5} gives no information, and the argument of Step 3 cannot be applied. However, since $X$ ranges over the compact interval $[1,X_{0}]$, it suffices to prove that $J(X)=O(1)$. To obtain this estimate, we split the integral of \eqref{eq:2.27} at a fixed $t_{1}'\ge 2t_{X_{0}}$, which satisfies that $t_{1}'\ge 4t_{1}$, so Lemma \ref{lem:2.5} applies on $[t_{1}',\infty)$. On $[0,t_{1}']$, arguing as in Step 1, the integrand is $\ll X^{\beta}\le X_{0}^{\beta}=O(1)$. On $[t_{1}',\infty)$ we have $t/t_{X}\ge t_{1}'/t_{X_{0}}\ge 2$, so $|\varphi'(t)|=m\log(t/t_{X})\ge m\log 2$ and there is no stationary point. Thus, integrating by parts as we did for $S_{1}$, now with $G(t)=-iA_{\beta}X^{\beta}t^{\kappa}(1+\epsilon(t))$ and without any weight, we obtain that this part is $\ll X^{\beta}t_{1}'^{\,\kappa}=O(1)$. Finally, the residues are $\ll X^{\beta}=O(1)$ by Step 1. Therefore, $J(X)=O(1)$ and, since also $\mathcal{M}(X)\ll X^{\frac{I+2j-1}{2m}}\le X_{0}^{\frac{I+2j-1}{2m}}=O(1)$ and $X^{\beta}\ge 1$, we have $J(X)-\mathcal{M}(X)=O(1)=O(X^{\beta})$, that is, \eqref{eq:2.26} also holds in this range. Note that all the implied constants depend only on $\beta$, $w$ and the parameters of $F$ (through $t_{1}$ and $X_{0}$), so that \eqref{eq:2.26} holds for every $X\ge 1$ with an implied constant independent of $X$.
\end{proof}

\begin{theorem}[Explicit truncated summation formula]\label{thm:2.8}
With the notation of Theorem \ref{thm:2.2}, for every $\varepsilon>0$, $x\ge 2$ and $1\le N\ll x^{A}$, we have that
\begin{equation}\label{eq:2.29}
\begin{aligned}
\sideset{}{'}\sum_{n\le x}a(n)={}&\sum_{\rho}\Res_{s=\rho}\big(F(s)x^{s}s^{-1}\big)\\
&+\frac{2^{\mu}C^{\frac{1/2-\mu}{m}}}{\pi\sqrt{m}}\,x^{\frac{I+2j-1}{2m}}\sum_{n\le N}b(n)\,n^{\frac{I+2j-1}{2m}-1}\sin\Big(2\pi m\Big(\frac{nx}{C}\Big)^{1/m}+\frac{\pi}{2}(j-\mu)-\frac{\pi}{4}\Big)\\
&+O\big(x^{a-1/m+\varepsilon}N^{-1/m}\big)+O\big(x^{a-1+\varepsilon}\big)+O\big((Nx)^{(I/2+j-1)/m+\varepsilon}\big).
\end{aligned}
\end{equation}
\end{theorem}

\begin{proof}
We take $\beta=\frac{I/2+j-1}{m}+\varepsilon$ in Proposition \ref{prop:2.7} (reducing $\varepsilon$ if necessary so that $\beta$ is not a pole of $\Tilde{\Delta}$). Substituting $I_{n}(x)=J(nx)=\mathcal{M}(nx)+O((nx)^{\beta})$ in \eqref{eq:2.18}, the additional error is, since $b(n)\ll n^{\varepsilon}$ and $\beta>0$,
\[
\ll\sum_{n\le N}|b(n)|n^{-1}(nx)^{\beta}\ll x^{\beta}N^{\beta+\varepsilon}\ll(Nx)^{(I/2+j-1)/m+\varepsilon},
\]
which is of the same order as the last error term of \eqref{eq:2.18}. This concludes the proof.
\end{proof}

\begin{remark}\label{rem:2.9}
\begin{enumerate}
    \item[(i)] Bounding the sum in \eqref{eq:2.29} trivially, $\sum_{n\le N}|b(n)|n^{\frac{I+2j-1}{2m}-1}\ll N^{\frac{I+2j-1}{2m}+\varepsilon}$, we recover the bound $O((Nx)^{\frac{I+2j-1}{2m}+\varepsilon})$ of Remark \ref{rem:2.4} and, with it, the same exponents. The advantage of \eqref{eq:2.29} is that the dual sum is written explicitly, so that methods of exponential sums can be applied to it (see Remark \ref{rem:4.13}), and that it does not require the hypothesis $\mu<m/2+1$ of Remark \ref{rem:2.4}.
    \item[(ii)] When $i_{l}=2$ for all $l$, that is, $\mu=0$ and $F(s)=4^{D}\zeta(s)^{D+2j}L(s,\chi_{4})^{D}$, the frequency and the phase of \eqref{eq:2.29} coincide with those of \cite[(1.12)--(1.13)]{friedlander_iwaniec2005}: there the weight is $k=D$ (the number of odd characters), so $\ell=m-3-2k=2j-3$ and $\cos\big(\vartheta+\frac{\pi\ell}{4}\big)=\sin\big(\vartheta+\frac{\pi j}{2}-\frac{\pi}{4}\big)$. For example, for $F=Z_{2}$ ($D=1$, $j=0$, $m=2$, $C=4$), \eqref{eq:2.29} gives $\frac{x^{1/4}}{\pi}\sum_{n\le N}r_{2}(n)n^{-3/4}\cos\big(2\pi\sqrt{nx}-\frac{3\pi}{4}\big)$, which is Hardy's truncated formula, and, for $\zeta^{2}$ ($k=0$, $D=0$, $j=1$, $m=2$, $C=1$), we obtain Voronoi's one, $\frac{x^{1/4}}{\pi\sqrt{2}}\sum_{n\le N}d(n)n^{-3/4}\cos\big(4\pi\sqrt{nx}-\frac{\pi}{4}\big)$.
    \item[(iii)] The novelty with respect to \cite{friedlander_iwaniec2005} lies in the case $\mu>0$, that is, when some $r_{i}$ with $i\ge 3$ appears: then the functional equation \eqref{eq:2.1} is not balanced (the coefficients $a(n)$ grow like $n^{a-1}$, there are poles at $s=i_{l}/2$ and $\Tilde{\Delta}$ carries the additional factor $t^{\mu}$ of Lemma \ref{lem:2.1}), and this translates into the amplitude $x^{\frac{I+2j-1}{2m}}=x^{\frac{m-1}{2m}+\frac{\mu}{m}}$, into the factor $2^{\mu}C^{-\mu/m}$ and into the phase shift $-\pi\mu/2$.
\end{enumerate}
\end{remark}

\subsection{An example: Truncated summation formula for the sphere problem}\label{sub:2.7}

We illustrate the method with the simplest case with $\mu>0$, $F=Z_{3}$, in which the integral $I_{n}(x)$ can be computed exactly. Let $Z(s)=Z_{3}(s)$ and $\Theta(t)=\sum_{m\in\Z^{3}}e^{-\pi\norm{m}^{2}t}$. Since $\pi^{-s}\Gamma(s)n^{-s}=\int_{0}^{\infty}t^{s-1}e^{-\pi nt}dt$, we have $\pi^{-s}\Gamma(s)Z(s)=\int_{0}^{\infty}t^{s-1}(\Theta(t)-1)\,dt$ for $\Re(s)>3/2$, and Poisson's summation formula gives $\Theta(t)=t^{-3/2}\Theta(1/t)$. Splitting the integral at $t=1$ and using this relation on $[0,1]$ we obtain
\[
\pi^{-s}\Gamma(s)Z(s)=\frac{1}{s-3/2}-\frac{1}{s}+\int_{1}^{\infty}\big(t^{s-1}+t^{1/2-s}\big)\big(\Theta(t)-1\big)\,dt,
\]
where the last integral is entire. Therefore, $Z$ extends to $\C$ with a unique pole, which is simple, at $s=3/2$ with residue $\pi^{3/2}/\Gamma(3/2)=2\pi$, we have $Z(0)=-1$, and
\begin{equation}\label{eq:2.30}
\pi^{-s}\Gamma(s)Z(s)=\pi^{s-3/2}\Gamma(3/2-s)Z(3/2-s).
\end{equation}
In the notation of Subsection \ref{sub:2.1} we are in the case $k=1$, $i_{1}=3$, $a_{1}=1$, $j=0$, so
\[
I=3,\ D=1,\ m=2,\ \mu=\tfrac{1}{2},\ C=4,\ a=\tfrac{3}{2},\ b(n)=r_{3}(n)n^{-1/2},\ \Tilde{\Delta}(s)=\pi^{2s-3/2}\frac{\Gamma(3/2-s)}{\Gamma(s)}.
\]
Condition \eqref{eq:2.14} is $\beta>1/4$ and the poles of $\Tilde{\Delta}$ are at $s=3/2+\nu$, $\nu\in\N$, so for $1/4<\beta<3/2$ there are no residues in \eqref{eq:2.15}. Taking $\beta=1$ and using $s\Gamma(s)=\Gamma(s+1)$, the change $w=s-3/2$ and $y=\pi^{2}nx$ give
\[
I_{n}(x)=\frac{1}{2\pi i}\int_{(1)}\pi^{2s-3/2}\frac{\Gamma(3/2-s)}{\Gamma(s+1)}(nx)^{s}\,ds=\pi^{-3/2}y^{3/2}\,\frac{1}{2\pi i}\int_{(-1/2)}\frac{\Gamma(-w)}{\Gamma(5/2+w)}\,y^{w}\,dw .
\]
By the Mellin--Barnes representation \cite[(10.9.22)]{dlmf_bessel}, $J_{\nu}(z)=\frac{1}{2\pi i}\int\frac{\Gamma(-w)}{\Gamma(\nu+1+w)}\big(\frac{z}{2}\big)^{\nu+2w}dw$ ($\Re\nu>0$, $z>0$), where the contour leaves on its right the poles $w=0,1,2,\dots$ and, since $1/\Gamma$ is entire, it can be taken to be the line $\Re(w)=-1/2$, on which the integral converges absolutely for $\nu=3/2$, since the integrand is $\ll|w|^{-2\Re(w)-\nu-1}=|w|^{-3/2}$. With $\nu=3/2$ and $z=2\sqrt{y}=2\pi\sqrt{nx}$ we obtain
\begin{equation}\label{eq:2.31}
I_{n}(x)=\pi^{-3/2}y^{3/4}J_{3/2}\big(2\sqrt{y}\big)=(nx)^{3/4}J_{3/2}\big(2\pi\sqrt{nx}\big).
\end{equation}
If we take $N\ll x$, we have $(Nx)^{(I/2+j-1)/m}=(Nx)^{1/4}\ll x^{1/2}$, and the residue at $s=0$ is the constant $Z(0)=-1$, so that Theorem \ref{thm:2.2} gives the following truncated summation formula for the sphere problem: for $x\ge 2$ and $1\le N\ll x$,
\begin{equation}\label{eq:2.32}
\sideset{}{'}\sum_{n\le x}r_{3}(n)-\frac{4\pi}{3}x^{3/2}=x^{3/4}\sum_{n\le N}r_{3}(n)n^{-3/4}J_{3/2}\big(2\pi\sqrt{nx}\big)+O\big(x^{1/2+\varepsilon}\big)+O\big(x^{1+\varepsilon}N^{-1/2}\big).
\end{equation}
Moreover, in this case the Bessel function is elementary, $J_{3/2}(z)=\sqrt{\frac{2}{\pi z}}\big(\frac{\sin z}{z}-\cos z\big)$ \cite[(10.16.1)]{dlmf_bessel}, so that the summand of \eqref{eq:2.32} is
\[
-\frac{x^{1/2}}{\pi}\frac{r_{3}(n)}{n}\cos\big(2\pi\sqrt{nx}\big)+\frac{1}{2\pi^{2}}\frac{r_{3}(n)}{n^{3/2}}\sin\big(2\pi\sqrt{nx}\big),
\]
and, since $\sum_{n\le N}r_{3}(n)n^{-3/2}\ll N^{\varepsilon}$, the contribution of the second term is absorbed into the error. Thus,
\begin{equation}\label{eq:2.33}
\sideset{}{'}\sum_{n\le x}r_{3}(n)-\frac{4\pi}{3}x^{3/2}=-\frac{x^{1/2}}{\pi}\sum_{n\le N}\frac{r_{3}(n)}{n}\cos\big(2\pi\sqrt{nx}\big)+O\big(x^{1/2+\varepsilon}\big)+O\big(x^{1+\varepsilon}N^{-1/2}\big),
\end{equation}
which is exactly what Theorem \ref{thm:2.8} gives with these parameters: the amplitude is $\frac{2^{1/2}4^{0}}{\pi\sqrt{2}}=\frac{1}{\pi}$, the exponent $\frac{I+2j-1}{2m}=\frac{1}{2}$ and the phase $\sin\big(2\pi\sqrt{nx}-\frac{\pi}{2}\big)=-\cos\big(2\pi\sqrt{nx}\big)$. Bounding trivially $\sum_{n\le N}r_{3}(n)/n\ll N^{1/2+\varepsilon}$ and taking $N=x^{1/2}$, we recover Landau's classical bound $O(x^{3/4+\varepsilon})$ for the error term in the sphere problem, in agreement with Remark \ref{rem:2.4}, which for $F=Z_{3}$ gives the exponent $a-\frac{2a}{I+2j+1}=\frac{3}{4}$.

\section{Mean squares on the critical line}\label{sec:3}

\subsection{Strategy}\label{sub:3.1}

In order to improve the error in the previous lattice point problems we are going to use another strategy. Instead of moving the line of integration in \eqref{eq:2.3} to $-c\pm iT$, where we could apply the functional equation and take the sum out of the integral, we are going to move it to $\Re(s)=\frac{1}{2}\pm iT$ and there bound the first moment of $F(s)$. In fact, we could move it to any $0<\sigma<1$, since that would already give us all the main terms except the one associated with the pole at $s=0$ which, being constant, is absorbed into the error terms. However, the most natural choice is $\sigma=\frac{1}{2}$, although we are going to explore all possible options (see Proposition \ref{prop:4.10}). To this end, we need to bound integrals of the type:
\[\int_{U}^{2U}|P(1/2+it)|^{2}\,dt,\]
where $P$ is one of the ``blocks'' of degree $2$ into which we decompose $F(s)$, namely, $\zeta(s)^{2}$ or $Z_{i}(s)$. The fundamental tool is the mean value theorem for Dirichlet polynomials \cite[Theorem~5.2]{ivic1985riemann}, which only applies to finite sums. The problem is that, on $\Re(s)=1/2$, none of these series converges, so that we first have to write each block $P(1/2+it)$ as a sum of two Dirichlet polynomials of length $\asymp t$, which is achieved by means of what is traditionally known in the literature as the approximate functional equation. The scheme is the following:
\begin{enumerate}
    \item We put the blocks in a common form (Subsection \ref{sub:3.2}): a Dirichlet series $L(s)$ whose completed function $\Lambda(s)$ satisfies $\Lambda(s)=\Lambda(1-s)$.
    \item We prove the approximate functional equation (Proposition \ref{prop:3.4}), which expresses $L(s)$ as two sums with smooth weights $V_{s}$ and $V_{1-s}$.
    \item We study the weights (Lemma \ref{lem:3.7} and Lemma \ref{lem:3.8}): on the one hand, they allow us to truncate the sums at $n\le U^{1+\eta}$; on the other hand, by means of their integral representation, they allow us to separate the dependence on $t$ from the coefficients.
    \item We apply \cite[Theorem~5.2]{ivic1985riemann} to the resulting polynomials (Proposition \ref{prop:3.10}).
    \item We substitute the size of the coefficients in each of the cases (Theorem \ref{thm:3.11}).
\end{enumerate}

Let us recall the starting result in the form in which we are going to use it.

\begin{lemma}[\cite{ivic1985riemann}, Theorem~5.2]\label{lem:3.1}
Let $a_{1},\dots,a_{N}\in\C$, $T_{1}\in\R$ and $H>0$. Then:
\[\int_{T_{1}}^{T_{1}+H}\Big|\sum_{n\le N}a_{n}n^{-it}\Big|^{2}dt=H\sum_{n\le N}|a_{n}|^{2}+O\Big(\sum_{n\le N}n|a_{n}|^{2}\Big),\]
with an absolute implied constant.
\end{lemma}

\subsection{A common framework for $\zeta^{2}$ and $Z_{i}$}\label{sub:3.2}

Following the notation of \cite[\S5.1]{iwaniec_kowalski2004}, we will consider Dirichlet series of the form $L(s)=\sum_{n\ge 1}\lambda(n)n^{-s}$ with real coefficients and a completed function:
\begin{equation}\label{eq:3.1}
    \Lambda(s)=q^{s/2}\gamma(s)L(s),\qquad \gamma(s)=\pi^{-s}\,\Gamma\Big(\frac{s+\kappa_{1}}{2}\Big)\Gamma\Big(\frac{s+\kappa_{2}}{2}\Big),
\end{equation}
where $q\ge 1$ (the \emph{conductor}) and $\kappa_{1},\kappa_{2}\in\R$ (the \emph{local parameters at infinity}) are fixed. This is the notation of Iwaniec--Kowalski in degree $d=2$. Moreover, since later we are going to focus only on the $r_{i}(n)$ with $2\le i\le 4$, we will assume the following properties:
\begin{itemize}
    \item[(P1)] The series $L(s)$ converges absolutely in $\Re(s)>\sigma_{a}$ for some $\sigma_{a}\le 2$.
    \item[(P2)] $\Lambda(s)$ extends to a meromorphic function on $\C$ whose only poles are a finite number of real points $\rho$ with $-1\le\rho\le 2$, and it satisfies the functional equation $\Lambda(s)=\Lambda(1-s)$.
    \item[(P3)] For every $\sigma_{1}<\sigma_{2}$ there exists $B>0$ such that $L(\sigma+it)\ll(1+|t|)^{B}$ for $\sigma_{1}\le\sigma\le\sigma_{2}$ and $|t|\ge 1$.
    \item[(P4)] There exists $\theta\ge 0$ such that $\lambda(n)\ll n^{\theta+\varepsilon}$ for every $\varepsilon>0$.
\end{itemize}
However, note that these properties can be rewritten in general without the need to restrict the size of $\sigma_{a}$ or of the poles $\rho$, so as to contain any case $Z_{i}$ with $i\ge 2$. The reason for restricting ourselves to $2\le i\le 4$ is due mainly to two reasons: to see the contrast with the explicit error that we obtained by means of the summation formula in these cases, and because the statements of the theorems will be simpler. Likewise, when there is some $i\ge 4$, knowing the optimal bound for the problem corresponding to $r_{i}(n)$ is going to allow us to obtain the best possible error in Section~\ref{sec:5}.

In turn, we will fix a number $\sigma_{0}\in[0,1]$, which will be the real part of the point where we want to evaluate $L$, and we will assume that:
\begin{equation}\label{eq:3.2}
    \sigma_{0}+\kappa_{j}>0\quad \text{and}\quad 1-\sigma_{0}+\kappa_{j}>0\qquad (j=1,2).
\end{equation}

\begin{remark}\label{rem:3.2}
Unlike Iwaniec--Kowalski, we do not require an Euler product, nor $\lambda(1)=1$, nor that the coefficients be bounded, nor that the poles be at $s=0,1$. None of these hypotheses play a role in the proof of the approximate functional equation, which only uses (P1), (P2) and (P3). This is important because $Z_{i}$, with $i\ge 3$, does not have an Euler product.
\end{remark}

Let us see that the two blocks fit into this framework.

\emph{The block $\zeta^{2}$:} We take $L(s)=\zeta(s)^{2}$, that is, $\lambda(n)=d(n)$, with $q=1$ and $\kappa_{1}=\kappa_{2}=0$. Then $\Lambda(s)=\big(\pi^{-s/2}\Gamma(s/2)\zeta(s)\big)^{2}$ and the functional equation of $\zeta$ gives $\Lambda(s)=\Lambda(1-s)$. Since $\pi^{-s/2}\Gamma(s/2)\zeta(s)$ has simple poles at $s=0$ and $s=1$, $\Lambda$ has double poles at $s=0,1$. (P1) holds with $\sigma_{a}=1$, (P3) by the convexity bounds of $\zeta$ and (P4) with $\theta=0$, since $d(n)\ll n^{\varepsilon}$. We want to evaluate on $\Re(s)=1/2$, so $\sigma_{0}=1/2$, for which \eqref{eq:3.2} holds trivially.

\emph{The block $Z_{i}$ with $2\le i\le 4$:} The functional equation of $Z_{i}$ is centred at $i/4$, so we shift the variable. Let:
\[\delta_{i}=\frac{i}{4}-\frac{1}{2}\in\Big[0,\frac{1}{2}\Big],\qquad L(s)=Z_{i}(s+\delta_{i})=\sum_{n\ge 1}\frac{r_{i}(n)n^{-\delta_{i}}}{n^{s}},\]
that is, $\lambda(n)=r_{i}(n)n^{-\delta_{i}}$, and we take $q=4$, $\kappa_{1}=\delta_{i}$ and $\kappa_{2}=\delta_{i}+1$. By Legendre's duplication formula, $\Gamma(\frac{s+\delta_{i}}{2})\Gamma(\frac{s+\delta_{i}+1}{2})=2^{1-s-\delta_{i}}\sqrt{\pi}\,\Gamma(s+\delta_{i})$, we obtain:
\[\Lambda(s)=4^{s/2}\pi^{-s}2^{1-s-\delta_{i}}\sqrt{\pi}\,\Gamma(s+\delta_{i})Z_{i}(s+\delta_{i})=2^{1-\delta_{i}}\pi^{1/2+\delta_{i}}\cdot \pi^{-s'}\Gamma(s')Z_{i}(s'),\qquad s'=s+\delta_{i}.\]
The function $\pi^{-s'}\Gamma(s')Z_{i}(s')$ is invariant under $s'\mapsto i/2-s'$ and, since $(s+\delta_{i})+((1-s)+\delta_{i})=1+2\delta_{i}=i/2$, the above implies that $\Lambda(s)=\Lambda(1-s)$. On the other hand, $\pi^{-s'}\Gamma(s')Z_{i}(s')$ has exactly two simple poles, at $s'=0$ and $s'=i/2$, so $\Lambda$ has simple poles at $s=-\delta_{i}$ and $s=1+\delta_{i}$, which lie in $[-1,2]$. The series converges absolutely in $\Re(s)>1+\delta_{i}$, with $1+\delta_{i}\le 3/2$, which gives (P1), and (P3) follows from the convexity bounds for $Z_{i}$ of Section~\ref{sec:2}. For (P4), we use the bounds:
\[r_{2}(n)\le 4d(n)\ll n^{\varepsilon},\qquad r_{3}(n)=\sum_{|z|\le\sqrt{n}}r_{2}(n-z^{2})\ll n^{1/2+\varepsilon},\qquad r_{4}(n)\le 8\sigma(n)\ll n^{1+\varepsilon},\]
that is, $r_{i}(n)\ll n^{i/2-1+\varepsilon}$, from which $\lambda(n)\ll n^{i/2-1-\delta_{i}+\varepsilon}=n^{\delta_{i}+\varepsilon}$ and (P4) holds with $\theta=\delta_{i}$. Finally, since $Z_{i}(1/2+it)=L(1/2-\delta_{i}+it)$, we take:
\[\sigma_{0}=\frac{1}{2}-\delta_{i}=1-\frac{i}{4}\in[0,1/2],\]
and \eqref{eq:3.2} holds, since $\sigma_{0}+\kappa_{1}=1/2>0$ and $1-\sigma_{0}+\kappa_{1}=1/2+2\delta_{i}>0$ (and the same with $\kappa_{2}=\kappa_{1}+1$).

Note that the case $i=2$ corresponds to $\delta_{2}=0$, $L=Z_{2}$, $\kappa_{1}=0$, $\kappa_{2}=1$ and $q=4$, which are exactly the data of $Z_{2}(s)=4\zeta(s)L(s,\chi_{4})$ as an $L$-function of degree $2$: the factor $\Gamma(s/2)$ comes from $\zeta$ and the factor $\Gamma((s+1)/2)$ from $L(s,\chi_{4})$, since $\chi_{4}$ is odd.

\begin{remark}\label{rem:3.3}
In summary:
\begin{center}
\begin{tabular}{c|c|c|c|c|c|c}
Block & $\lambda(n)$ & $q$ & $(\kappa_{1},\kappa_{2})$ & poles of $\Lambda$ & $\theta$ & $\sigma_{0}$ \\ \hline
$\zeta^{2}$ & $d(n)$ & $1$ & $(0,0)$ & $0,1$ (double) & $0$ & $1/2$ \\
$Z_{i}(s+\delta_{i})$ & $r_{i}(n)n^{-\delta_{i}}$ & $4$ & $(\delta_{i},\delta_{i}+1)$ & $-\delta_{i},1+\delta_{i}$ (simple) & $\delta_{i}$ & $1/2-\delta_{i}$
\end{tabular}
\end{center}
\end{remark}

\subsection{The approximate functional equation}\label{sub:3.3}

We fix the auxiliary function $\mathcal{G}(u)=e^{u^{2}}$, which is entire, even, satisfies $\mathcal{G}(0)=1$ and $|\mathcal{G}(c+iv)|=e^{c^{2}-v^{2}}$, that is, it decays very fast vertically. Next, we define the smooth weight that will accompany the coefficients of $L(s)$ in the approximate functional equation:
\begin{equation}\label{eq:3.3}
    V_{s}(y)=\frac{1}{2\pi i}\int_{(3)}y^{-u}\,\mathcal{G}(u)\,\frac{\gamma(s+u)}{\gamma(s)}\,\frac{du}{u},\qquad y>0,
\end{equation}
and the factor:
\begin{equation}\label{eq:3.4}
    \chi_{L}(s)=q^{1/2-s}\frac{\gamma(1-s)}{\gamma(s)},
\end{equation}
which is the one appearing in the uncompleted functional equation. Note that, from $\Lambda(s)=\Lambda(1-s)$, it follows immediately that $L(s)=\chi_{L}(s)L(1-s)$.

\begin{proposition}[Approximate functional equation; \cite{iwaniec_kowalski2004}, Theorem~5.3]\label{prop:3.4}
Under (P1), (P2) and (P3), for every $s$ with $0\le\Re(s)\le 1$ which is not a pole of $\Lambda$ or of $\gamma$, we have the identity:
\begin{equation}\label{eq:3.5}
    L(s)=\sum_{n\ge 1}\frac{\lambda(n)}{n^{s}}V_{s}\Big(\frac{n}{\sqrt{q}}\Big)+\chi_{L}(s)\sum_{n\ge 1}\frac{\lambda(n)}{n^{1-s}}V_{1-s}\Big(\frac{n}{\sqrt{q}}\Big)-\frac{R(s)}{q^{s/2}\gamma(s)},
\end{equation}
where $R(s)=\sum_{\rho}\Res_{u=\rho-s}\Big(\Lambda(s+u)\mathcal{G}(u)u^{-1}\Big)$, with $\rho$ running over the poles of $\Lambda$.
\end{proposition}

\begin{proof}
Let
\[I(s)=\frac{1}{2\pi i}\int_{(3)}\Lambda(s+u)\mathcal{G}(u)\frac{du}{u}.\]
\emph{Step 1: shifting the line.} We move the line of integration from $\Re(u)=3$ to $\Re(u)=-3$. This is justified because, in the strip $-3\le\Re(u)\le 3$, the integrand tends to $0$ as $|\Im(u)|\to\infty$. Indeed, by Stirling's formula, $\gamma(s+u)$ decays like $e^{-\pi|\Im(u)|/2}$ up to powers, by (P3) $L(s+u)$ grows at most polynomially and $\mathcal{G}(u)$ is bounded in the strip. Inside the strip, the integrand has a pole at $u=0$, with residue $\Lambda(s)\mathcal{G}(0)=\Lambda(s)$, as well as poles at $u=\rho-s$, since $\Re(\rho-s)\in[-2,2]$ by (P2). Therefore:
\[I(s)-\frac{1}{2\pi i}\int_{(-3)}\Lambda(s+u)\mathcal{G}(u)\frac{du}{u}=\Lambda(s)+R(s).\]
\emph{Step 2: use of the functional equation.} In the integral over $\Re(u)=-3$ we make the change $u=-w$. The line $\Re(u)=-3$ traversed upwards becomes $\Re(w)=3$ traversed downwards and $du/u=dw/w$, so, using that $\mathcal{G}$ is even and that $\Lambda(s-w)=\Lambda(1-s+w)$, we have that:
\[\frac{1}{2\pi i}\int_{(-3)}\Lambda(s+u)\mathcal{G}(u)\frac{du}{u}=-\frac{1}{2\pi i}\int_{(3)}\Lambda(1-s+w)\mathcal{G}(w)\frac{dw}{w}=-I(1-s).\]
Thus, $\Lambda(s)=I(s)+I(1-s)-R(s)$.

\emph{Step 3: series expansion.} On $\Re(u)=3$ we have $\Re(s+u)\ge 3>\sigma_{a}$, so by (P1) we can expand $L(s+u)$ as a series and interchange sum and integral, since everything converges absolutely thanks to the exponential decay of $\gamma(s+u)$:
\[I(s)=\sum_{n\ge 1}\lambda(n)\frac{1}{2\pi i}\int_{(3)}q^{(s+u)/2}\gamma(s+u)n^{-s-u}\mathcal{G}(u)\frac{du}{u}=q^{s/2}\gamma(s)\sum_{n\ge 1}\frac{\lambda(n)}{n^{s}}V_{s}\Big(\frac{n}{\sqrt{q}}\Big).\]
Analogously, $I(1-s)=q^{(1-s)/2}\gamma(1-s)\sum_{n}\lambda(n)n^{-(1-s)}V_{1-s}(n/\sqrt{q})$. Dividing $\Lambda(s)=I(s)+I(1-s)-R(s)$ by $q^{s/2}\gamma(s)$ and using \eqref{eq:3.4}, we obtain \eqref{eq:3.5}.
\end{proof}

\begin{remark}\label{rem:3.5}
    In this proof, the line $\Re(s)=3$ has nothing special; it is simply one that makes $L(s+u)$ converge absolutely and makes all the poles of the integrand appear when moving the region to $\Re(s)=-3$. However, it is clear that the argument can be generalized to the function $L(s)$ associated with $Z_{i}(s)$ for $i\ge 5$ just by moving the region of integration far enough to the right so that we are inside the region of absolute convergence of the Dirichlet series. Likewise, we can move the region of integration so that all the residues of the integrand appear. In short, Proposition \ref{prop:3.4} holds for $L(s)=Z_{i}(s+\delta_{i})$ for every $i\ge 2$.
\end{remark}

\begin{remark}\label{rem:3.6}
The identity \eqref{eq:3.5} is exact. The reason why it is useful is that the weight $V_{s}(y)$ is approximately equal to $1$ if $y$ is small compared with $|t|$ and is negligible if $y$ is large compared with $|t|$ (Lemma \ref{lem:3.8}). Therefore, each of the two sums is, in practice, a finite sum of length $\asymp|t|$. This is the smooth version of the classical approximate functional equation $L(s)\approx\sum_{n\le X}+\chi_{L}(s)\sum_{n\le Y}$ with $XY\asymp t^{2}$.
\end{remark}

\subsection{Estimates for the Gamma factors and for the weights}\label{sub:3.4}

We will use the version of Stirling's formula which is uniform in $t$, since we need an asymptotic expression that works independently of the height at which we are. If $0<a\le b$, then:
\begin{equation}\label{eq:3.6}
    |\Gamma(x+iy)|\asymp_{a,b}(1+|y|)^{x-1/2}e^{-\pi|y|/2}\qquad\text{for }a\le x\le b,\ y\in\R.
\end{equation}
We will also make use of the fact that, for every $e\in\R$ and $t,v\in\R$, we have:
\begin{equation}\label{eq:3.7}
    \Big(\frac{1+|t+v|}{1+|t|}\Big)^{e}\le(1+|v|)^{|e|}.
\end{equation}
This follows from $\frac{1}{1+|v|}\le\frac{1+|t+v|}{1+|t|}\le 1+|v|$.

\begin{lemma}\label{lem:3.7}
Let $A_{0}>0$ and $\sigma\in \R$ such that $\sigma+\kappa_{j}>0$ for $j=1,2$. There exist constants $K,B>0$ such that, for every $t\in\R$ and every $u=c+iv$ with $0<c\le A_{0}$, we have:
\[\Big|\frac{\gamma(\sigma+it+u)}{\gamma(\sigma+it)}\Big|\le K(1+|t|)^{c}(1+|v|)^{B}e^{\pi|v|/2}.\]
\end{lemma}

\begin{proof}
For each $j$, we write $x=(\sigma+\kappa_{j})/2>0$, so that:
\[\frac{\Gamma\big(\frac{\sigma+it+u+\kappa_{j}}{2}\big)}{\Gamma\big(\frac{\sigma+it+\kappa_{j}}{2}\big)}=\frac{\Gamma\big(x+\frac{c}{2}+i\frac{t+v}{2}\big)}{\Gamma\big(x+i\frac{t}{2}\big)}.\]
The real parts $x$ and $x+c/2$ lie in the compact set $[x,x+A_{0}/2]\subset(0,\infty)$, so by \eqref{eq:3.6} the modulus of the quotient is:
\[\asymp\frac{(1+|t+v|)^{x+c/2-1/2}}{(1+|t|)^{x-1/2}}\,e^{-\frac{\pi}{4}(|t+v|-|t|)}\le\Big(\frac{1+|t+v|}{1+|t|}\Big)^{x-1/2}(1+|t+v|)^{c/2}e^{\pi|v|/4}.\]
By \eqref{eq:3.7}, the first factor is $\le(1+|v|)^{|x-1/2|}$ and $(1+|t+v|)^{c/2}\le(1+|t|)^{c/2}(1+|v|)^{c/2}$. Multiplying the two factors ($j=1,2$) we obtain the result.
\end{proof}

\begin{lemma}\label{lem:3.8}
Assume \eqref{eq:3.2}. Let $U\ge 2$, $t\in[U,2U]$ and $s=\sigma_{0}+it$. Then:
\begin{enumerate}
    \item[(a)] For every $A>0$ and every $y>0$, we have $V_{s}(y)\ll_{A}(U/y)^{A}$ and $V_{1-s}(y)\ll_{A}(U/y)^{A}$.
    \item[(b)] For every $c>0$ and every $y>0$, we have:
    \[V_{s}(y)=\frac{1}{2\pi i}\int_{(c)}y^{-u}\mathcal{G}(u)\frac{\gamma(s+u)}{\gamma(s)}\frac{du}{u}\]
    and the same with $1-s$ instead of $s$.
    \item[(c)] $|\chi_{L}(s)|\asymp U^{1-2\sigma_{0}}$.
\end{enumerate}
\end{lemma}

\begin{proof}
By \eqref{eq:3.2}, the function $u\mapsto\gamma(s+u)$ has no poles in $\Re(u)>0$, since its poles are where $(s+u+\kappa_{j})/2\in\{0,-1,-2,\dots\}$, which forces $\Re(u)\le-(\sigma_{0}+\kappa_{j})<0$. Therefore, the integrand of \eqref{eq:3.3} is holomorphic in $\Re(u)>0$ and, thanks to the factor $\mathcal{G}(u)$, decays exponentially on vertical segments. This allows us to move the line of integration to any $\Re(u)=c>0$, which proves (b). To see (a), we move the line to $\Re(u)=A$ and apply Lemma \ref{lem:3.7} with $A_{0}=A$:
\[|V_{s}(y)|\le\frac{y^{-A}}{2\pi}\int_{\R}e^{A^{2}-v^{2}}K(1+2U)^{A}(1+|v|)^{B}e^{\pi|v|/2}\frac{dv}{|A+iv|}\ll_{A}(U/y)^{A}.\]
For $V_{1-s}$ we argue in the same way, that is, we use that $1-s=(1-\sigma_{0})-it$ and that $1-\sigma_{0}+\kappa_{j}>0$ by \eqref{eq:3.2}. Finally, to obtain (c), we apply \eqref{eq:3.6} to each factor of the quotient $\gamma(1-s)/\gamma(s)$. With $x_{j}=(\sigma_{0}+\kappa_{j})/2$ and $x_{j}'=(1-\sigma_{0}+\kappa_{j})/2$, both positive by \eqref{eq:3.2}, one sees that:
\[\Big|\frac{\Gamma(x_{j}'-it/2)}{\Gamma(x_{j}+it/2)}\Big|\asymp\frac{(1+|t|)^{x_{j}'-1/2}}{(1+|t|)^{x_{j}-1/2}}=(1+|t|)^{1/2-\sigma_{0}}.\]
Multiplying the two factors associated with each $j$ and taking into account that $|q^{1/2-s}\pi^{-(1-s)+s}|=q^{1/2-\sigma_{0}}\pi^{2\sigma_{0}-1}$ is a constant, we obtain that $|\chi_{L}(s)|\asymp(1+|t|)^{1-2\sigma_{0}}\asymp U^{1-2\sigma_{0}}$.
\end{proof}

\begin{remark}\label{rem:3.9}
Part (a) is a simplified version of \cite[Proposition~5.4]{iwaniec_kowalski2004}, which also gives that $V_{s}(y)=1+O((y/|t|)^{\alpha})$ for small $y$. We only need the upper bound, which tells us that the terms with $n\ge U^{1+\eta}$, $\eta>0$, appearing in \eqref{eq:3.5} are negligible, since, in that case, $U/n\le n^{-\eta/(1+\eta)}$ and it suffices to take $A$ large enough.
\end{remark}

\subsection{Quadratic moment. General framework}\label{sub:3.5}

\begin{proposition}\label{prop:3.10}
Assume (P1)--(P4) and \eqref{eq:3.2}. Let $\eta>0$, $U\ge 2$ and $N_{0}=U^{1+\eta}$. Then:
\begin{equation}\label{eq:3.8}
\begin{aligned}
    \int_{U}^{2U}|L(\sigma_{0}+it)|^{2}dt\ll\ &(\log U)^{2}\Big(U\sum_{n\le N_{0}}|\lambda(n)|^{2}n^{-2\sigma_{0}}+\sum_{n\le N_{0}}|\lambda(n)|^{2}n^{1-2\sigma_{0}}\Big)\\
    &+(\log U)^{2}\,U^{2-4\sigma_{0}}\Big(U\sum_{n\le N_{0}}|\lambda(n)|^{2}n^{-2(1-\sigma_{0})}+\sum_{n\le N_{0}}|\lambda(n)|^{2}n^{1-2(1-\sigma_{0})}\Big)+1,
\end{aligned}
\end{equation}
where the implied constant depends on $\eta$ and on the data of $L$.
\end{proposition}

\begin{proof}
Let $t\in[U,2U]$ and $s=\sigma_{0}+it$. By Proposition \ref{prop:3.4}, we have that:
\[L(s)=S_{1}(t)+S_{2}(t)+E_{1}(t)+E_{2}(t)-\frac{R(s)}{q^{s/2}\gamma(s)},\]
where $S_{1}$ and $S_{2}$ are the two sums of \eqref{eq:3.5} restricted to $n\le N_{0}$, while $E_{1}$ and $E_{2}$ are the corresponding tails with $n>N_{0}$. Let us estimate each term separately.

\emph{The term $R(s)$:} Each residue at $u=\rho-s$ is a finite combination of derivatives of $\mathcal{G}(u)u^{-1}$ at $u=\rho-s$ multiplied by certain coefficients of the Laurent series of $\Lambda$ at $\rho$, which are constants. Since $\Re(\rho-s)$ is bounded and $\Im(\rho-s)=-t$, we have $|\mathcal{G}^{(k)}(\rho-s)|\ll(1+|t|)^{k}e^{-t^{2}+O(1)}$, while, by \eqref{eq:3.6}, $|q^{s/2}\gamma(s)|^{-1}\ll(1+|t|)^{O(1)}e^{\pi|t|/2}$. Consequently, $R(s)/(q^{s/2}\gamma(s))\ll e^{-t^{2}/2}\ll e^{-U^{2}/2}$.

\emph{The tails:} By (P4) and Lemma \ref{lem:3.8}(a) with $y=n/\sqrt{q}$, we have that:
\[|E_{1}(t)|\ll_{A}\sum_{n>N_{0}}n^{\theta+\varepsilon-\sigma_{0}}\Big(\frac{U\sqrt{q}}{n}\Big)^{A}.\]
For $n>N_{0}=U^{1+\eta}$ we have $U\le n^{1/(1+\eta)}$, so the summand is $\ll n^{\theta+\varepsilon-\sigma_{0}-A\eta/(1+\eta)}$. Taking $A$ large enough (depending on $\eta$, $\theta$ and $\sigma_{a}$), the sum is $\ll N_{0}^{-M'}\ll U^{-M}$ for some sufficiently large $M,M'>0$. In the same way, using also Lemma \ref{lem:3.8}(c), $|E_{2}(t)|\ll U^{1-2\sigma_{0}}U^{-M'}\ll U^{-M}$ for some sufficiently large $M,M'>0$.

\emph{The sum $S_{1}$:} By Lemma \ref{lem:3.8}(b) with $c=1/\log U$ and interchanging the finite sum with the integral, we obtain that:
\[S_{1}(t)=\frac{1}{2\pi i}\int_{(c)}\mathcal{G}(u)\,q^{u/2}\,\frac{\gamma(s+u)}{\gamma(s)}\,P(s+u)\frac{du}{u},\qquad P(w)=\sum_{n\le N_{0}}\lambda(n)n^{-w}.\]
Now $P$ is a Dirichlet polynomial with fixed coefficients, that is, they do not depend on $t$, since all the dependence on $t$ is in the argument $s+u=\sigma_{0}+c+i(t+v)$. By Lemma \ref{lem:3.7} with $A_{0}=3$ and, taking into account that $(1+2U)^{c}\ll 1$ and $e^{c^{2}}\ll 1$ by the choice of $c$, we have that:
\[|S_{1}(t)|\le\int_{\R}h(v)\,|P(\sigma_{0}+c+i(t+v))|\,dv \quad \text{with \quad $h(v)=\frac{C_{0}\,e^{-v^{2}}(1+|v|)^{B}e^{\pi|v|/2}}{|c+iv|},$}\]
for some constant $C_{0}$ that depends neither on $t$ nor on $U$. This function is integrable and satisfies:
\[\int_{\R}h(v)\,dv\ll\int_{-1}^{1}\frac{dv}{\sqrt{c^{2}+v^{2}}}+1\ll\log\frac{1}{c}+1\ll\log U.\]
By the Cauchy--Schwarz inequality with respect to the measure $h(v)\,dv$, we see that:
\[|S_{1}(t)|^{2}\le\Big(\int_{\R}h(v)\,dv\Big)\int_{\R}h(v)\,|P(\sigma_{0}+c+i(t+v))|^{2}dv.\]
Integrating in $t\in[U,2U]$ and applying Fubini's theorem, we deduce that:
\[\int_{U}^{2U}|S_{1}(t)|^{2}dt\le\Big(\int_{\R}h\Big)^{2}\sup_{v\in\R}\int_{U}^{2U}|P(\sigma_{0}+c+i(t+v))|^{2}dt.\]

\emph{Application of Lemma \ref{lem:3.1}:} For each fixed $v$, the integral on the right is the integral of $|\sum_{n\le N_{0}}a_{n}n^{-i\tau}|^{2}$ over the interval $\tau\in[U+v,2U+v]$, of length $U$, with $a_{n}=\lambda(n)n^{-\sigma_{0}-c}$. By Lemma \ref{lem:3.1} and, since $n^{-2c}\le 1$,
\[\int_{U}^{2U}|P(\sigma_{0}+c+i(t+v))|^{2}dt\ll U\sum_{n\le N_{0}}|\lambda(n)|^{2}n^{-2\sigma_{0}}+\sum_{n\le N_{0}}|\lambda(n)|^{2}n^{1-2\sigma_{0}},\]
uniformly in $v$. This gives the first line of \eqref{eq:3.8}.

\emph{The dual sum $S_{2}$:} It is identical, with three changes: the weight is $V_{1-s}$, to which we apply Lemma \ref{lem:3.8}(b) at the point $1-s=(1-\sigma_{0})-it$; the polynomial is the same $P$, now evaluated at $1-s+u=(1-\sigma_{0})+c+i(v-t)$, so that the coefficients are $\lambda(n)n^{-(1-\sigma_{0})-c}$; and now the factor $\chi_{L}(s)$ appears, which by Lemma \ref{lem:3.8}(c) satisfies $|\chi_{L}(s)|^{2}\ll U^{2-4\sigma_{0}}$. This gives the second line of \eqref{eq:3.8} and finishes the proof.
\end{proof}

\subsection{The particular cases}\label{sub:3.6}

\begin{theorem}\label{thm:3.11}
For every $\varepsilon>0$ and $U\ge 2$ we have that:
\begin{enumerate}
    \item[(i)] $\displaystyle\int_{U}^{2U}|\zeta(1/2+it)|^{4}dt\ll U^{1+\varepsilon}$.
    \item[(ii)] $\displaystyle\int_{U}^{2U}|Z_{i}(1/2+it)|^{2}dt\ll U^{i-1+\varepsilon}$ for every $2\le i\le 4$.
\end{enumerate}
\end{theorem}

\begin{proof}
First, we apply Proposition \ref{prop:3.10} with the data of Remark \ref{rem:3.3}, taking $\eta=\varepsilon$, and afterwards we bound the four sums of \eqref{eq:3.8} using (P4).

\emph{(i)} Here $\lambda(n)=d(n)$, $\theta=0$ and $\sigma_{0}=1/2$, so that $1-\sigma_{0}=\sigma_{0}$, the two lines of \eqref{eq:3.8} coincide and $U^{2-4\sigma_{0}}=1$. The sums are:
\[U\sum_{n\le N_{0}}\frac{d(n)^{2}}{n}\ll U N_{0}^{\varepsilon},\qquad \sum_{n\le N_{0}}d(n)^{2}\ll N_{0}^{1+\varepsilon},\]
and since $N_{0}=U^{1+\varepsilon}$, both are $\ll U^{1+\varepsilon}$. Therefore, $\int_{U}^{2U}|\zeta(1/2+it)|^{4}dt\ll U^{1+\varepsilon}$.

\emph{(ii)} Here $L(s)=Z_{i}(s+\delta_{i})$, $\lambda(n)=r_{i}(n)n^{-\delta_{i}}$, $\theta=\delta_{i}$ and $\sigma_{0}=1/2-\delta_{i}$, so that $Z_{i}(1/2+it)=L(\sigma_{0}+it)$. Let us compute the exponents appearing in each line of \eqref{eq:3.8}:
\begin{itemize}
    \item First line: $|\lambda(n)|^{2}n^{-2\sigma_{0}}\ll n^{2\delta_{i}-1+2\delta_{i}+\varepsilon}=n^{i-3+\varepsilon}$, so $U\sum_{n\le N_{0}}|\lambda(n)|^{2}n^{-2\sigma_{0}}\ll U N_{0}^{i-2+\varepsilon}$; and $|\lambda(n)|^{2}n^{1-2\sigma_{0}}\ll n^{i-2+\varepsilon}$, so $\sum_{n\le N_{0}}|\lambda(n)|^{2}n^{1-2\sigma_{0}}\ll N_{0}^{i-1+\varepsilon}$. Since $N_{0}=U^{1+\varepsilon}$, the first line is $\ll(\log U)^{2}U^{(1+\varepsilon)(i-1+\varepsilon)}$.
    \item Second line: the factor is $U^{2-4\sigma_{0}}=U^{4\delta_{i}}=U^{i-2}$. Moreover, $|\lambda(n)|^{2}n^{-2(1-\sigma_{0})}\ll n^{2\delta_{i}-1-2\delta_{i}+\varepsilon}=n^{-1+\varepsilon}$, so $U\sum_{n\le N_{0}}|\lambda(n)|^{2}n^{-2(1-\sigma_{0})}\ll UN_{0}^{\varepsilon}$; and $|\lambda(n)|^{2}n^{1-2(1-\sigma_{0})}\ll n^{2\delta_{i}-2\delta_{i}+\varepsilon}=n^{\varepsilon}$, so $\sum_{n\le N_{0}}|\lambda(n)|^{2}n^{1-2(1-\sigma_{0})}\ll N_{0}^{1+\varepsilon}$. The second line is, therefore, $\ll(\log U)^{2}U^{i-2}U^{(1+\varepsilon)^{2}}$.
\end{itemize}
Both lines are $\ll U^{i-1+O(\varepsilon)}$, with which we obtain (ii).
\end{proof}

\begin{remark}\label{rem:3.12}
The bounds of (i) and (ii) with $i=2$ are optimal except for the factor $U^{\varepsilon}$, which comes from two sources: the use of the pointwise bounds $d(n),r_{2}(n)\ll n^{\varepsilon}$ instead of the asymptotics $\sum_{n\le x}d(n)^{2}\asymp x\log^{3}x$ and $\sum_{n\le x}r_{2}(n)^{2}\asymp x\log x$ (\cite{ramanujan1916}), and the truncation at $N_{0}=U^{1+\varepsilon}$ instead of $U$. Using these asymptotics and the full \cite[Proposition~5.4]{iwaniec_kowalski2004}, one would obtain the bounds $U\log^{4}U$ (this is the classic Ingham's bound, \cite{ingham1926}) and $U\log^{2}U$, although for our applications the factor $U^{\varepsilon}$ is irrelevant, since it appears in the error terms anyway.
\end{remark}

\begin{remark}\label{rem:3.13}
    It is important to note that all the results of this section generalize to $i\ge 5$ with certain nuances. First, as we have already mentioned, Subsection~\ref{sub:3.2} is general except for the restrictions on $\sigma_{a}$ and $\rho$, which are only used in the proof of Proposition \ref{prop:3.4}. As for the latter, centring the definition of $I(s)$ on the line $\alpha \pm iT$ with $\alpha>\max(\sigma_{a},\frac{1}{2}+\frac{i}{4})$ and afterwards moving the region to $\Re(u)=-\alpha$, we have that $\frac{1}{2}-\frac{i}{4}\le \rho \le \frac{1}{2}+\frac{i}{4}$ for every pole $\rho$ of $\Lambda$, so $-\alpha\le -\frac{1}{2}-\frac{i}{4}\le \Re(\rho-s)\le \frac{1}{2}+\frac{i}{4}\le \alpha$ for every $0\le \Re(s)\le 1$. Moreover, since $\alpha>\sigma_{a}$, the associated Dirichlet series is absolutely convergent and the whole argument of Proposition \ref{prop:3.4} can be carried out in the same way. However, observe that, later on, we will want to apply Proposition \ref{prop:3.10} on $\Re(s)=\sigma_{0}$, which is not in $[0,1]$ if $i\ge 5$, since it is negative. To fix this, for fixed $i\ge 5$ we impose the condition $M\le \Re(s)\le M+1$ in Proposition \ref{prop:3.4}, with $M$ such that $\sigma_{0}\in [M,M+1]$. In this way, it suffices to take some $\alpha>\max(\sigma_{a},\frac{1}{2}+\frac{i}{4}+M, \frac{1}{2}+\frac{i}{4}-M)$ for the approximate functional equation, as well as Proposition \ref{prop:3.10}, to hold. In short, we have that for every $\varepsilon>0$ and $U\ge 2$:
    \begin{equation}\label{eq:3.9}
        \displaystyle\int_{U}^{2U}|Z_{i}(1/2+it)|^{2}dt\ll U^{i-1+\varepsilon} \quad \text{for every $i\ge 2$.}
    \end{equation}
    With this, one could imitate what we are going to do in Corollary \ref{cor:4.5} when $i\ge 5$ and obtain a valid error for the associated lattice point problem. However, we are not going to do it, since with the method that we will introduce in the last section one reaches the optimal exponent.
\end{remark}

\section{Error bounds via mean values}\label{sec:4}

In this section we combine Theorem \ref{thm:3.11} with Perron's lemma in order to obtain asymptotics for $\sum_{n\le x}a(n)$ with an error term smaller than all the non-constant main terms. Let $F(s)=\prod_{l=1}^{k}Z_{i_{l}}^{a_{l}}(s)\zeta^{2j}(s)$, with $2\le i_{1}<\cdots<i_{k}$, $j\ge 0$ and $a$ as in Subsection~\ref{sub:2.1}.

\subsection{Ingredients}\label{sub:4.1}

In addition to Theorem \ref{thm:3.11}, throughout the proof one realizes that it is necessary to use a finer bound for $\zeta$ on the critical line than the one we used in Section~\ref{sec:2}. For this reason, we will use the Weyl bound on the critical line (see \cite[\S5.5]{titchmarsh1986} for $\zeta$; for $L(s,\chi_{4})=4^{-s}\big(\zeta(s,\tfrac14)-\zeta(s,\tfrac34)\big)$ the same argument can be applied):
\begin{equation}\label{eq:4.1}
    \zeta(1/2+it)\ll|t|^{1/6+\varepsilon},\qquad L(1/2+it,\chi_{4})\ll|t|^{1/6+\varepsilon}\qquad(|t|\ge 1).
\end{equation}
Combining it with the trivial bound on $\Re(s)=1+\varepsilon$ by means of the Phragmén--Lindelöf principle, we obtain that $\zeta(\sigma+it),L(\sigma+it,\chi_{4})\ll|t|^{(1-\sigma)/3+\varepsilon}$ for $1/2\le\sigma\le 1$. Consequently, since $Z_{2}=4\zeta L(\cdot,\chi_{4})$, we deduce that:
\begin{equation}\label{eq:4.2}
    \zeta(\sigma+it)^{2},\ Z_{2}(\sigma+it)\ll|t|^{2(1-\sigma)/3+\varepsilon}\qquad(1/2\le\sigma\le 1,\ |t|\ge 1).
\end{equation}
We will also use two results on high moments on the critical line: Heath-Brown's twelfth moment (see \cite{heath_brown1978}):
\begin{equation}\label{eq:4.3}
    \int_{U}^{2U}|\zeta(1/2+it)|^{12}\,dt\ll U^{2+\varepsilon},
\end{equation}
and the fourth moment of $L(s,\chi_{4})$,
\begin{equation}\label{eq:4.4}
    \int_{U}^{2U}|L(1/2+it,\chi_{4})|^{4}\,dt\ll U^{1+\varepsilon},
\end{equation}
which is proved exactly in the same way as part (i) of Theorem \ref{thm:3.11}: $L(s,\chi_{4})^{2}=\sum_{n}(\chi_{4}\ast\chi_{4})(n)n^{-s}$ is an $L$-function of degree $2$, with $q=16$, $\kappa_{1}=\kappa_{2}=1$ and coefficients $|(\chi_{4}\ast\chi_{4})(n)|\le d(n)\ll n^{\varepsilon}$, so it suffices to apply Proposition \ref{prop:3.10} to it with $\sigma_{0}=1/2$ and $\theta=0$. On the other hand, for $Z_{i}$ with $i\ge 3$ we use the convexity bound of Section~\ref{sec:2}, $Z_{i}(\sigma+it)\ll|t|^{i/2-\sigma+\varepsilon}$ for $1/2\le\sigma\le i/2$. All these bounds are trivial ($\ll|t|^{\varepsilon}$) to the right of $\sigma=1$ and of $\sigma=i/2$, respectively. Thus, for each $F$ among those we are going to consider, we have a function $\nu(\sigma)$, analogous to the one that appeared in Section~\ref{sec:2}, such that:
\begin{equation}\label{eq:4.5}
    |F(\sigma+it)|\ll|t|^{\nu(\sigma)+\varepsilon}\qquad(1/2\le\sigma\le a+1,\ |t|\ge 1),
\end{equation}
which is convex (since it is a sum of maxima of affine functions) and vanishes for $\sigma\ge a$.

\subsection{The general theorem}\label{sub:4.2}

\begin{theorem}\label{thm:4.1}
Let $F$ be as in Subsection~\ref{sub:2.1} and let $0<\sigma_{0}<1$. Suppose that there exist $g\ge 0$ and a convex function $\nu$ on $[\sigma_{0},a+1]$ satisfying \eqref{eq:4.5} for $\sigma_{0}\le\sigma\le a+1$, with $\nu(\sigma)=0$ for $\sigma\ge a$ and $\nu(\sigma_{0})\le 1+g$, such that:
\begin{equation}\label{eq:4.6}
    \int_{U}^{2U}|F(\sigma_{0}+it)|\,dt\ll U^{1+g+\varepsilon}\qquad(U\ge 2).
\end{equation}
Then, for every $\varepsilon>0$, we have:
\begin{equation}\label{eq:4.7}
    \sideset{}{'}\sum_{n\le x}a(n)=\sum_{\rho}\Res_{s=\rho}\big(F(s)x^{s}s^{-1}\big)+O\big(x^{\theta+\varepsilon}\big)+O\big(x^{a-1+\varepsilon}\big),\qquad \theta=a-\frac{a-\sigma_{0}}{1+g},
\end{equation}
where $\rho$ runs over the poles of $F$, that is, $s=i_{l}/2$ ($1\le l\le k$) and $s=1$ if $j\ge 1$.
\end{theorem}

\begin{remark}\label{rem:4.2}
The residue at $s=0$ is a constant and is included in the error term. In Subsections~\ref{sub:4.3} and \ref{sub:4.4} we take $\sigma_{0}=1/2$, which is the line where the bounds \eqref{eq:4.1}, \eqref{eq:4.3} and \eqref{eq:4.4} are available, while in Subsection~\ref{sub:4.5} we will see when it is convenient to take another $\sigma_{0}$. Moreover, in all the cases of Subsections \ref{sub:4.3}, \ref{sub:4.4} and \ref{sub:4.5} it will hold that $\theta\ge a-1$, so that the last error term of \eqref{eq:4.7} will be absorbed by the previous one.
\end{remark}

\begin{proof}
\emph{Step 1: Perron's lemma:} By \eqref{eq:2.3}, with $b=a+1/\log x$ and any $T$ with $2\le T\le x^{a}$,
\[\sideset{}{'}\sum_{n\le x}a(n)=(2\pi i)^{-1}\int_{b-iT}^{b+iT}F(s)x^{s}s^{-1}ds+O(x^{a+\varepsilon}T^{-1})+O(x^{a-1+\varepsilon}).\]

\emph{Step 2: Shifting to $\Re(s)=\sigma_{0}$.} We move the line of integration to the segment $[\sigma_{0}-iT,\sigma_{0}+iT]$. In the region $\sigma_{0}<\Re(s)<b$, the integrand $F(s)x^{s}s^{-1}$ only has poles at the points $\rho$ of the statement, since all the $i_{l}/2$ and $1$ are $\ge 1>\sigma_{0}$, while $s=0$ stays on the left. Moreover, there are no poles on $\Re(s)=\sigma_{0}$. By the residue theorem:
\[(2\pi i)^{-1}\int_{b-iT}^{b+iT}F(s)\frac{x^{s}}{s}ds=\sum_{\rho}\Res_{s=\rho}\Big(F(s)\frac{x^{s}}{s}\Big)+(2\pi i)^{-1}\int_{\sigma_{0}-iT}^{\sigma_{0}+iT}F(s)\frac{x^{s}}{s}ds+H_{+}-H_{-},\]
where $H_{\pm}=(2\pi i)^{-1}\int_{\sigma_{0}\pm iT}^{b\pm iT}F(s)x^{s}s^{-1}ds$ are the horizontal segments.

\emph{Step 3: Bound for the horizontal segments.} By \eqref{eq:4.5}, for $s=\sigma\pm iT$ with $\sigma_{0}\le\sigma\le b$ we have $|F(s)x^{s}s^{-1}|\ll f(\sigma)$, with $f(\sigma)=T^{\nu(\sigma)-1+\varepsilon}x^{\sigma}$. Since $\log f(\sigma)=(\nu(\sigma)-1+\varepsilon)\log T+\sigma\log x$ is convex, its maximum on $[\sigma_{0},b]$ is attained at one of the endpoints, so that:
\[|H_{\pm}|\ll f(\sigma_{0})+f(b)=x^{\sigma_{0}}T^{\nu(\sigma_{0})-1+\varepsilon}+x^{b}T^{-1+\varepsilon}\ll x^{\sigma_{0}}T^{g+\varepsilon}+x^{a+\varepsilon}T^{-1},\]
where we have used that $\nu(b)=0$, that $\nu(\sigma_{0})\le 1+g$ and that $x^{b}\asymp x^{a}$.

\emph{Step 4: Vertical integral.} Since the coefficients $a(n)$ are real, $F(\overline{s})=\overline{F(s)}$ and, therefore, $|F(\sigma_{0}-it)|=|F(\sigma_{0}+it)|$. The piece $|t|\le 1$ contributes $O(x^{\sigma_{0}})$, since $F$ is continuous on the compact segment $\{\sigma_{0}+it:|t|\le 1\}$. For the rest, we decompose $[1,T]$ into dyadic intervals $[U,2U]$ with $U=2^{r}$, $0\le r\le\log_{2}T$. On each of them, $|\sigma_{0}+it|^{-1}\le U^{-1}$, so that, by \eqref{eq:4.6}:
\[\int_{U}^{2U}|F(\sigma_{0}+it)|\frac{dt}{|\sigma_{0}+it|}\ll U^{-1}\cdot U^{1+g+\varepsilon}=U^{g+\varepsilon}.\]
Summing over the $O(\log T)$ dyadic intervals we obtain that:
\[\Big|(2\pi i)^{-1}\int_{\sigma_{0}-iT}^{\sigma_{0}+iT}F(s)\frac{x^{s}}{s}ds\Big|\le\frac{x^{\sigma_{0}}}{2\pi}\int_{-T}^{T}|F(\sigma_{0}+it)|\frac{dt}{|\sigma_{0}+it|}\ll x^{\sigma_{0}}T^{g+\varepsilon}.\]

\emph{Step 5: Choice of $T$.} Combining the previous steps, it follows that:
\[\sideset{}{'}\sum_{n\le x}a(n)-\sum_{\rho}\Res_{s=\rho}\Big(F(s)\frac{x^{s}}{s}\Big)\ll x^{\sigma_{0}}T^{g+\varepsilon}+x^{a+\varepsilon}T^{-1}+x^{a-1+\varepsilon}.\]
Equating the first two terms, we take $T=x^{(a-\sigma_{0})/(1+g)}$, which satisfies $2\le T\le x^{a}$ for $x$ large enough. Thus, both terms are $\ll x^{a-(a-\sigma_{0})/(1+g)+\varepsilon}=x^{\theta+\varepsilon}$, which proves \eqref{eq:4.7}.
\end{proof}

\begin{remark}[Comparison with the truncated formula]\label{rem:4.3}
The difference between this method and the one we carried out to obtain the truncated summation formula of Theorem \ref{thm:2.8} lies in the following. On the one hand, in the method of the truncated formula we are exploiting very well the oscillation of $x^{it}$ inside the integrals by making use of the stationary phase lemma and obtaining cancellation. However, we are not exploiting the cancellation in the sum that we obtain, since we bound it by the sum of the absolute values term by term. In particular, we had $N\asymp T^{m}/x$ integers in the sum, so if $m$ is small then this does not matter much, since the cancellation in the sum is not that significant either. By contrast, if $m$ is large, omitting this cancellation begins to weigh on the error, so this method begins to suffer. On the other hand, in the method of mean squares, instead of bounding $|F|$ pointwise, we use its size on average on $\Re(s)=\sigma_{0}=1/2$, which thanks to Lemma \ref{lem:3.1} is much smaller than the convexity bound. In exchange, the absolute value inside the integral of Step 4 gives up the oscillation of the factor $x^{it}$, and that is why the fixed factor $x^{1/2}$ appears. In other words, we are losing some cancellation in the integral, but in exchange for gaining cancellation on average. By Proposition \ref{prop:3.4} and Lemma \ref{lem:3.8}, if $F(s)$ has degree $m$, then the sums appearing in its approximate functional equation have size $N\approx T^{m/2}$, which makes us gain cancellation with respect to the pointwise convexity bound when there are many terms in that sum, that is, when $m$ is large. Therefore, this trade-off is favourable when the degree $m$ is large and unfavourable for small $m$, which explains why the classical method used for $r_{2}$ or $r_{3}$ is that of the truncated formula.
\end{remark}

\subsection{The general case with every $i_l \le 4$} \label{sub:4.3}

Let us now consider a general function of the form:
\[
F(s) = Z_2(s)^{a_2}\,\zeta(s)^{2j}\,Z_3(s)^{a_3}\,Z_4(s)^{a_4},
\]
where $a_2, j, a_3, a_4 \ge 0$ are integers, not all zero, associated with the arithmetic function:
\[
a(n) = \bigl(r_2^{*a_2} * d_{2j} * r_3^{*a_3} * r_4^{*a_4}\bigr)(n).
\]
Since $Z_2$ and $\zeta^2$ have exactly the same behaviour on the critical line, that is, quadratic moment $\ll U^{1+\epsilon}$ by Theorem~\ref{thm:3.11} and pointwise bound $\ll |t|^{1/3+\epsilon}$ by \eqref{eq:4.2}, it is convenient to group their total multiplicity by means of the parameters
\[
A = a_2 + j, \qquad B = a_3, \qquad C = a_4,
\]
so that $M = A + B + C \ge 1$ represents the total number of blocks of degree $2$ making up $F(s)$. The rightmost pole of $F(s)$ is $s = a$, with:
\[
a = \begin{cases}
2 & \text{if } C \ge 1,\\
3/2 & \text{if } C = 0 \text{ and } B \ge 1,\\
1 & \text{if } B = C = 0 \text{ and } A \ge 1.
\end{cases}
\]

On the other hand, let us see what the function $\nu(\sigma)$ controlling the vertical growth of $F$ in \eqref{eq:4.5} is. For each block $P$, let us denote by $\nu_P(\sigma)$ its bounding exponent in $1/2 \le \sigma \le a+1$:
\begin{itemize}
    \item By \eqref{eq:4.2}, for $P \in \{Z_2, \zeta^2\}$ we have $\nu_P(\sigma) = \frac{2}{3}(1-\sigma)$ in $1/2 \le \sigma \le 1$ (and $0$ if $\sigma \ge 1$), so $\nu_P(1/2) = 1/3$.
    \item By the convexity bound $\mu_i(\sigma) = \max(0, i/2-\sigma, i/2-2\sigma)$ of Section~\ref{sec:2}, for $Z_3$ and $Z_4$ we have $\nu_{Z_3}(\sigma) = \max(0, 3/2-\sigma)$ and $\nu_{Z_4}(\sigma) = \max(0, 2-\sigma)$, from which it follows that $\nu_{Z_3}(1/2) = 1$ and $\nu_{Z_4}(1/2) = \frac{3}{2}.$
\end{itemize}
Adding the contributions of all the factors, the convex function $\nu(\sigma) = A\nu_{Z_2}(\sigma) + B\nu_{Z_3}(\sigma) + C\nu_{Z_4}(\sigma)$ satisfies \eqref{eq:4.5}, vanishes for $\sigma \ge a$ and satisfies at $\sigma = 1/2$ that $\nu(1/2) = \frac{A}{3} + B + \frac{3}{2}C.$

\begin{proposition}\label{prop:4.4}
With the above notation, we have
\[
\int_U^{2U} |F(1/2+it)|\,dt \ll U^{1+g+\epsilon} \qquad (U \ge 2),
\]
where the exponent $g \ge 0$ is given by:
\begin{enumerate}
    \item[\textup{(i)}] If $B = C = 0$ and $A \ge 1$, then:
    \[
    g = \frac{\max(0, A-2)}{3}.
    \]
    \item[\textup{(ii)}] If $C = 0$ and $B \ge 1$, then:
    \[
    g = \begin{cases}
    \dfrac{1}{2} + \dfrac{\max(0, A-1)}{3} & \text{if } B = 1,\\[8pt]
    B - 1 + \dfrac{A}{3} & \text{if } B \ge 2.
    \end{cases}
    \]
    \item[\textup{(iii)}] If $C \ge 1$, then:
    \[
    g = \begin{cases}
    1 + \dfrac{\max(0, A-1)}{3} & \text{if } C = 1 \text{ and } B = 0,\\[8pt]
    \dfrac{3}{2}C + B + \dfrac{A}{3} - 1 & \text{if } C + B \ge 2.
    \end{cases}
    \]
\end{enumerate}
Moreover, the condition $\nu(1/2) \le 1 + g$ of Theorem~\ref{thm:4.1} holds in all cases.

\begin{proof}
By Theorem~\ref{thm:3.11}, each block $P$ satisfies $\int_U^{2U} |P(1/2+it)|^2\,dt \ll U^{1+\alpha_P+\epsilon}$, where $\alpha_{Z_2} = \alpha_{\zeta^2} = 0, \alpha_{Z_3} = 1, \alpha_{Z_4} = 2.$
In what follows we will write $\int$ to denote $\int_U^{2U} \cdots dt$ on $\Re(s) = 1/2$.

\medskip
\noindent\emph{Case $M = A + B + C = 1$ (a single block).} Applying the Cauchy--Schwarz inequality against the constant function $1$, we have that:
\[
\int |P| \le U^{1/2}\left(\int |P|^2\right)^{1/2} \ll U^{\frac{1}{2} + \frac{1+\alpha_P}{2} + \epsilon} = U^{1 + \frac{\alpha_P}{2} + \epsilon},
\]
so that $g = \alpha_P / 2$. This gives $g = 0$ if $A=1$ ($P \in \{Z_2, \zeta^2\}$), $g = 1/2$ if $B=1$ ($P = Z_3$) and $g = 1$ if $C=1$ ($P = Z_4$), in agreement with the formulas of \textup{(i)}, \textup{(ii)} and \textup{(iii)}. In the three cases we have $\nu(1/2) = \nu_P(1/2) \le 1 + \alpha_P/2 = 1 + g$.

\medskip
\noindent\emph{Case $M = A + B + C \ge 2$ (two or more blocks).} We order the $M$ blocks of $F$ from largest to smallest according to their exponent $\alpha_P$, say $P_1, P_2, \dots, P_M$ with $\alpha_{P_1} \ge \alpha_{P_2} \ge \dots \ge \alpha_{P_M}$. We bound the remaining $M-2$ blocks pointwise by means of $|P_r(1/2+it)| \ll U^{\nu_{P_r}(1/2)+\epsilon}$ for $t \in [U, 2U]$ and apply Cauchy--Schwarz to the product $P_1 P_2$:
\begin{align*}
\int |F(1/2+it)|\,dt &\ll U^{\sum_{r=3}^M \nu_{P_r}(1/2) + \epsilon} \left(\int |P_1|^2\right)^{1/2} \left(\int |P_2|^2\right)^{1/2} \\
&\ll U^{\sum_{r=3}^M \nu_{P_r}(1/2) + \frac{1+\alpha_{P_1}}{2} + \frac{1+\alpha_{P_2}}{2} + \epsilon}.
\end{align*}
Observing that $\sum_{r=3}^M \nu_{P_r}(1/2) = \nu(1/2) - \nu_{P_1}(1/2) - \nu_{P_2}(1/2)$, it turns out that the exponent $1+g$ is given by the identity:
\begin{equation}\label{eq:4.8}
1 + g = 1 + \frac{\alpha_{P_1} + \alpha_{P_2}}{2} + \nu(1/2) - \bigl(\nu_{P_1}(1/2) + \nu_{P_2}(1/2)\bigr).
\end{equation}
Substituting $\nu(1/2) = \frac{A}{3} + B + \frac{3}{2}C$ and the values of $\alpha_{P_1}, \alpha_{P_2}$ in each case, we obtain directly the expressions of the statement:
\begin{itemize}
    \item If $B=C=0$ and $A \ge 2$: $\alpha_{P_1} = \alpha_{P_2} = 0$, $\nu_{P_1}(1/2) = \nu_{P_2}(1/2) = 1/3$, so $g = \frac{A}{3} - \frac{2}{3} = \frac{A-2}{3}$.
    \item If $C=0, B=1$ and $A \ge 1$: $\alpha_{P_1} = 1, \alpha_{P_2} = 0$, $\nu_{P_1}(1/2) = 1, \nu_{P_2}(1/2) = 1/3$, so $g = \frac{1}{2} + \left(\frac{A}{3} + 1\right) - \frac{4}{3} = \frac{1}{2} + \frac{A-1}{3}$.
    \item If $C=0$ and $B \ge 2$: $\alpha_{P_1} = \alpha_{P_2} = 1$, $\nu_{P_1}(1/2) = \nu_{P_2}(1/2) = 1$, so $g = 1 + \left(\frac{A}{3} + B\right) - 2 = B - 1 + \frac{A}{3}$.
    \item If $C=1, B=0$ and $A \ge 1$: $\alpha_{P_1} = 2, \alpha_{P_2} = 0$, $\nu_{P_1}(1/2) = 3/2, \nu_{P_2}(1/2) = 1/3$, so $g = 1 + \left(\frac{A}{3} + \frac{3}{2}\right) - \frac{11}{6} = 1 + \frac{A-1}{3}$.
    \item If $C=1$ and $B \ge 1$: $\alpha_{P_1} = 2, \alpha_{P_2} = 1$, $\nu_{P_1}(1/2) = 3/2, \nu_{P_2}(1/2) = 1$, so $g = \frac{3}{2} + \left(\frac{A}{3} + B + \frac{3}{2}\right) - \frac{5}{2} = \frac{3}{2} + B + \frac{A}{3} - 1$.
    \item If $C \ge 2$: $\alpha_{P_1} = \alpha_{P_2} = 2$, $\nu_{P_1}(1/2) = \nu_{P_2}(1/2) = 3/2$, so $g = 2 + \left(\frac{A}{3} + B + \frac{3}{2}C\right) - 3 = \frac{3}{2}C + B + \frac{A}{3} - 1$.
\end{itemize}

Finally, from \eqref{eq:4.8} it follows that $\nu(1/2) \le 1 + g$ is equivalent to the inequality:
\[
\nu_{P_1}(1/2) + \nu_{P_2}(1/2) \le 1 + \frac{\alpha_{P_1} + \alpha_{P_2}}{2}.
\]
Let us check this relation for the six possible combinations of the pair $(P_1, P_2)$:
\[
\begin{array}{c|cccccc}
(P_1, P_2) & (2,2) & (2, Z_3) & (2, Z_4) & (Z_3, Z_3) & (Z_3, Z_4) & (Z_4, Z_4) \\
\hline
\nu_{P_1}(1/2) + \nu_{P_2}(1/2) & 2/3 & 4/3 & 11/6 & 2 & 5/2 & 3 \\[3pt]
1 + \frac{\alpha_{P_1}+\alpha_{P_2}}{2} & 1 & 3/2 & 2 & 2 & 5/2 & 3
\end{array}
\]
In all of them the value in the upper row is less than or equal to that in the lower row, which concludes the proof.
\end{proof}
\end{proposition}

\textbf{Improvements:} When $F$ contains the factor $\zeta^{3}$, we can improve the exponent $g$ of Proposition~\ref{prop:4.4} by applying Hölder's inequality with exponents $(4,4,2)$: to the factor $\zeta^{3}$ we apply Heath-Brown's twelfth moment \eqref{eq:4.3}, to a factor of degree $1$ (that is, $\zeta$ or $L(\cdot,\chi_{4})$) the corresponding fourth moment (Theorem~\ref{thm:3.11}(i) or \eqref{eq:4.4}) and to the remaining block its mean square. Recalling that $Z_{2}=4\zeta L(\cdot,\chi_{4})$, this applies in two situations:
\begin{itemize}
    \item If $B=C=0$ and $A=3$, that is, $F\in\{Z_{2}^{3},\,Z_{2}^{2}\zeta^{2},\,Z_{2}\zeta^{4},\,\zeta^{6}\}$, then $F$ is, up to a constant, of the form $\zeta^{a}L(\cdot,\chi_{4})^{b}$ with $a\ge 3$ and $a+b=6$ and, writing $F=\zeta^{3}\cdot P_{1}\cdot P_{2}$ with $P_{1}$ of degree $1$ and $P_{2}$ of degree $2$, we obtain:
    \[\int_{U}^{2U}|F(1/2+it)|\,dt\ll U^{\frac{1}{2}+\frac{1}{4}+\frac{1}{2}+\epsilon}=U^{5/4+\epsilon},\]
    that is, $g=1/4$ instead of $g=1/3$.
    \item If $F=\zeta^{4}Z_{i}$ or $F=Z_{2}\zeta^{2}Z_{i}=4\zeta^{3}L(\cdot,\chi_{4})Z_{i}$ with $i\in\{3,4\}$, the third block is $Z_{i}$ and we obtain $g=\frac{1}{2}+\frac{1}{4}+\frac{i-3}{2}$, that is, $g=3/4<5/6$ for $r_{2}\ast d\ast r_{3}$ and $d\ast d\ast r_{3}$, and $g=5/4<4/3$ for $r_{2}\ast d\ast r_{4}$ and $d\ast d\ast r_{4}$.
\end{itemize}
In all these cases $\nu(1/2)\le 1+g$ still holds.
Consequently, combining Theorem~\ref{thm:4.1} with $\sigma_{0}=1/2$, Proposition~\ref{prop:4.4} and the above improvements, we obtain in a unified way the asymptotics for all the convolutions of $d, r_2, r_3$ and $r_4$.

\begin{corollary}\label{cor:4.5}
Let $F(s) = Z_2(s)^{a_2}\,\zeta(s)^{2j}\,Z_3(s)^{a_3}\,Z_4(s)^{a_4}$ with $a_2, j, a_3, a_4 \ge 0$ not all zero and let us set $A = a_2 + j$, $B = a_3$ and $C = a_4$. Then for every $\epsilon > 0$ we have that:
\[
\sum_{n \le x} a(n) = \sum_{\rho} \operatorname{Res}_{s=\rho}\!\left(F(s)\frac{x^s}{s}\right) + O(x^{\theta + \epsilon}),
\]
where $\rho$ runs over the poles of $F(s)$ in $\Re(s) \ge 1$ and $\theta = a - \frac{a - 1/2}{1+g}$ is given by:
\begin{enumerate}
    \item[\textup{(i)}] \textbf{Only factors of weight $2$ ($B = C = 0$, $A \ge 1$):} $a = 1$ and
    \[
    \theta = \begin{cases}
    1/2 & \text{if } A\in\{1,2\},\\
    3/5 & \text{if } A=3,\\
    1 - \dfrac{3}{2(A+1)} & \text{if } A\ge 4.
    \end{cases}
    \]
    In this whole range $\theta < 1$ holds, so the error is always smaller than the main term of order $x$.

    \item[\textup{(ii)}] \textbf{With factors $Z_3$ and without $Z_4$ ($C = 0$, $B \ge 1$):} $a = 3/2$ and
    \[
    \theta = \begin{cases}
    5/6 & \text{if } B = 1,\, A = 0 \text{ or } A = 1,\\
    13/14 & \text{if } F \in \{Z_2 Z_3 \zeta^2, \, \zeta^4 Z_3\},\\
    \dfrac{3}{2} - \dfrac{6}{2A + 7} & \text{if } B = 1,\, A \ge 2 \text{ (in the other cases)},\\[8pt]
    \dfrac{3}{2} - \dfrac{3}{3B + A} & \text{if } B \ge 2.
    \end{cases}
    \]
    The error term is always smaller than the dominant main term of order $x^{3/2}$. Moreover, it is also of smaller order than the secondary main term at $s=1$, that is, $\theta<1$, exactly when $B = 1$ and $A \le 2$.

    \item[\textup{(iii)}] \textbf{With at least one factor $Z_4$ ($C \ge 1$):} $a = 2$ and
    \[
    \theta = \begin{cases}
    5/4 & \text{if } C = 1,\, B = 0 \text{ and } A \in \{0, 1\},\\
    4/3 & \text{if $F\in \{Z_{2}Z_{4}\zeta^{2}$, $Z_{4}\zeta^{4}\}$,}\\
    2 - \dfrac{9}{2(A + 5)} & \text{if  $C = 1,\, B = 0 \text{ and } A \ge 2$ (for the others)},\\[8pt]
    2 - \dfrac{9}{9C + 6B + 2A} & \text{if } C + B \ge 2.
    \end{cases}
    \]
    In all cases we have $\theta < 2$ (isolating the dominant main term at $s=2$ of order $x^{2}$), while $\theta > 1$ for every $(A,B,C)$ with $C \ge 1$. In particular, all the non-constant main terms are not absorbed by the error term if and only if $A=B=0$, or $A=0$ and $B=C=1$.
\end{enumerate}
\end{corollary}

Some of these exponents, namely those of (ii) with $B\ge 2$ and $A\ge 1$ or with $B=1$ and $A\ge 3$, and those of (iii) with $B\ge 1$, or with $B=0$ and $A\ge 1$ except $Z_{4}\zeta^{2}$, $Z_{2}Z_{4}$, $Z_{2}Z_{4}\zeta^{2}$ and $Z_{4}\zeta^{4}$, will be improved in Subsection~\ref{sub:4.5} by moving the line of integration (see Corollary~\ref{cor:4.11} and Remark~\ref{rem:4.12}).

\subsection{Some particular cases of interest}\label{sub:4.4}

\begin{corollary}\label{cor:4.6}
For every $\varepsilon>0$ we have the following asymptotics:
\begin{center}
\renewcommand{\arraystretch}{1.3}
\begin{tabular}{c|c|c|c}
$a(n)$ & $F(s)$ & $g$ & $\theta$ \\ \hline
$r_{2}\ast d$ & $Z_{2}\zeta^{2}$ & $0$ & $1/2$ \\
$r_{2}\ast r_{2}$ & $Z_{2}^{2}$ & $0$ & $1/2$ \\
$r_{2}\ast r_{2} \ast d$ & $Z_{2}^{2}\zeta^{2}$ & $1/4$ & $3/5$ \\
$r_{2}\ast d \ast d$ & $Z_{2}\zeta^{4}$ & $1/4$ & $3/5$ \\
$r_{2}\ast r_{2}\ast r_{2}$ & $Z_{2}^{3}$ & $1/4$ & $3/5$ \\
$d\ast d\ast d$ & $\zeta^{6}$ & $1/4$ & $3/5$ \\
$r_{2}\ast r_{3}$ & $Z_{2}Z_{3}$ & $1/2$ & $5/6$ \\
$d \ast r_{3}$ & $Z_{3}\zeta^{2}$ & $1/2$ & $5/6$ \\
$r_{3}\ast r_{3}$ & $Z_{3}^{2}$ & $1$ & $1$ \\
$r_{2}\ast r_{2}\ast r_{3}$ & $Z_{2}^{2}Z_{3}$ & $5/6$ & $21/22$ \\
$d\ast d\ast r_{3}$ & $Z_{3}\zeta^{4}$ & $3/4$ & $13/14$ \\
$r_{2}\ast d \ast r_{3}$ & $Z_{2}Z_{3}\zeta^{2}$ & $3/4$ & $13/14$ \\
$r_{3}\ast r_{4}$ & $Z_{3}Z_{4}$ & $3/2$ & $7/5$ \\
\end{tabular}
\end{center}
That is, in each case $\sum_{n\le x}a(n)=\sum_{\rho}\Res_{s=\rho}\big(F(s)x^{s}s^{-1}\big)+O(x^{\theta+\varepsilon})$ and, in all of them, $\theta$ is smaller than the exponent of every non-constant main term.
\end{corollary}

\begin{remark}[Known cases]\label{rem:4.7}
Some of the cases of Corollaries~\ref{cor:4.5} and \ref{cor:4.6} were already known, in some cases with better exponents.
\begin{enumerate}
    \item[(i)] Since $r_{2}=4(1\ast\chi_{4})$, we have $Z_{2}=4\zeta_{\Q(i)}$, so that $r_{2}^{\ast k}=4^{k}\mathfrak{t}_{k}$, where $\mathfrak{t}_{k}$ is the $k$-dimensional divisor function on the Gaussian integers. Lelechenko \cite[Theorem~3]{lelechenko2018} obtained, by the same method (Perron's formula together with moments of $\zeta$ and $L(s,\chi_{4})$ on the critical line, including Heath-Brown's twelfth moment), the error terms $O(x^{1/2+\varepsilon})$ for $k=2$ and $O(x^{3/5+\varepsilon})$ for $k=3$, that is, the cases $r_{2}\ast r_{2}$ and $r_{2}\ast r_{2}\ast r_{2}$ of Corollary~\ref{cor:4.6}.
    \item[(ii)] For $F=\zeta^{2A}$, the coefficients are the Piltz divisor function $d_{2A}$ (see \cite[Chapter~13]{ivic1985riemann}). The exponent $1/2$ for $d_{4}$ is classical, and for $A\ge 3$ better exponents than those of Corollary~\ref{cor:4.5}(i) are known: the bound $\alpha_{k}\le\frac{3k-4}{4k}$ for $4\le k\le 8$ \cite[Theorem~13.2]{ivic1985riemann} gives $7/12$ for $d_{6}$ (instead of our $3/5$) and $5/8$ for $d_{8}$ (instead of our $7/10$), while our exponent $1-\frac{3}{2(A+1)}=1-\frac{3}{k+2}$, with $k=2A$, coincides with the classical bound of Hardy and Littlewood (see \cite[Chapter~13]{ivic1985riemann}).
    \item[(iii)] For $F=Z_{3}^{B}$ with $B\ge 2$ and $F=Z_{4}^{C}$ with $C\ge 2$, our exponents $\frac{3}{2}-\frac{1}{B}$ and $2-\frac{1}{C}$ coincide with those obtained by Sankaranarayanan \cite{sankaranarayanan1995}, who proved that, for a positive definite quadratic form $Q$ in $\ell\ge 3$ variables and $k\ge 2$, the error term in the divisor problem associated with the $k$-th power of the Epstein zeta function of $Q$ is $O(x^{\ell/2-1/k+\varepsilon})$. Lü, Wu and Zhai \cite[Theorem~1]{lu_wu_zhai2012} improved this for $\ell\ge 4$ to $O(x^{\ell/2-1+\vartheta_{k,\ell}+\varepsilon})$ with $\vartheta_{k,\ell}=1/2$ for $1\le k\le 4$, which gives the exponent $3/2$ for $Z_{4}^{C}$, $2\le C\le 4$, better than ours for $C=3,4$. See also Sono \cite{sono2013}.
\end{enumerate}
To the best of our knowledge, the remaining cases, in which different factors are combined, have not been stated explicitly in the literature, although for the products of degree $4$ of $\zeta$ and $L(s,\chi_{4})$, such as $r_{2}\ast d$, the exponent $1/2$ follows from the same argument as in (i).
\end{remark}

\begin{remark}\label{rem:4.8}
To see the contrast and compare, let us note that with the trivial bound of the dual sum of the truncated formula (Remark \ref{rem:2.4}) we obtained the exponents $3/5$ for $r_{2}\ast d$ and $r_{2}\ast r_{2}$, $5/7$ for $r_{2}\ast r_{2}\ast d$ and $r_{2}\ast d\ast d$, $1$ for $r_{2}\ast r_{3}$ and $d\ast r_{3}$, $15/14$ for $r_{3}\ast r_{3}$, $9/8$ for $r_{2}\ast r_{2}\ast r_{3}$, $d\ast d\ast r_{3}$ and $r_{2}\ast d\ast r_{3}$, and $3/2$ for $r_{3}\ast r_{4}$. In other words, the method carried out in these last sections improves all of them and, in particular, in the cases with a pole at $s=1$ or $s=3/2$ it allows us to separate from the error the main terms of order $x$ and $x^{3/2}$ respectively, something that the trivial bound did not achieve in those same cases when $Z_{3}$ appeared together with other $Z_{i}$ or with $\zeta$. On the other hand, for the individual cases $r_{2}$, $r_{3}$ and $r_{4}$, the method of the summation formula gives respective errors of $1/3$, $3/4$ and $6/5$, which are better than those provided by the method of mean squares, namely, $1/2$, $5/6$ and $5/4$ respectively. This confirms our suspicion that, when the degree $m$ of the function $F(s)$ associated with the problem is small, the error given by the summation formula is better.
\end{remark}

\subsection{Moving the line of integration}\label{sub:4.5}

In the previous subsections we have applied Theorem~\ref{thm:4.1} on the critical line $\Re(s)=1/2$. However, the theorem allows us to integrate on any line $\Re(s)=\sigma_{0}$ with $0<\sigma_{0}<1$, so it is natural to ask which choice of $\sigma_{0}$ gives the best exponent. Recall that $\sigma_{0}<1$, so that the line never crosses the pole at $s=1$ and the bounds \eqref{eq:4.2} can be used on the whole segment $[\sigma_{0},1]$. Moreover, note that $\theta=a-\frac{a-\sigma_{0}}{1+g}\ge\sigma_{0}$, so moving the line to the right only helps if $g$ decreases enough. First of all, we have the following lemma:

\begin{lemma}\label{lem:4.9}
For every $\varepsilon>0$ and $U\ge 2$, we have that:
\begin{enumerate}
    \item[(a)] $\displaystyle\int_{U}^{2U}|Z_{i}(\sigma_{0}+it)|^{2}\,dt\ll U^{i-2\sigma_{0}+\varepsilon}$ for every $i\ge 3$ and $1/2\le\sigma_{0}\le 1$.
    \item[(b)] $\displaystyle\int_{U}^{2U}|P(\sigma_{0}+it)|^{2}\,dt\ll U^{1+\varepsilon}$ for $P\in\{\zeta^{2},Z_{2}\}$ and $1/2\le\sigma_{0}<1$.
\end{enumerate}
\end{lemma}

\begin{proof}
(a) We apply Proposition~\ref{prop:3.10} to $L(s)=Z_{i}(s+\delta_{i})$, with the data of Remark~\ref{rem:3.3} and $\eta=\varepsilon$, on the line $\Re(s)=\sigma_{L}:=\sigma_{0}-\delta_{i}$, where $\delta_{i}=i/4-1/2$. If $i\ge 5$, then $\sigma_{L}$ may be negative, and we use the extension of Proposition~\ref{prop:3.10} described in Remark~\ref{rem:3.13}. Condition \eqref{eq:3.2} holds, since $\sigma_{L}+\kappa_{1}=\sigma_{0}>0$ and $1-\sigma_{L}+\kappa_{1}=1-\sigma_{0}+2\delta_{i}>0$ (and the same with $\kappa_{2}=\kappa_{1}+1$). As in the proof of Theorem~\ref{thm:3.11}(ii), we bound the four sums of \eqref{eq:3.8} by means of $r_{i}(n)\ll n^{i/2-1+\varepsilon}$ and $N_{0}=U^{1+\varepsilon}$:
\begin{itemize}
    \item First line: $|\lambda(n)|^{2}n^{-2\sigma_{L}}=r_{i}(n)^{2}n^{-2\sigma_{0}}\ll n^{i-2-2\sigma_{0}+\varepsilon}$, where $i-2-2\sigma_{0}\ge -1$ because $\sigma_{0}\le 1\le (i-1)/2$. Hence $U\sum_{n\le N_{0}}|\lambda(n)|^{2}n^{-2\sigma_{L}}\ll UN_{0}^{i-1-2\sigma_{0}+\varepsilon}$ and $\sum_{n\le N_{0}}|\lambda(n)|^{2}n^{1-2\sigma_{L}}\ll N_{0}^{i-2\sigma_{0}+\varepsilon}$, so the first line is $\ll U^{i-2\sigma_{0}+\varepsilon}$.
    \item Second line: the factor is $U^{2-4\sigma_{L}}=U^{i-4\sigma_{0}}$. Moreover, $|\lambda(n)|^{2}n^{-2(1-\sigma_{L})}=r_{i}(n)^{2}n^{2\sigma_{0}-i}\ll n^{2\sigma_{0}-2+\varepsilon}$, so, since $\sigma_{0}\ge 1/2$, we have that:\[U\sum_{n\le N_{0}}|\lambda(n)|^{2}n^{-2(1-\sigma_{L})}\ll UN_{0}^{2\sigma_{0}-1+\varepsilon},\qquad \sum_{n\le N_{0}}|\lambda(n)|^{2}n^{1-2(1-\sigma_{L})}\ll N_{0}^{2\sigma_{0}+\varepsilon}.\] The second line is, therefore, $\ll U^{i-4\sigma_{0}}U^{2\sigma_{0}+\varepsilon}=U^{i-2\sigma_{0}+\varepsilon}$.
\end{itemize}
Both lines are $\ll U^{i-2\sigma_{0}+\varepsilon}$, which proves (a). Note that for $\sigma_{0}=1/2$ we recover \eqref{eq:3.9}.

(b) Now we apply Proposition~\ref{prop:3.10} with the data of Remark~\ref{rem:3.3} for $\zeta^{2}$ and for $Z_{2}$ (that is, $\delta_{2}=0$), on the line $\Re(s)=\sigma_{0}$. Condition \eqref{eq:3.2} holds, since $\sigma_{0}+\kappa_{1}=\sigma_{0}>0$ and $1-\sigma_{0}+\kappa_{1}=1-\sigma_{0}>0$. Since $|\lambda(n)|\ll n^{\varepsilon}$ and $2\sigma_{0}\ge 1$, the first line of \eqref{eq:3.8} is $\ll U^{2-2\sigma_{0}+\varepsilon}\ll U^{1+\varepsilon}$, while the second line is $\ll U^{2-4\sigma_{0}}\big(UN_{0}^{2\sigma_{0}-1+\varepsilon}+N_{0}^{2\sigma_{0}+\varepsilon}\big)\ll U^{2-2\sigma_{0}+\varepsilon}\ll U^{1+\varepsilon}$.
\end{proof}

Let us note that, by the convexity bound of Section~\ref{sec:2}, $|Z_{i}(\sigma_{0}+it)|^{2}\ll|t|^{i-2\sigma_{0}+\varepsilon}$, so the pointwise bound integrated over $[U,2U]$ gives $U^{1+i-2\sigma_{0}+\varepsilon}$. In other words, part (a) of the lemma saves exactly a factor $U$, uniformly in $\sigma_{0}\in[1/2,1]$. By contrast, for $\zeta^{2}$ and $Z_{2}$ the pointwise bound \eqref{eq:4.2} integrated over $[U,2U]$ gives $U^{1+\frac{4}{3}(1-\sigma_{0})+\varepsilon}$, so the saving of part (b) is $U^{\frac{4}{3}(1-\sigma_{0})}$, which tends to $1$ as $\sigma_{0}\to 1^{-}$. On the other hand, if $0<\sigma_{0}<1/2$, the second line of \eqref{eq:3.8} gives $U^{i+1-4\sigma_{0}+\varepsilon}$ instead, and the pointwise bound of $\zeta^{2}$ and $Z_{2}$ becomes $|t|^{1-4\sigma_{0}/3+\varepsilon}$; with these values one checks that the exponents obtained are never better than those obtained with $\sigma_{0}=1/2$, so we do not consider that range.

In what follows, for $F$ as in Subsection~\ref{sub:2.1}, let $A$ be the total multiplicity of the blocks of weight $2$, that is, $j$ plus the exponent of $Z_{2}$ and let:
\[D_{\ge 3}=\sum_{i_{l}\ge 3}a_{l} \quad \text{and} \quad \nu_{F}(\sigma)=\sum_{i_{l}\ge 3}a_{l}\max\Big(0,\frac{i_{l}}{2}-\sigma\Big)+\frac{2A}{3}\max(0,1-\sigma)\quad \text{for $\sigma\ge\frac{1}{2}$.}\]
Moreover, for $1/2\le\sigma\le 1$ we define:
\[G_{F}(\sigma)=\begin{cases}\nu_{F}(\sigma) & \text{if } D_{\ge 3}\ge 2,\\[1ex] \nu_{F}(\sigma)+\dfrac{1}{2}-\dfrac{2}{3}(1-\sigma) & \text{if } D_{\ge 3}=1 \text{ and } A\ge 1.\end{cases}\]

\begin{proposition}\label{prop:4.10}
Let $F$ be as above with $D_{\ge 3}\ge 2$, that is, with at least two factors $Z_{i}$, $i\ge 3$, or with $D_{\ge 3}=1$ and $A\ge 1$, that is, $F=Z_{i}P$ with $i\ge 3$ and $P$ a product of $A\ge 1$ blocks of weight $2$. Then:
\begin{enumerate}
    \item[(a)] For every $\sigma_{0}\in[1/2,1)$, \eqref{eq:4.7} holds with $\displaystyle\theta(\sigma_{0})=a-\frac{a-\sigma_{0}}{G_{F}(\sigma_{0})}$.
    \item[(b)] If $D_{\ge 3}\ge 2$, the function $\theta(\sigma_{0})$ is non-increasing on $[1/2,1)$. It is constant, equal to $a-1/a_{k}$, if $F=Z_{i_{k}}^{a_{k}}$, and it is strictly decreasing otherwise. If $F=Z_{i}P$ as above, then $\theta(\sigma_{0})$ is strictly decreasing on $[1/2,1)$ if $(A-1)(i-2)\ge 2$ and strictly increasing otherwise, that is, if $A=1$, or if $A=2$ and $i=3$.
    \item[(c)] Consequently, if $D_{\ge 3}\ge 2$, or if $F=Z_{i}P$ with $(A-1)(i-2)\ge 2$, for every $\varepsilon>0$ we have that:
    \[\sideset{}{'}\sum_{n\le x}a(n)=\sum_{\rho}\Res_{s=\rho}\Big(F(s)\frac{x^{s}}{s}\Big)+O\big(x^{\theta^{*}+\varepsilon}\big),\qquad \theta^{*}=a-\frac{a-1}{G_{F}(1)},\]
    where $\rho$ runs over the poles of $F$ and where:
    \[\theta^{*}=a-\frac{2(a-1)}{\sum_{i_{l}\ge 3}a_{l}(i_{l}-2)}\quad\text{if } D_{\ge 3}\ge 2,\qquad \theta^{*}=\frac{i}{2}-\frac{i-2}{i-1}\quad\text{if } F=Z_{i}P.\]
\end{enumerate}
\end{proposition}

\begin{proof}
(a) First, by the convexity bound of Section~\ref{sec:2}, $Z_{i}(\sigma+it)\ll|t|^{\max(0,i/2-\sigma)+\varepsilon}$ for $\sigma\ge 1/2$, while $\zeta^{2}$ and $Z_{2}$ satisfy \eqref{eq:4.2}. Hence $\nu_{F}$ satisfies \eqref{eq:4.5} on $[\sigma_{0},a+1]$; moreover, it is convex, since it is a sum of maxima of affine functions, and it vanishes for $\sigma\ge a$.

Suppose first that $D_{\ge 3}\ge 2$. Then we can choose two factors $P_{1}=Z_{i}$ and $P_{2}=Z_{i'}$ of $F$ with $i,i'\ge 3$ (possibly $i=i'$). As in the proof of Proposition~\ref{prop:4.4}, we bound the remaining factors pointwise on $[U,2U]$ and apply the Cauchy--Schwarz inequality and Lemma~\ref{lem:4.9}(a) to $P_{1}P_{2}$, obtaining that:
\[\int_{U}^{2U}|F(\sigma_{0}+it)|\,dt\ll U^{\nu_{F}(\sigma_{0})-\nu_{P_{1}}(\sigma_{0})-\nu_{P_{2}}(\sigma_{0})+\varepsilon}\,U^{\frac{i-2\sigma_{0}}{2}+\frac{i'-2\sigma_{0}}{2}}=U^{\nu_{F}(\sigma_{0})+\varepsilon},\]
since $\nu_{Z_{i}}(\sigma_{0})=i/2-\sigma_{0}=(i-2\sigma_{0})/2$. Thus, we can take $1+g=\nu_{F}(\sigma_{0})=G_{F}(\sigma_{0})$. Note that $g\ge 0$, since $\nu_{F}(\sigma_{0})\ge(i/2-\sigma_{0})+(i'/2-\sigma_{0})\ge 3-2\sigma_{0}>1$, and that the condition $\nu_{F}(\sigma_{0})\le 1+g$ holds trivially, with equality.

Suppose now that $F=Z_{i}P$, with $P$ a product of $A\ge 1$ blocks of weight $2$. In this case, we choose $P_{1}=Z_{i}$ and $P_{2}$ one of the blocks of weight $2$ of $P$, we bound the remaining $A-1$ blocks pointwise by means of \eqref{eq:4.2}, and we apply the Cauchy--Schwarz inequality and Lemma~\ref{lem:4.9} (a) and (b) to $P_{1}P_{2}$:
\[\int_{U}^{2U}|F(\sigma_{0}+it)|\,dt\ll U^{\frac{2}{3}(A-1)(1-\sigma_{0})+\varepsilon}\,U^{\frac{i-2\sigma_{0}}{2}+\frac{1}{2}}=U^{G_{F}(\sigma_{0})+\varepsilon},\]
since $\nu_{F}(\sigma_{0})=\frac{i}{2}-\sigma_{0}+\frac{2A}{3}(1-\sigma_{0})$. Thus, we can take $1+g=G_{F}(\sigma_{0})=\frac{i+1}{2}-\sigma_{0}+\frac{2}{3}(A-1)(1-\sigma_{0})$. Note that $g\ge 0$, since $G_{F}(\sigma_{0})\ge\frac{i+1}{2}-\sigma_{0}>\frac{i-1}{2}\ge 1$, and that $\nu_{F}(\sigma_{0})\le 1+g$, since $G_{F}(\sigma_{0})-\nu_{F}(\sigma_{0})=\frac{1}{2}-\frac{2}{3}(1-\sigma_{0})\ge\frac{1}{2}-\frac{1}{3}>0$. This choice of $P_{1}$ and $P_{2}$ is the best one: applying the Cauchy--Schwarz inequality to two blocks of weight $2$ gives the exponent $G_{F}(\sigma_{0})+\frac{1}{2}-\frac{2}{3}(1-\sigma_{0})$, and applying it to $Z_{i}$ against the constant function $1$ gives $G_{F}(\sigma_{0})+\frac{2}{3}(1-\sigma_{0})$.

In both cases, Theorem~\ref{thm:4.1} on the line $\Re(s)=\sigma_{0}$ gives \eqref{eq:4.7} with $\theta(\sigma_{0})=a-(a-\sigma_{0})/G_{F}(\sigma_{0})$. Finally, the term $O(x^{a-1+\varepsilon})$ of \eqref{eq:4.7} is absorbed by the previous one, since $G_{F}(\sigma_{0})>a-\sigma_{0}$ (if $D_{\ge 3}\ge 2$, the factor $Z_{i_{k}}$ already contributes $a-\sigma_{0}$ and the other chosen factor $Z_{i}$ or $Z_{i'}$ contributes with a positive quantity; if $F=Z_{i}P$, then $G_{F}(\sigma_{0})-(a-\sigma_{0})\ge 1/2$), which implies $\theta(\sigma_{0})>a-1$.

(b) In both cases $G_{F}$ is affine on $[1/2,1]$, say $G_{F}(\sigma)=P_{F}-Q_{F}\sigma$, and:
\[\frac{d}{d\sigma}\,\frac{a-\sigma}{P_{F}-Q_{F}\sigma}=\frac{Q_{F}a-P_{F}}{(P_{F}-Q_{F}\sigma)^{2}},\]
so $\theta(\sigma_{0})$ is non-increasing if $Q_{F}a-P_{F}\ge 0$ and non-decreasing if $Q_{F}a-P_{F}\le 0$, strictly in each case if the inequality is strict. If $D_{\ge 3}\ge 2$, we have:
\[P_{F}=\sum_{i_{l}\ge 3}a_{l}\frac{i_{l}}{2}+\frac{2A}{3},\qquad Q_{F}=D_{\ge 3}+\frac{2A}{3},\qquad Q_{F}a-P_{F}=\sum_{i_{l}\ge 3}a_{l}\Big(a-\frac{i_{l}}{2}\Big)+\frac{2A}{3}(a-1)\ge 0,\]
because $a=i_{k}/2\ge i_{l}/2$ for every $l$ and $a\ge 3/2$. Hence $\theta(\sigma_{0})$ is non-increasing. Moreover, $Q_{F}a-P_{F}=0$ if and only if $A=0$ and every factor $Z_{i_{l}}$ with $i_{l}\ge 3$ has $i_{l}=i_{k}$, that is, if and only if $F=Z_{i_{k}}^{a_{k}}$. In that case $\nu_{F}(\sigma_{0})=a_{k}(a-\sigma_{0})$ and $\theta(\sigma_{0})=a-1/a_{k}$ for every $\sigma_{0}$, while otherwise $\theta(\sigma_{0})$ is strictly decreasing. If $F=Z_{i}P$, then $a=i/2$ and:
\[P_{F}=\frac{i+1}{2}+\frac{2}{3}(A-1),\qquad Q_{F}=1+\frac{2}{3}(A-1),\qquad Q_{F}a-P_{F}=\frac{(A-1)(i-2)}{3}-\frac{1}{2},\]
which is never $0$, since $(A-1)(i-2)$ is an integer. Therefore, $\theta(\sigma_{0})$ is strictly decreasing if $(A-1)(i-2)\ge 2$ and strictly increasing if $(A-1)(i-2)\le 1$, that is, if $A=1$, or if $A=2$ and $i=3$.

(c) Let $0<\delta<1/2$ and $\sigma_{0}=1-\delta$. Since $G_{F}$ is continuous and positive on $[1/2,1]$, we have $\theta(1-\delta)=\theta^{*}+O_{F}(\delta)$, where $\theta^{*}=\lim_{\sigma_{0}\to 1^{-}}\theta(\sigma_{0})=a-(a-1)/G_{F}(1)$. If $D_{\ge 3}\ge 2$, then $G_{F}(1)=\nu_{F}(1)=\sum_{i_{l}\ge 3}a_{l}(i_{l}/2-1)$, while if $F=Z_{i}P$, then $G_{F}(1)=\frac{i-1}{2}$ and $\theta^{*}=\frac{i}{2}-\frac{(i-2)/2}{(i-1)/2}=\frac{i}{2}-\frac{i-2}{i-1}$. Therefore, it suffices to take $\delta$ small enough in terms of $\varepsilon$. Since all the poles of $F$ have real part $\ge 1>\sigma_{0}$, the residues in \eqref{eq:4.7} are those of all the poles of $F$.
\end{proof}

The proof of (b) shows the general principle behind the choice of $\sigma_{0}$: since $1+g=G_{F}(\sigma_{0})$ is affine and $Q_{F}a-P_{F}=-G_{F}(a)$, where $G_{F}(a)$ denotes the value at $\sigma=a$ of its affine extension, moving the line to the right improves the exponent if and only if this affine extension vanishes before $\sigma=a$; otherwise, the critical line $\sigma_{0}=1/2$ is the optimal choice. Thus, in the cases of (c), $\sigma_{0}\to 1^{-}$ is the optimal choice within $[1/2,1)$ and $\theta^{*}<\theta(1/2)$, unless $F=Z_{i_{k}}^{a_{k}}$, that is, Proposition~\ref{prop:4.10} is never worse than Theorem~\ref{thm:4.1} on the critical line with the same ingredients. On the other hand, in the cases with only blocks of weight $2$, the best that one can do with Lemma~\ref{lem:4.9}(b) is to apply the Cauchy--Schwarz inequality to two blocks of weight $2$, which gives $1+g=1+\frac{2}{3}(A-2)(1-\sigma_{0})$ for $A\ge 2$, and the associated function $G(a)=G(1)=1>0$, so the critical line is optimal; moreover, the finer ingredients \eqref{eq:4.1}, \eqref{eq:4.3} and \eqref{eq:4.4} are only available on it, which justifies our choice in the first place. The same happens for $F=Z_{i}$ and for $F=Z_{i}P$ with $(A-1)(i-2)\le 1$. Note also that, in the cases of (c), the factors $\zeta^{2}$ and $Z_{2}$ do not affect the exponent. In the setting of Corollary~\ref{cor:4.5} we obtain the following.

\begin{corollary}\label{cor:4.11}
Let $F(s)=Z_{2}(s)^{a_{2}}\zeta(s)^{2j}Z_{3}(s)^{a_{3}}Z_{4}(s)^{a_{4}}$ and let $A=a_{2}+j$, $B=a_{3}$ and $C=a_{4}$. Then, for every $\varepsilon>0$, we have that:
\[\sum_{n\le x}a(n)=\sum_{\rho}\Res_{s=\rho}\Big(F(s)\frac{x^{s}}{s}\Big)+O\big(x^{\theta^{*}+\varepsilon}\big),\]
where $\rho$ runs over the poles of $F$ and $\theta^{*}$ is given by:
\begin{enumerate}
    \item[(i)] If $B+C\ge 2$, for every $A\ge 0$:
    \[\theta^{*}=\begin{cases}\dfrac{3}{2}-\dfrac{1}{B} & \text{if } C=0\ (B\ge 2),\\[2ex] 2-\dfrac{2}{2C+B} & \text{if } C\ge 1.\end{cases}\]
    \item[(ii)] If $B+C=1$: $\theta^{*}=1$ if $B=1$ and $A\ge 3$, and $\theta^{*}=4/3$ if $C=1$ and $A\ge 2$.
\end{enumerate}
\end{corollary}

\begin{proof}
It suffices to apply Proposition~\ref{prop:4.10}(c). In case (i), if $C=0$, then $a=3/2$ and $\nu_{F}(1)=B/2$, so $\theta^{*}=3/2-(1/2)/(B/2)=3/2-1/B$, and if $C\ge 1$, then $a=2$ and $\nu_{F}(1)=C+B/2$, so $\theta^{*}=2-1/(C+B/2)=2-2/(2C+B)$. In case (ii), $F=Z_{i}P$ with $i\in\{3,4\}$, and the condition $(A-1)(i-2)\ge 2$ reads $A\ge 3$ if $i=3$ and $A\ge 2$ if $i=4$, while $\frac{i}{2}-\frac{i-2}{i-1}$ equals $1$ and $4/3$, respectively.
\end{proof}

\begin{remark}\label{rem:4.12}
Corollary~\ref{cor:4.11}(i) improves Corollary~\ref{cor:4.5}(ii) and (iii) for every $(A,B,C)$ with $B+C\ge 2$, except when $A=0$ and $C=0$, in which case both give $3/2-1/B$, and when $A=B=0$, in which case both give $2-1/C$. For instance, one obtains:
\begin{itemize}
    \item $1$ instead of $15/14$ for $r_{2}\ast r_{3}\ast r_{3}$ and $r_{3}\ast r_{3}\ast d$, and $7/6$ instead of $6/5$ for $r_{3}\ast r_{3}\ast r_{3}\ast d$. For $A=0$, the exponent $3/2-1/B$ coincides with that of Corollary~\ref{cor:4.5}(ii) and with that of Sankaranarayanan \cite{sankaranarayanan1995} (Remark~\ref{rem:4.7}(iii)).
    \item $4/3$ instead of $7/5$ for $r_{3}\ast r_{4}$ and $4/3$ instead of $25/17$ for $r_{2}\ast r_{3}\ast r_{4}$ and $d\ast r_{3}\ast r_{4}$.
    \item $8/5$ instead of $13/8$ for $r_{4}\ast r_{4}\ast r_{3}$, and $3/2$ instead of $31/20$ for $r_{4}\ast r_{4}\ast r_{2}$ and $r_{4}\ast r_{4}\ast d$.
\end{itemize}
In other words, unconditionally, the factors $\zeta^{2}$ and $Z_{2}$ do not affect the exponent when there are at least two factors $Z_{i}$ with $i\ge 3$. On the other hand, when there is a factor $Z_{4}$, the hyperbola method of Section~\ref{sec:5} will give better or equal exponents in the cases that it covers: for example, $5/4$ for $r_{4}\ast r_{3}$ (Theorem~\ref{thm:5.9}(c)) and $3/2$ for $Z_{4}^{2}Z_{2}^{a_{2}}\zeta^{2j}$ (Corollary~\ref{cor:5.13}), which coincides with Corollary~\ref{cor:4.11}. Therefore, the main interest of Corollary~\ref{cor:4.11} lies in the case $C=0$, $B\ge 2$, where the hyperbola method does not give anything (Remark~\ref{rem:5.19}). On the other hand, Corollary~\ref{cor:4.11}(ii) improves Corollary~\ref{cor:4.5}(ii) in general for $B=1$ and $A\ge 3$, giving $1$ instead of $\frac{3}{2}-\frac{6}{2A+7}$, although the main term of order $x$ is still not separated from the error; and it improves Corollary~\ref{cor:4.5}(iii) for $C=1$, $B=0$ and $A\ge 2$, giving $4/3$ instead of $2-\frac{9}{2(A+5)}$ for $A\ge 2$, while for $Z_{2}Z_{4}\zeta^{2}$ and $Z_{4}\zeta^{4}$ both give $4/3$. In all these cases the hyperbola method of Section~\ref{sec:5} gives much better exponents ($\vartheta<1$ in Corollary~\ref{cor:5.16} and $1$ up to logarithms in Theorem~\ref{thm:5.9}(b)), so the interest of part (ii) is only to complete the picture of this section. Finally, note that in the cases with only factors of weight $2$ this procedure does not improve Corollary~\ref{cor:4.5}(i) with the moments that we have used, and it would require high moments of $\zeta$ and $L(s,\chi_{4})$ off the critical line.  For $\zeta^{2A}$, these are precisely the ingredient behind the better exponents mentioned in Remark~\ref{rem:4.7}(ii).
\end{remark}

\begin{remark}[More possible improvements]\label{rem:4.13}
Obviously, any improvement in the knowledge of the moments of the $\zeta$ function on the critical line, as well as of the corresponding function $L(\cdot, \chi_{4})$, would help us to improve the error in these problems. On the other hand, another way of improving it may be to exploit the oscillation of $x^{it}$, that is, to go back to the truncated formula and estimate the truncated sum on the right-hand side with finer methods of exponential sums. See also Remark~\ref{rem:5.21} for the exponents that one obtains under the generalized Riemann hypothesis.
\end{remark}

\section{An improvement via the hyperbola method}\label{sec:5}

In this section we improve the exponents of Section~\ref{sec:4} in all the cases in which a factor $r_{i}$ with $i\ge 3$ appears and the $r_{i}$ of maximal index appears only once. If $a=f\ast g$, the idea is to apply the Dirichlet's hyperbola method to the sum $\sum_{n\le x}a(n)$, which allows us to write its error as an averaged sum of errors of the lattice point problems associated with $f$ and with $g$, evaluated at points of the form $x/l$. The key ingredient is the moments of these errors, which are much smaller than their pointwise bounds for $r_{2}$ and $r_{3}$ and which, on the other hand, coincide with them for $r_{i}$, $i\ge 4$. This second circumstance is the one that allows us to obtain the optimal error when a factor $r_{i}$ with $i\ge 4$ appears.

\subsection{Moments of the errors of the lattice point problems}\label{sub:5.1}

\textbf{Notation.} For an arithmetic function $u(n)$ with Dirichlet series $U(s)$ meromorphic on $\C$ we write:
\[S_{u}(t)=\sum_{1\le n\le t}u(n)=M_{u}(t)+E_{u}(t),\qquad \text{with \quad $M_{u}(t)=\sum_{\rho\ne 0}\Res_{s=\rho}\Big(U(s)\frac{t^{s}}{s}\Big)$,}\]
where $\rho$ runs over the poles of $U$ with $\Re(\rho)>0$, so that $M_{u}(t)$ is a finite combination of terms of the form $t^{\rho}(\log t)^{k}$ (we include the constant coming from $s=0$ in $E_{u}$). In turn, we call $\alpha_{u}$ the real part of the pole of $U(s)$ with largest real part and $\kappa_{u}$ its order. For example, for $u=r_{k}$ we have $S_{u}(t)=R_{k}(t)-1$, with $R_{k}(t)=\#\{v\in\Z^{k}:\|v\|^{2}\le t\}=V_{k}t^{k/2}+P_{k}(t)$, where $V_{k}=\pi^{k/2}/\Gamma(k/2+1)$, so $M_{u}(t)=V_{k}t^{k/2}$ and $E_{u}=P_{k}-1$.

\begin{definition}\label{def:5.1}
We will say that $(\alpha_{u},\theta_{u},\eta_{u})$ are \emph{admissible parameters} for $u$ if, for every $\varepsilon>0$:
\begin{enumerate}
    \item[(A1)] $|u(n)|\ll n^{\alpha_{u}-1+\varepsilon}$, $\sum_{n\le t}|u(n)|\ll t^{\alpha_{u}+\varepsilon}$ and $\sum_{n\le t}|u(n)|^{2}\ll t^{2\alpha_{u}-1+\varepsilon}$;
    \item[(A2)] (pointwise bound) $E_{u}(t)\ll t^{\theta_{u}+\varepsilon}$ for $t\ge 1$;
    \item[(A3)] (mean square) $\displaystyle\int_{T}^{2T}E_{u}(t)^{2}\,dt\ll T^{1+2\eta_{u}+\varepsilon}$ for $T\ge 1$, with $\alpha_{u}-1\le\eta_{u}\le\theta_{u}$.
\end{enumerate}
\end{definition}

The inequality $\eta_{u}\le\theta_{u}$ is trivial, so one can always take $\eta_{u}=\theta_{u}$. The condition $\eta_{u}\ge\alpha_{u}-1$, which we include as part of hypothesis (A3), is not restrictive: since (A2) and (A3) are upper bounds, if they hold with some $\theta_{u}$, $\eta_{u}$, they also hold with $\max(\theta_{u},\alpha_{u}-1)$ and $\max(\eta_{u},\alpha_{u}-1)$, so one can always assume it. Moreover, nothing is lost in doing so: heuristically, the jump of $S_{u}$ at an integer $n$ is $u(n)$, of size $n^{\alpha_{u}-1+\varepsilon}$, which forces $E_{u}$ to have at least that same size. In all the cases that we will consider it holds, as can be checked in the table below.

\textbf{The results of Jarník.} We now collect the results that we need on the moments of $P_{k}$. In \cite{jarnik1931a,jarnik1931b,jarnik1931c}, Jarník considers positive definite quadratic forms $Q$ in $r$ variables, the corresponding error $P_{Q}(x):=A_{Q}(x)-V_{Q}(x)$ of the number of lattice points in the ellipsoid $Q(u)\le x$ and its two averages:
\[R_{Q}(x)=\frac{1}{x}\int_{0}^{x}|P_{Q}(y)|\,dy,\qquad T_{Q}(x)=\Big(\frac{1}{x}\int_{0}^{x}P_{Q}(y)^{2}\,dy\Big)^{1/2},\]
with $R_{Q}\le T_{Q}$ by Cauchy--Schwarz. Moreover, Jarník classifies quadratic forms into what he calls \emph{rational} and \emph{irrational} forms. A form $Q$ is said to be rational if all its coefficients are integer multiples of the same number $\kappa$, regardless of whether that number is rational or irrational. A form $Q$ is said to be irrational if it is not rational. For example, $\sqrt{2}(u_{1}^{2}+u_{2}^{2})$ is rational while $u_{1}^{2}+\sqrt{2}u_{2}^{2}$ is irrational. Our case is the rational form $Q(u)=u_{1}^{2}+\dots+u_{r}^{2}$, for which $P_{Q}=P_{r}$.

\begin{theorem}[Jarník, Landau, Walfisz]\label{thm:5.2}
For the form $Q=u_{1}^{2}+\dots+u_{r}^{2}$ we have that:
\begin{enumerate}
    \item[(i)] $\displaystyle\int_{0}^{X}P_{2}(y)^{2}dy\ll X^{3/2}(\log X)^{4}$, $\displaystyle\int_{0}^{X}P_{3}(y)^{2}dy\ll X^{2}(\log X)^{2}$ and $\displaystyle\int_{0}^{X}P_{4}(y)^{2}dy\ll X^{3}$ (\cite[Satz~1]{jarnik1931a}, valid for every diagonal form).
    \item[(ii)] For $r\ge 5$, $P_{r}(X)\ll X^{r/2-1}$ (Walfisz and Landau \cite{walfisz1924,landau1924}) and, for $r=4$, $P_{4}(X)\ll X(\log X)^{2/3}$ \cite{walfisz1960}, while $P_{4}(X)=\Omega(X\log\log X)$ \cite[(IV)]{walfisz1927}.
    \item[(iii)] For every $r\ge 2$ and every sufficiently large $X$, $\int_{0}^{X}|P_{r}(y)|\,dy\gg X^{(r+3)/4}$ \cite[Satz~2]{jarnik1931a}, and, since $Q$ is rational, $\int_{0}^{X}|P_{r}(y)|\,dy\gg X^{r/2}$ \cite[Satz~3]{jarnik1931a}.
\end{enumerate}
\end{theorem}

In terms of $R_{Q}$ and $T_{Q}$, the theorem says that $T(X)\ll X^{1/4}(\log X)^{2}$ if $r=2$, $T(X)\ll X^{1/2}\log X$ if $r=3$, and that $R(X)\asymp T(X)\asymp X^{r/2-1}$ if $r\ge 4$ (for $r=4$ without a logarithmic factor, unlike the pointwise bound). The most precise asymptotic results are $\int_{0}^{X}P_{2}^{2}=cX^{3/2}+O(X\log^{2}X)$ \cite{katai1965} and $\int_{0}^{X}P_{3}^{2}=cX^{2}\log X+O(X^{2}(\log X)^{1/2})$ \cite[Satz~1]{jarnik1940}.

\begin{remark}[Irrational forms]\label{rem:5.3}
The other two works of Jarník show that the above is an arithmetic phenomenon, not a geometric one. That is, on the one hand, geometrically the error is the discrepancy between counting integer points and measuring the volume near the boundary. If the points near the boundary were grouped randomly, each one would contribute a more or less random error of $\pm 1$. Thus, since the number of points on the boundary is of order $x^{(r-1)/2}$, the error should be something like $x^{(r-1)/4}$. On the other hand, if $Q$ is rational, then $Q=\kappa Q'$, so we can focus on counting the integer points in $Q'(u)\le x/\kappa$. Consequently, we can assume that the values of $Q(u)$ are integers, so that $A_{Q}(x)$ is constant between two integers and at each integer $n$ it jumps by an amount $r_{r}(n)$ which is of size $\asymp n^{r/2-1}$ on average, while the volume $V_{Q}(x)$ grows continuously. Therefore, the error must be at least of order $x^{r/2-1}$, which would give $R_{Q}(x)\gg x^{r/2-1}$. In other words, if the quadratic form is irrational, then there cannot be large jumps because the values of $Q(u)$ do not cluster at integers, which allows the error to be smaller. It is the struggle between which of these two heuristics dominates that decides here.

Jarník proved that, for diagonal forms $Q=\sum\alpha_{j}u_{j}^{2}$ with $r\ge 4$, we have, for almost every choice of the coefficients, $R_{Q}(x)\ll x^{(r-1)/4}(\log x)^{(3+3r)/2}$ \cite[Hauptsatz, part~3]{jarnik1931b}, that is, the average is again of the order of the square root of the volume of the boundary, as for $r=2,3$. In turn, he proved that for every irrational diagonal form with $r\ge 4$, $R_{Q}(x)=o(x^{r/2-1})$, and that this bound cannot be improved uniformly \cite[Sätze 1 and 2]{jarnik1931c}. For rational forms, on the other hand, $R\asymp x^{r/2-1}$ and the error cannot be reduced by averaging. This is the reason why, with a factor $r_{i}$ with $i\ge 4$, the hyperbola method does not gain anything in that factor but, in exchange, allows us to reach the optimal error.
\end{remark}

Combining Theorem \ref{thm:5.2} with the classical results for the divisor problem \cite{cramer1922,tong1956} and with Theorem~\ref{thm:4.1}, we obtain the following admissible parameters:
\begin{center}
\begin{tabular}{c|c|c|c|c|l}
$u$ & $\alpha_{u}$ & $\kappa_{u}$ & $\theta_{u}$ & $\eta_{u}$ & References \\ \hline
$r_{2}$ & $1$ & $1$ & $131/416$ & $1/4$ & \cite{huxley2003,landau1923,cramer1922} \\
$d$ & $1$ & $2$ & $131/416$ & $1/4$ & \cite{huxley2003,cramer1922,tong1956} \\
$r_{3}$ & $3/2$ & $1$ & $21/32$ & $1/2$ & \cite{heath_brown1999,jarnik1931a} \\
$r_{4}$ & $2$ & $1$ & $1$ (with $(\log t)^{2/3}$) & $1$ & \cite{walfisz1960,jarnik1931a} \\
$r_{i}$, $i\ge 5$ & $i/2$ & $1$ & $i/2-1$ & $i/2-1$ & \cite{walfisz1924,landau1924} \\
$h$ of degree $2A\ge 4$ & $1$ & $\kappa_{h}$ & $\theta_{h}$ (Corollary~\ref{cor:4.5}(i)) & $\theta_{h}$ & Corollary~\ref{cor:4.5}
\end{tabular}
\end{center}
In the last row, $h$ is the coefficient of $Z_{2}^{a_{2}}\zeta^{2j}$ with $A=a_{2}+j\ge 2$, $\kappa_{h}=a_{2}+2j$ and $\theta_{h}$ is the exponent of Corollary~\ref{cor:4.5}(i), that is, $\theta_{h}=1/2$ if $A=2$, $\theta_{h}=3/5$ if $A=3$ and $\theta_{h}=1-\frac{3}{2(A+1)}$ if $A\ge 4$. In all cases (A1) holds, since $r_{i}(n)\ll n^{i/2-1+\varepsilon}$, $d(n)\ll n^{\varepsilon}$ and $h(n)\ll n^{\varepsilon}$.

\subsection{General lemmas}\label{sub:5.2}

The first lemma allows us to pass from the continuous mean square to the mean over the points $x/l$.

\begin{lemma}\label{lem:5.4}
Let $u$ have admissible parameters $(\alpha_{u},\theta_{u},\eta_{u})$. For $x\ge 1$ and $1/2\le l_{0}\le x/2$ we have that:
\[\sum_{l_{0}<l\le 2l_{0}}E_{u}\Big(\frac{x}{l}\Big)^{2}\ll\Big(1+\frac{l_{0}^{2}}{x}\Big)\Big(\frac{x}{l_{0}}\Big)^{1+2\eta_{u}+\varepsilon}.\]
\end{lemma}

\begin{proof}
If $n\le t<n+1$, then $S_{u}(t)=S_{u}(n)$, so $E_{u}(t)-E_{u}(n)=-(M_{u}(t)-M_{u}(n))\ll n^{\alpha_{u}-1+\varepsilon}$, since $M_{u}'(t)\ll t^{\alpha_{u}-1+\varepsilon}$. Therefore, $E_{u}(n)^{2}\le 2E_{u}(t)^{2}+O(n^{2\alpha_{u}-2+\varepsilon})$ and, integrating over $[n,n+1)$, it follows that $E_{u}(n)^{2}\le 2\int_{n}^{n+1}E_{u}^{2}(t)dt+O(n^{2\alpha_{u}-2+\varepsilon})$. In the same way, if $x/l\in[n,n+1)$, then $E_{u}(x/l)^{2}\le 2E_{u}(n)^{2}+O(n^{2\alpha_{u}-2+\varepsilon})$. Now, the points $x/l$ with $l_{0}<l\le 2l_{0}$ lie in $[x/(2l_{0}),x/l_{0})$ and are at distance at least $x/(8l_{0}^{2})$ from each other, so each interval $[n,n+1)$ contains at most $1+8l_{0}^{2}/x$ of them. Consequently, grouping the $x/l$ into intervals $[n,n+1)$ with $\lfloor x/(2l_{0}) \rfloor \le n\le \lfloor x/l_{0}\rfloor $, one sees that:
\[\sum_{l_{0}<l\le 2l_{0}}E_{u}\Big(\frac{x}{l}\Big)^{2}\ll\Big(1+\frac{l_{0}^{2}}{x}\Big)\Big(\int_{x/(2l_{0})-1}^{x/l_{0}+1}E_{u}(t)^{2}dt+\Big(\frac{x}{l_{0}}\Big)^{2\alpha_{u}-1+\varepsilon}\Big).\]
Thus, it suffices to use (A3) and to note that $2\alpha_{u}-1\le 1+2\eta_{u}$ in order to obtain the result.
\end{proof}

\begin{lemma}\label{lem:5.5}
Let $u,v$ have admissible parameters, $x\ge 1$ and $1/2\le l_{0}\le x/2$. Then:
\[\sum_{l_{0}<l\le 2l_{0}}|v(l)|\,\Big|E_{u}\Big(\frac{x}{l}\Big)\Big|\ll x^{\varepsilon}\min\Big\{x^{\theta_{u}}l_{0}^{\alpha_{v}-\theta_{u}},\ \Big(1+\frac{l_{0}}{\sqrt{x}}\Big)x^{1/2+\eta_{u}}l_{0}^{\alpha_{v}-1-\eta_{u}}\Big\}.\]
\end{lemma}

\begin{proof}
The first bound follows from (A2) for $u$ and from (A1) for $v$. The second one, from the Cauchy--Schwarz inequality, from $\sum_{l\le 2l_{0}}|v(l)|^{2}\ll l_{0}^{2\alpha_{v}-1+\varepsilon}$ and from Lemma \ref{lem:5.4}:
\[\Big(l_{0}^{2\alpha_{v}-1}\Big)^{1/2}\Big(1+\frac{l_{0}^{2}}{x}\Big)^{1/2}\Big(\frac{x}{l_{0}}\Big)^{1/2+\eta_{u}}\ll\Big(1+\frac{l_{0}}{\sqrt{x}}\Big)x^{1/2+\eta_{u}}l_{0}^{\alpha_{v}-1-\eta_{u}}.\qedhere\]
\end{proof}

Observe that the second bound exhibits two regimes: if $l_{0}\le\sqrt{x}$, then the points $x/l$ are spread over integer intervals of size $1$, while if $l_{0}>\sqrt{x}$, then there are many points $x/l$ in each interval $[n,n+1)$ and we obtain the continuous mean square.

\begin{lemma}[Hyperbola method]\label{lem:5.6}
Let $f,g$ be functions with admissible parameters and $F_{f},F_{g}$ their Dirichlet series, meromorphic on $\C$. Let $x\ge 1$, $1\le y\le x$ and $L=x/y$. Then:
\[\sum_{n\le x}(f\ast g)(n)=\mathcal{M}(x)+\sum_{m\le y}f(m)E_{g}\Big(\frac{x}{m}\Big)+\sum_{l\le L}g(l)E_{f}\Big(\frac{x}{l}\Big)-E_{f}(y)E_{g}(L)+O\big(x^{\varepsilon}(\mathcal{T}_{f}+\mathcal{T}_{g})\big),\]
where $\mathcal{M}(x)$ is a finite linear combination of functions $x^{\rho}(\log x)^{k}$, with $\rho$ a pole of $F_{f}$ or of $F_{g}$, which does not depend on $y$, and
\[\mathcal{T}_{f}=x^{\eta_{f}}L^{\alpha_{g}-\eta_{f}},\qquad \mathcal{T}_{g}=x^{\eta_{g}}y^{\alpha_{f}-\eta_{g}}.\]
\end{lemma}

\begin{proof}
Grouping the pairs $(m,l)$ with $ml\le x$ according to $m\le y$ or $m>y$, we obtain that:
\begin{equation}\label{eq:5.1}
\sum_{n\le x}(f\ast g)(n)=\sum_{m\le y}f(m)S_{g}\Big(\frac{x}{m}\Big)+\sum_{l\le L}g(l)S_{f}\Big(\frac{x}{l}\Big)-S_{f}(y)S_{g}(L).
\end{equation}
Writing $S_{g}=M_{g}+E_{g}$ in the first sum and $S_{f}=M_{f}+E_{f}$ in the second one, the two sums with $E_{g}(x/m)$ and $E_{f}(x/l)$ of the statement appear, so it only remains to treat the sums $\Sigma_{1}=\sum_{m\le y}f(m)M_{g}(x/m)$ and $\Sigma_{2}=\sum_{l\le L}g(l)M_{f}(x/l)$. For these we apply Abel's summation formula. Let us start with $\Sigma_{1}$:
\[\Sigma_{1}=S_{f}(y)M_{g}(L)+\int_{1}^{y}S_{f}(t)\,\frac{x}{t^{2}}\,M_{g}'\Big(\frac{x}{t}\Big)dt.\]
Substituting now $S_{f}=M_{f}+E_{f}$, we have that:
\[\Sigma_{1}=M_{f}(y)M_{g}(L)+E_{f}(y)M_{g}(L)+\int_{1}^{y}M_{f}(t)\,\frac{x}{t^{2}}\,M_{g}'\Big(\frac{x}{t}\Big)dt+J_{f}\quad \text{with} \quad J_{f}=\int_{1}^{y}E_{f}(t)\,\frac{x}{t^{2}}\,M_{g}'\Big(\frac{x}{t}\Big)dt.\]
In the same way, interchanging the roles of $f$ and $g$ as well as of $y$ and $L$, we deduce that:
\[\Sigma_{2}=M_{g}(L)M_{f}(y)+E_{g}(L)M_{f}(y)+\int_{1}^{L}M_{g}(t)\,\frac{x}{t^{2}}\,M_{f}'\Big(\frac{x}{t}\Big)dt+J_{g} \quad \text{with} \quad J_{g}=\int_{1}^{L}E_{g}(t)\,\frac{x}{t^{2}}\,M_{f}'\Big(\frac{x}{t}\Big)dt.\]
On the other hand, $S_{f}(y)S_{g}(L)=M_{f}(y)M_{g}(L)+E_{f}(y)M_{g}(L)+M_{f}(y)E_{g}(L)+E_{f}(y)E_{g}(L)$, so when subtracting it from $\Sigma_{1}+\Sigma_{2}$ the cross terms $E_{f}(y)M_{g}(L)$ and $M_{f}(y)E_{g}(L)$ cancel, and only $M_{f}(y)M_{g}(L)-E_{f}(y)E_{g}(L)$ remains. Thus:
\[\sum_{n\le x}(f\ast g)(n)=\mathcal{M}_{0}(x,y)+\sum_{m\le y}f(m)E_{g}\Big(\frac{x}{m}\Big)+\sum_{l\le L}g(l)E_{f}\Big(\frac{x}{l}\Big)-E_{f}(y)E_{g}(L)+J_{f}+J_{g},\]
with:
\[\mathcal{M}_{0}(x,y)=M_{f}(y)M_{g}(L)+\int_{1}^{y}M_{f}(t)\,\frac{x}{t^{2}}\,M_{g}'\Big(\frac{x}{t}\Big)dt+\int_{1}^{L}M_{g}(t)\,\frac{x}{t^{2}}\,M_{f}'\Big(\frac{x}{t}\Big)dt.\]
First, let us see that $\mathcal{M}_{0}$ does not depend on $y$. Differentiating with respect to $y$ and using the fundamental theorem of calculus, we see that the first term gives $M_{f}'(y)M_{g}(L)-\frac{x}{y^{2}}M_{f}(y)M_{g}'(L)$, the first integral gives $\frac{x}{y^{2}}M_{f}(y)M_{g}'(L)$ and the second one gives $-\frac{x}{y^{2}}M_{g}(L)\frac{x}{L^{2}}M_{f}'\big(\frac{x}{L}\big)=-M_{g}(L)M_{f}'(y)$. Therefore, the sum is zero, so we can evaluate at $y=1$, obtaining:
\[\mathcal{M}_{0}(x)=M_{f}(1)M_{g}(x)+\int_{1}^{x}M_{g}\Big(\frac{x}{u}\Big)M_{f}'(u)\,du,\]
after the change of variable $u=x/t$. Since $M_{f}(u)$ and $M_{g}(u)$ are finite combinations of terms of the form $u^{\rho}(\log u)^{k}$ with $\rho$ a pole of $F_{f}$ or of $F_{g}$, the integral can be computed explicitly: $\int_{1}^{x}(x/u)^{\rho'}u^{\rho-1}(\log)\cdots du$ is a combination of terms $x^{\rho}(\log x)^{k}$ and $x^{\rho'}(\log x)^{k'}$. Therefore, $\mathcal{M}_{0}$ is of the form of the statement.

Finally, let us bound the integrals $J_{f}$ and $J_{g}$. We write $M_{g}(t)=\sum c_{\rho,k}t^{\rho}(\log t)^{k}$, so that $M_{g}'(t)$ is a combination of terms $t^{\rho-1}(\log t)^{k'}$ with $\Re\rho\le\alpha_{g}$. It suffices to treat one of the summands, for which the integrand of $J_{f}$ is:
\[E_{f}(t)\,\frac{x}{t^{2}}\Big(\frac{x}{t}\Big)^{\rho-1}\Big(\log\frac{x}{t}\Big)^{k'}=x^{\rho}\,E_{f}(t)\,t^{-1-\rho}\Big(\log\frac{x}{t}\Big)^{k'}.\]
By (A3) and the Cauchy--Schwarz inequality, we have $\int_{T}^{2T}|E_{f}|\le\big(T\int_{T}^{2T}E_{f}^{2}\big)^{1/2}\ll T^{1+\eta_{f}+\varepsilon}$, so that, summing over dyadic intervals:
\[\int_{1}^{\infty}|E_{f}(t)|\,t^{-1-\Re\rho}\,dt\ll\sum_{k=0}^{\infty} 2^{k(\eta_{f}-\Re\rho+\varepsilon)}.\]
\begin{itemize}
    \item If $\eta_{f}<\Re\rho$, the integral over $[1,\infty)$ converges absolutely. Expanding $(\log x-\log t)^{k'}$ by the binomial theorem, we see that $x^{\rho}\int_{1}^{\infty}E_{f}(t)t^{-1-\rho}(\log\frac{x}{t})^{k'}dt$ is a combination of terms $x^{\rho}(\log x)^{j}$ with constant coefficients, which we include in $\mathcal{M}$, since they do not depend on $y$. On the other hand, the tail is $x^{\rho}\int_{y}^{\infty}\ll x^{\Re\rho+\varepsilon}y^{\eta_{f}-\Re\rho}$.
    \item If $\eta_{f}\ge\Re\rho$, we bound directly by $x^{\rho}\int_{1}^{y}\ll x^{\Re\rho+\varepsilon}y^{\eta_{f}-\Re\rho}$.
\end{itemize}
In both cases, since $\Re\rho\le\alpha_{g}$ and $L\ge 1$, we have:
\[x^{\Re\rho}y^{\eta_{f}-\Re\rho}=x^{\eta_{f}}L^{\Re\rho-\eta_{f}}\le x^{\eta_{f}}L^{\alpha_{g}-\eta_{f}}=\mathcal{T}_{f}.\]
Analogously, $J_{g}$ is a term of $\mathcal{M}$ plus $O(x^{\varepsilon}\mathcal{T}_{g})$ with $\mathcal{T}_{g}=x^{\eta_{g}}y^{\alpha_{f}-\eta_{g}}$. Therefore, taking $\mathcal{M}=\mathcal{M}_{0}$ plus the terms coming from $J_{f}$ and $J_{g}$, we obtain the statement.
\end{proof}
The following lemma allows us to identify the main terms with the residues of $F(s)x^{s}s^{-1}$ without the need to compute $\mathcal{M}(x)$ explicitly.

\begin{lemma}\label{lem:5.7}
Let $F(s)=\sum_{n\ge1}a(n)n^{-s}$ be a Dirichlet series absolutely convergent in $\Re(s)>\sigma_{a}$ which extends to a meromorphic function on $\C$ with a finite number of poles in $\Re(s)>e$, where $e\ge 0$. Suppose that:
\[\sum_{n\le x}a(n)=\mathcal{M}(x)+O(x^{e}),\quad \text{for every} \ x\ge 1,\]
where $\mathcal{M}(x)=\sum_{(\rho,k)}c_{\rho,k}x^{\rho}(\log x)^{k}$ is a finite linear combination, with $\rho\in\C$ and $k\in\N$. Then there exists $K\ge 0$ such that:
\[\mathcal{M}(x)=\sum_{\Re(\rho)>e}\Res_{s=\rho}\Big(F(s)\frac{x^{s}}{s}\Big)+O\big(x^{e}(\log x)^{K}\big),\]
where $\rho$ runs over the poles of $F$ with $\Re(\rho)>e$.
\end{lemma}

\begin{proof}
First, let us note that for a function $\phi$ locally integrable on $[1,\infty)$ with $\phi(x)\ll x^{c}(\log x)^{K}$, its Mellin transform $\widehat{\phi}(s)=\int_{1}^{\infty}\phi(x)x^{-s-1}dx$ converges absolutely and is holomorphic in $\Re(s)>c$ because it converges uniformly on compact sets. On the other hand, we will use three computations.

\emph{(a) Transform of $\Sigma(x)=\sum_{n\le x}a(n)$.} For $\Re(s)>\max(\sigma_{a},0)$, we have that:
\[\widehat{\Sigma}(s)=\int_{1}^{\infty}\sum_{n\le x}a(n)\,x^{-s-1}dx=\sum_{n\ge1}a(n)\int_{n}^{\infty}x^{-s-1}dx=\frac{1}{s}\sum_{n\ge1}\frac{a(n)}{n^{s}}=\frac{F(s)}{s},\]
where the interchange of sum and integral is justified because $\sum_{n}|a(n)|\int_{n}^{\infty}x^{-\sigma-1}dx=\sigma^{-1}\sum_{n}|a(n)|n^{-\sigma}$ converges.

\emph{(b) Transform of $x^{\rho}(\log x)^{k}$.} With the change $x=e^{u}$, for $\Re(s)>\Re(\rho)$, we have that:
\[\int_{1}^{\infty}x^{\rho}(\log x)^{k}x^{-s-1}dx=\int_{0}^{\infty}u^{k}e^{-(s-\rho)u}du=\frac{k!}{(s-\rho)^{k+1}}.\]

\emph{(c) Transform of a residue.} Let $\rho$ be a pole of $F(s)/s$ and let $\sum_{j=1}^{J}b_{j}(s-\rho)^{-j}$ be the principal part of $F(s)/s$ at $\rho$. Since $x^{s}=x^{\rho}\sum_{l\ge0}\frac{(\log x)^{l}}{l!}(s-\rho)^{l}$, we have:
\[\Res_{s=\rho}\Big(F(s)\frac{x^{s}}{s}\Big)=x^{\rho}\sum_{j=1}^{J}b_{j}\frac{(\log x)^{j-1}}{(j-1)!},\]
and, by (b), its Mellin transform is $\sum_{j=1}^{J}b_{j}(s-\rho)^{-j}$, that is, exactly the principal part of $F(s)/s$ at $\rho$.

Let now $\mathcal{R}(x)=\sum_{\Re\rho>e}\Res_{s=\rho}(F(s)x^{s}/s)$, which is a finite sum by hypothesis, and let $\mathcal{N}=\mathcal{M}-\mathcal{R}$. On the one hand, $\mathcal{N}$ is a finite linear combination of the form $\sum d_{\rho,k}x^{\rho}(\log x)^{k}$ and, by (b), for $\Re(s)$ large enough, we have:
\[\widehat{\mathcal{N}}(s):=\Delta(s)=\sum_{(\rho,k)}d_{\rho,k}\frac{k!}{(s-\rho)^{k+1}},\]
which is a rational function. On the other hand, $\mathcal{N}=(\Sigma-\mathcal{R})-(\Sigma-\mathcal{M})$, so, for $\Re(s)$ large enough, by (a) and (c), we have that:
\[\Delta(s)=\Big(\frac{F(s)}{s}-\sum_{\Re\rho>e}\mathrm{PP}_{\rho}(s)\Big)-\widehat{\Sigma-\mathcal{M}}(s),\]
where $\mathrm{PP}_{\rho}$ denotes the principal part of $F(s)/s$ at $\rho$. The first bracket is meromorphic on $\C$ and holomorphic in $\Re(s)>e$, since we have removed from $F(s)/s$ all its principal parts in that half-plane (the possible pole of $1/s$ at $s=0$ is not in it, because $e\ge 0$). The second term is holomorphic in $\Re(s)>e$ by the initial observation, since $\Sigma-\mathcal{M}\ll x^{e}$. Thus, the rational function $\Delta$ coincides on a half-plane $\Re(s)>\sigma_{1}$ with a function holomorphic in $\Re(s)>e$ and, by the identity theorem, $\Delta$ has no poles in $\Re(s)>e$. Since the partial fraction decomposition is unique (the coefficient of $(s-\rho)^{-k-1}$ is determined by the Laurent expansion of $\Delta$ at $\rho$), it follows that $d_{\rho,k}=0$ whenever $\Re(\rho)>e$. Therefore, $\mathcal{N}(x)=\sum_{\Re\rho\le e}d_{\rho,k}x^{\rho}(\log x)^{k}\ll x^{e}(\log x)^{K}$, with $K$ the largest $k$ that appears, which is what we wanted to prove.
\end{proof}

Finally, we are going to present a lower bound which shows that, when there is a factor $Z_{i}$, the error cannot be smaller than $x^{i/2-1}$. The reason is that $\sum_{n\le x}a(n)$ is a step function that jumps by $a(n)$ at each integer $n$, while the main terms are continuous.

\begin{proposition}[An $\Omega$-result]\label{prop:5.8}
Let $i\ge 2$, $a=i/2$ and $h\ge 0$ an arithmetic function with $h(1)>0$. Let $M:[1,\infty)\to\C$ be any continuous function (for example, the sum of the residues of $F(s)x^{s}s^{-1}$ with $F=Z_{i}H$) and $E(x)=\sum_{n\le x}(r_{i}\ast h)(n)-M(x)$. Then there exists $c>0$ such that, for every sufficiently large $x$, we have:
\[\sup_{x/2-1\le t\le x}|E(t)|\ge c\,x^{a-1}.\]
In particular, $E(x)=\Omega(x^{a-1})$.
\end{proposition}

\begin{proof}
Let $a(n)=(r_{i}\ast h)(n)$. For each integer $n\ge 2$, the function $S(t)=\sum_{m\le t}a(m)$ is constant on $[n-1,n)$ and equals $S(n)=S(n-1)+a(n)$ at $t=n$. Since $M$ is continuous at $n$, we have:
\[\lim_{t\to n^{-}}E(t)=S(n-1)-M(n)=E(n)-a(n).\]
Therefore, $a(n)\le|E(n)|+\sup_{n-1\le t<n}|E(t)|\le 2\sup_{n-1\le t\le n}|E(t)|$. In turn, since $h\ge0$ and $r_{i}\ge 0$, $a(n)=\sum_{lm=n}h(l)r_{i}(m)\ge h(1)r_{i}(n)$. Once we know this, we have to prove that $r_{i}(n)$ is large for infinitely many $n$, and we will have the result we want. To this end, let us fix $x\ge 2$ and observe that, by the trivial bound $P_{i}(x)\ll x^{(i-1)/2}$, we have that:
\[\sum_{x/2<n\le x}r_{i}(n)=V_{i}\big(1-2^{-i/2}\big)x^{i/2}+O\big(x^{(i-1)/2}\big).\]
Now, in the interval $(x/2,x]$ there are at most $x/2+1\le x$ integers, so the maximum of the $r_{i}(n)$ is at least of the order of the average. That is, there exists $n_{x}\in(x/2,x]$ such that $r_{i}(n_{x})\ge\frac{V_{i}}{2}(1-2^{-i/2})x^{i/2-1}$ for $x$ large enough. In this way, combining everything, taking $n=n_{x}$ and noting that $[n_{x}-1,n_{x}]\subset[x/2-1,x]$:
\[\sup_{x/2-1\le t\le x}|E(t)|\ge\frac{a(n_{x})}{2}\ge\frac{h(1)}{2}\,r_{i}(n_{x})\ge c\,x^{a-1} \quad \text{with} \quad c=\frac{h(1)V_{i}}{4}\big(1-2^{-i/2}\big)>0.\]
Finally, if $t\in[x/2-1,x]$ and $x\ge 4$, then $t\asymp x$, so that $|E(t)|\gg t^{a-1}$ for a sequence of values $t\to\infty$, that is, $E(t)=\Omega(t^{a-1})$.
\end{proof}

Observe that the argument only uses that $\sum_{n\le x}a(n)$ is a step function and $M$ is continuous, so that the exponent cannot be improved by any method that approximates $\sum_{n\le x}a(n)$ by a continuous function. In particular, the proposition also applies when the maximal index appears several times (for example, $F=Z_{i}^{2}$, with $h=r_{i}$), but then it only gives $\Omega(x^{a-1})$, far from the upper bound for the error. In turn, this result gives meaning to the term $O(x^{a-1+\varepsilon})$ that appeared in the truncated summation formula of Theorem \ref{thm:2.2}, making it expected that this term is necessary and cannot be omitted.

\subsection{Convolutions with a factor $r_{i}$ with $i\ge 4$}\label{sub:5.3}

Let $F(s)=Z_{i}(s)H(s)$ with $i\ge 4$, where $H$ is a product of factors $Z_{j}$ with $2\le j<i$ and $\zeta^{2}$ (including the case $H=1$). Let $a(n)$ be the coefficients of the Dirichlet series of $F(s)$ and $h(n)$ the respective coefficients of $H(s)$. Finally, let $a=i/2$ and let $\alpha_{H}$, $\kappa_{H}$ be the real part and the order of the dominant pole of $H(s)$, that is, $\alpha_{H}=\max(j/2)$, $1$ if only factors $Z_{2}$ and $\zeta^{2}$ appear, and $(\alpha_{H},\kappa_{H}):=(0,0)$ if $H=1$. In this way, we have a product in which the maximal index $i$ appears only once and $\alpha_{H}<a$.

\begin{theorem}\label{thm:5.9}
With the above notation, for every $\varepsilon>0$ we have that:
\begin{enumerate}
    \item[(a)] If $i\ge 5$ and $\alpha_{H}<a-1$ (that is, all the $j$ satisfy $j\le i-3$) or $i=4$ and $H=1$, then:
    \[\sum_{n\le x}a(n)=\frac{\pi^{i/2}}{\Gamma(i/2+1)}H\Big(\frac{i}{2}\Big)x^{i/2}+O\big(x^{i/2-1}\big),\]
    and the error is $\Omega(x^{i/2-1})$. In particular, by Proposition \ref{prop:5.8}, the error is optimal. Note moreover that, if $H=1$, the classical result of Walfisz and Landau \cite{walfisz1924,landau1924} is recovered.
    \item[(b)] If $i\ge 4$ and $\alpha_{H}=a-1$, then:
    \[\sum_{n\le x}a(n)=\frac{\pi^{i/2}}{\Gamma(i/2+1)}H\Big(\frac{i}{2}\Big)x^{i/2}+O\big(x^{i/2-1}(\log x)^{\kappa_{H}+\nu_{i}}\big),\qquad \nu_{4}=\tfrac{2}{3},\ \nu_{i}=0\ (i\ge 5),\]
    and the error is $\Omega(x^{i/2-1})$. Therefore, by Proposition \ref{prop:5.8}, the error is optimal up to powers of $\log x$.
    \item[(c)] Suppose now that $i\ge 4$ and $a-1<\alpha_{H}<a$. Let $(\alpha_{H},\theta_{H},\eta_{H})$ be admissible parameters for $h$. Then:
    \[\sum_{n\le x}a(n)=\sum_{\Re\rho>\vartheta}\Res_{s=\rho}\Big(F(s)\frac{x^{s}}{s}\Big)+O(x^{\vartheta+\varepsilon}),\qquad \vartheta=\min(\vartheta_{\mathrm{p}},\vartheta_{\mathrm{m}}),\]
    where:
    \[\vartheta_{\mathrm{p}}=\theta_{H}+\frac{(a-\theta_{H})(\alpha_{H}-\theta_{H})}{1+\alpha_{H}-\theta_{H}},\qquad \vartheta_{\mathrm{m}}=\alpha_{H}-\frac{(\alpha_{H}-a+1)(\alpha_{H}-\frac{1}{2}-\eta_{H})}{\alpha_{H}-\eta_{H}},\]
    the latter only if $\eta_{H}\le\min\big(\alpha_{H}-\frac{1}{2},\,a-1\big)$; otherwise, $\vartheta=\vartheta_{\mathrm{p}}$.
\end{enumerate}
\end{theorem}

\begin{proof}
\emph{(a) and (b).} In these cases, we will see that it is not necessary to use the hyperbola method in order to average afterwards, since with the trivial bounds we already obtain the optimal error. To this end, we will use that $h\ge 0$, that $H(\sigma)=\sum_{l}h(l)l^{-\sigma}$ converges for $\sigma>\alpha_{H}$ and that $H$ has at $\alpha_{H}$ a pole of order $\kappa_{H}$, so that there exists $C>0$ such that:
\[H(\sigma)\le C(\sigma-\alpha_{H})^{-\kappa_{H}}\qquad(\alpha_{H}<\sigma\le\alpha_{H}+1).\]
From this we obtain, using Rankin's trick, the three bounds that we need for the partial sums of the form $h(l)l^{-k}$. Let $x\ge 2$ and $\delta=1/\log x$; since $h\ge 0$, we can multiply each term by a factor $\ge 1$ and complete the sum, obtaining:
\begin{equation}\label{eq:5.2}
\begin{aligned}
\sum_{l\le x}\frac{h(l)}{l^{\alpha_{H}}}&\le\sum_{l\ge 1}\frac{h(l)}{l^{\alpha_{H}}}\Big(\frac{x}{l}\Big)^{\delta}=x^{\delta}H(\alpha_{H}+\delta)\le eC(\log x)^{\kappa_{H}},\\
\sum_{l>x}\frac{h(l)}{l^{a}}&\le\sum_{l\ge 1}\frac{h(l)}{l^{a}}\Big(\frac{l}{x}\Big)^{a-\alpha_{H}-\delta}=x^{\alpha_{H}+\delta-a}H(\alpha_{H}+\delta)\le eC\,x^{\alpha_{H}-a}(\log x)^{\kappa_{H}},\\
S_{h}(x)&\le\sum_{l\ge 1}h(l)\Big(\frac{x}{l}\Big)^{\alpha_{H}+\delta}=x^{\alpha_{H}+\delta}H(\alpha_{H}+\delta)\le eC\,x^{\alpha_{H}}(\log x)^{\kappa_{H}},
\end{aligned}
\end{equation}
where in the second line we have used that $a-\alpha_{H}-\delta>0$ for $x$ large enough. Next, since $S_{r_{i}}(t)=R_{i}(t)-1=V_{i}t^{a}+P_{i}(t)-1$ for $t\ge 1$, expanding we see that:
\[\sum_{n\le x}a(n)=\sum_{l\le x}h(l)S_{r_{i}}\Big(\frac{x}{l}\Big)=V_{i}x^{a}\sum_{l\le x}\frac{h(l)}{l^{a}}+\sum_{l\le x}h(l)P_{i}\Big(\frac{x}{l}\Big)-S_{h}(x).\]
\emph{First term.} Since $\alpha_{H}<a$, the series $H(a)$ converges and, by the second line of \eqref{eq:5.2},
\[V_{i}x^{a}\sum_{l\le x}\frac{h(l)}{l^{a}}=V_{i}H(a)x^{a}-V_{i}x^{a}\sum_{l>x}\frac{h(l)}{l^{a}}=V_{i}H(a)x^{a}+O\big(x^{\alpha_{H}}(\log x)^{\kappa_{H}}\big).\]
\emph{Third term.} By the third line of \eqref{eq:5.2}, $S_{h}(x)\ll x^{\alpha_{H}}(\log x)^{\kappa_{H}}$.

\emph{Central term.} By Theorem \ref{thm:5.2}(ii), $|P_{i}(t)|\ll t^{a-1}(\log(t+2))^{\nu_{i}}$, so:
\[\Big|\sum_{l\le x}h(l)P_{i}\Big(\frac{x}{l}\Big)\Big|\ll x^{a-1}(\log x)^{\nu_{i}}\sum_{l\le x}\frac{h(l)}{l^{a-1}}.\]
If $\alpha_{H}<a-1$, the last sum is bounded by $H(a-1)<\infty$. On the other hand, if $\alpha_{H}=a-1$, by the first line of \eqref{eq:5.2} this sum is $\ll(\log x)^{\kappa_{H}}$, giving rise to the factor $x^{\alpha_{H}}(\log x)^{\kappa_{H}+\nu_{i}}$.

\emph{(c).} Before moving on to this case, let us note that the third line of \eqref{eq:5.2} gives us $S_{h}(t)\ll t^{\alpha_H+\varepsilon}$, while $M_{h}(t)\ll t^{\alpha_{H}+\varepsilon}$ by definition of $\alpha_{H}$, so it follows that $E_{h}(t)\ll t^{\alpha_H+\varepsilon}$. That is, $\theta_{H}\le \alpha_{H}<a$. In short, we have the following chain of inequalities:
\[\alpha_{H}-1\le \eta_{H}\le \theta_{H}\le \alpha_{H}<a.\]
We are now in a position to apply Lemma \ref{lem:5.6} with $f=r_{i}$, $g=h$ and with a parameter $1\le y\le x$ that we will choose at the end. Likewise, let $L=x/y$. By Theorem \ref{thm:5.2}(ii), $E_{r_{i}}(t)\ll t^{a-1+\varepsilon}$ for $t\ge 1$, so we can take $\alpha_{f}=a$ and $\theta_{f}=\eta_{f}=a-1$. Thus:
\[\sum_{n\le x}a(n)=\mathcal{M}(x)+\Sigma_{1}+\Sigma_{2}-E_{r_{i}}(y)E_{h}(L)+O\big(x^{\varepsilon}(\mathcal{T}_{f}+\mathcal{T}_{g})\big),\]
with $\Sigma_{1}=\sum_{l\le L}h(l)E_{r_{i}}(x/l)$, $\Sigma_{2}=\sum_{m\le y}r_{i}(m)E_{h}(x/m)$, $\mathcal{T}_{f}=x^{a-1}L^{\alpha_{H}-a+1}$ and $\mathcal{T}_{g}=x^{\eta_{H}}y^{a-\eta_{H}}$.

\emph{The sum $\Sigma_{1}$.} By Theorem \ref{thm:5.2}(ii) and by (A1) for $h$, we have $E_{r_{i}}(x/l)\ll(x/l)^{a-1+\varepsilon}$ and $h(l)\ll l^{\alpha_{H}-1+\varepsilon}$, so, since $\alpha_{H}-a+1+\varepsilon>0$, we have:
\[\Sigma_{1}\ll x^{a-1+\varepsilon}\sum_{l\le L}l^{\alpha_{H}-a+\varepsilon}\ll x^{a-1+\varepsilon}L^{\alpha_{H}-a+1+\varepsilon}\ll x^{\alpha_{H}+\varepsilon}y^{a-1-\alpha_{H}},\]
which is of the same order of magnitude as $x^{\varepsilon}\mathcal{T}_{f}$.

\emph{The sum $\Sigma_{2}$.} We decompose it into $O(\log x)$ dyadic intervals of the form $m_{0}<m\le 2m_{0}$, with $m_{0}=2^{k-1}$, $k\ge 0$ and $1/2\le m_{0}\le y/2$. By Lemma \ref{lem:5.5} with $u=h$ and $v=r_{i}$, so that $\alpha_{v}=a$, we have that:
\[\sum_{m_{0}<m\le 2m_{0}}r_{i}(m)\Big|E_{h}\Big(\frac{x}{m}\Big)\Big|\ll x^{\varepsilon}\min\Big\{x^{\theta_{H}}m_{0}^{\,a-\theta_{H}},\ \Big(1+\frac{m_{0}}{\sqrt{x}}\Big)x^{1/2+\eta_{H}}m_{0}^{\,a-1-\eta_{H}}\Big\}.\]
For $m_{0}\le\sqrt{x}$, the second term of the minimum is $\ll x^{1/2+\eta_{H}}m_{0}^{\,a-1-\eta_{H}}$, while for $m_{0}>\sqrt{x}$ it is $\ll x^{\eta_{H}}m_{0}^{\,a-\eta_{H}}$. Now, since $\sum_{k}\min(A_{k},B_{k})\le\min\big(\sum_{k}A_{k},\sum_{k}B_{k}\big)$, it suffices to sum each of the two bounds separately.
\begin{itemize}
    \item Pointwise bound: the exponent $a-\theta_{H}$ is positive, so the sum is dominated by the last dyadic block and is:
    \[\sum_{m_{0}}x^{\theta_{H}}m_{0}^{\,a-\theta_{H}}\ll x^{\theta_{H}}y^{\,a-\theta_{H}}.\]
    \item Bound in mean: suppose $\eta_{H}\le a-1$, so that the exponent $a-1-\eta_{H}$ is non-negative (if it is zero, the sum over the dyadic blocks only produces a factor $\log x$, which is absorbed into $x^{\varepsilon}$). If $y\le\sqrt{x}$, all the blocks satisfy $m_{0}\le\sqrt{x}$ and the sum is $\ll x^{1/2+\eta_{H}}y^{\,a-1-\eta_{H}}$. If $y>\sqrt{x}$, the blocks with $m_{0}\le\sqrt{x}$ contribute $\ll x^{1/2+\eta_{H}}x^{(a-1-\eta_{H})/2}=x^{(a+\eta_{H})/2}$ and the blocks with $\sqrt{x}<m_{0}\le y/2$ contribute $\ll x^{\eta_{H}}y^{\,a-\eta_{H}}$, which is greater than or equal to the previous one, since $y^{a-\eta_{H}}\ge x^{(a-\eta_{H})/2}$.
\end{itemize}
In short, if $\eta_{H}\le a-1$, we have that:
\[\Sigma_{2}\ll x^{\varepsilon}\min\big\{x^{\theta_{H}}y^{\,a-\theta_{H}},\ \Psi(y)\big\},\qquad \Psi(y)=\begin{cases}x^{1/2+\eta_{H}}y^{\,a-1-\eta_{H}}, & y\le\sqrt{x},\\ x^{\eta_{H}}y^{\,a-\eta_{H}}, & y>\sqrt{x}.\end{cases}\]
If, on the contrary, $\eta_{H}>a-1$, we simply take the trivial bound $\Sigma_{2}\ll x^{\theta_{H}+\varepsilon}y^{\,a-\theta_{H}}$.

\emph{The remaining terms.} By (A2), $|E_{r_{i}}(y)E_{h}(L)|\ll x^{\varepsilon}y^{a-1}L^{\theta_{H}}=x^{\theta_{H}+\varepsilon}y^{a-1-\theta_{H}}$, and its quotient with the bound for $\Sigma_{1}$ is $(x/y)^{\theta_{H}-\alpha_{H}}=L^{\theta_{H}-\alpha_{H}}\le 1$, so that it is less than or equal to the bound for $\Sigma_{1}$. On the other hand, $\mathcal{T}_{g}=x^{\eta_{H}}y^{a-\eta_{H}}$ is less than or equal to the two bounds for $\Sigma_{2}$. Indeed, its quotient with the pointwise bound is $(y/x)^{\theta_{H}-\eta_{H}}\le 1$, since $\eta_{H}\le\theta_{H}$, while its quotient with $\Psi(y)$ is $y/\sqrt{x}\le 1$ if $y\le\sqrt{x}$ and equal to $1$ if $y>\sqrt{x}$.

\emph{Choice of $y$.} Putting everything together, the error is:
\[\ll x^{\varepsilon}\Big(x^{\alpha_{H}}y^{\,a-1-\alpha_{H}}+\min\big\{x^{\theta_{H}}y^{\,a-\theta_{H}},\ \Psi(y)\big\}\Big),\]
where the first term is decreasing in $y$ (since $\alpha_{H}>a-1$) and the other two are increasing. Let us set $y=x^{\lambda}$ and see what happens in each case:
\begin{itemize}
    \item Equating $x^{\alpha_{H}}y^{a-1-\alpha_{H}}$ with $x^{\theta_{H}}y^{a-\theta_{H}}$, we obtain $y^{1+\alpha_{H}-\theta_{H}}=x^{\alpha_{H}-\theta_{H}}$, that is, $\lambda=\frac{\alpha_{H}-\theta_{H}}{1+\alpha_{H}-\theta_{H}}\in(0,1)$. In this case, the error is $x^{\theta_{H}+\lambda(a-\theta_{H})+\varepsilon}=x^{\vartheta_{\mathrm{p}}+\varepsilon}$.
    \item If $\eta_{H}\le a-1$, equating $x^{\alpha_{H}}y^{a-1-\alpha_{H}}$ with $x^{1/2+\eta_{H}}y^{a-1-\eta_{H}}$, we obtain $y^{\alpha_{H}-\eta_{H}}=x^{\alpha_{H}-1/2-\eta_{H}}$, that is, $\lambda=\frac{\alpha_{H}-1/2-\eta_{H}}{\alpha_{H}-\eta_{H}}$, and the error is $x^{\alpha_{H}-\lambda(\alpha_{H}-a+1)+\varepsilon}=x^{\vartheta_{\mathrm{m}}+\varepsilon}$. This choice is legitimate if $1\le y\le \sqrt{x}$, that is, if $0\le\lambda\le\frac{1}{2}$. The condition $\lambda\ge 0$ is equivalent to $\eta_{H}\le\alpha_{H}-\frac{1}{2}$ and the condition $\lambda\le\frac{1}{2}$ is equivalent to $\alpha_{H}\le 1+\eta_{H}$, which always holds by (A3).
    \item Finally, equating $x^{\alpha_{H}}y^{a-1-\alpha_{H}}$ with the branch $x^{\eta_{H}}y^{a-\eta_{H}}$ of $\Psi$, we obtain $\lambda=\frac{\alpha_{H}-\eta_{H}}{1+\alpha_{H}-\eta_{H}}$, which is only $\ge\frac{1}{2}$ if $\alpha_{H}\ge 1+\eta_{H}$. By (A3), this only happens if $\eta_{H}=\alpha_{H}-1$, in which case $\lambda=\frac{1}{2}$ and we obtain $\vartheta_{\mathrm{m}}$ again, so that this branch does not contribute anything new.
\end{itemize}
Taking the better of the two choices, the error is $O(x^{\vartheta+\varepsilon})$ with $\vartheta=\min(\vartheta_{\mathrm{p}},\vartheta_{\mathrm{m}})$, where $\vartheta_{\mathrm{m}}$ only intervenes if $\eta_{H}\le\min(\alpha_{H}-\frac{1}{2},a-1)$.

\emph{Main terms.} We have proved that $\sum_{n\le x}a(n)=\mathcal{M}(x)+O(x^{\vartheta+\varepsilon})$ for every $\varepsilon>0$, with $\mathcal{M}(x)$ a finite linear combination of terms $x^{\rho}(\log x)^{k}$. Since $F=Z_{i}H$ has a finite number of poles in $\Re(s)>0$, Lemma \ref{lem:5.7} with $e=\vartheta+\varepsilon$ identifies $\mathcal{M}(x)$ with $\sum_{\Re\rho>\vartheta+\varepsilon}\Res_{s=\rho}(F(s)x^{s}s^{-1})$ up to an error of $O(x^{\vartheta+\varepsilon}(\log x)^{K})$. Since $\varepsilon>0$ is arbitrary, we obtain the statement.
\end{proof}

\begin{remark}\label{rem:5.10}
A special case occurs when $H=Z_{i-1}$, in which case $a-1<\alpha_{H}<a$ and we always obtain $\vartheta=a-3/4$, which is always smaller in order of magnitude than all the main terms coming from the residues. Indeed, if $i\ge 5$, then $\alpha_{H}=a-1/2$, $\theta_{H}=\eta_{H}=a-3/2$, and both $\vartheta_{\mathrm{m}}$ and $\vartheta_{\mathrm{p}}$ give $a-3/4$. On the other hand, if $i=4$, then $H=Z_{3}$, $\alpha_{H}=3/2$, $\theta_{H}=21/32$, $\eta_{H}=1/2$, and the pointwise bound gives $\vartheta_{\mathrm{p}}=75/59$, while $\vartheta_{\mathrm{m}}=5/4=a-3/4<\vartheta_{\mathrm{p}}$. Therefore, comparing with the lower bound $\Omega(x^{a-1})$ obtained in Proposition \ref{prop:5.8}, a gap of $x^{1/4}$ remains. More generally, the same exponent $\vartheta=a-3/4$ is obtained for $H=Z_{i-1}H'$ with $i\ge 5$, where $H'$ is a product of factors $Z_{j}$ with $2\le j\le i-3$ and $\zeta^{2}$. Indeed, applying Theorem~\ref{thm:5.9}(a) or (b) to $Z_{i-1}H'$, with $i-1$ in place of $i$, we see that the coefficients of $H$ have the admissible parameters $\alpha_{H}=a-1/2$ and $\theta_{H}=\eta_{H}=a-3/2$, that is, the same ones as those of $Z_{i-1}$, so the above computation applies verbatim. For example, for $r_{6}\ast r_{5}\ast r_{2}$ we obtain $\vartheta=9/4$.
\end{remark}

\begin{corollary}[Some explicit cases]\label{cor:5.11}
For every $\varepsilon>0$ we have the following asymptotics, where $V_{i}=\pi^{i/2}/\Gamma(i/2+1)$:
\begin{center}\small
\renewcommand{\arraystretch}{1.25}
\begin{tabular}{c|c|c|c|c}
$a(n)$ & Dominant main terms & Error & Lower bound & Section~\ref{sec:4} \\ \hline
$r_{4}\ast r_{2}$ & $V_{4}Z_{2}(2)x^{2}$ & $x(\log x)^{5/3}$ & $\Omega(x)$ & $x^{5/4+\varepsilon}$ \\
$r_{4}\ast d$ & $V_{4}\zeta(2)^{2}x^{2}$ & $x(\log x)^{8/3}$ & $\Omega(x)$ & $x^{5/4+\varepsilon}$ \\
$r_{4}\ast r_{2}\ast d$ & $V_{4}Z_{2}(2)\zeta(2)^{2}x^{2}$ & $x(\log x)^{11/3}$ & $\Omega(x)$ & $x^{4/3+\varepsilon}$ \\
$r_{4}\ast r_{3}$ & $V_{4}Z_{3}(2)x^{2}+\frac{4\pi}{3}Z_{4}(\frac32)x^{\frac32}$ & $x^{5/4+\varepsilon}$ & $\Omega(x)$ & $x^{4/3+\varepsilon}$ \\
$r_{5}\ast r_{2}$, $r_{5}\ast d$ & $V_{5}H(\frac52)x^{5/2}$ & $x^{3/2}$ & $\Omega(x^{3/2})$ & $x^{17/10+\varepsilon}$ \\
$r_{5}\ast r_{3}$ & $V_{5}Z_{3}(\frac52)x^{5/2}$ & $x^{3/2}\log x$ & $\Omega(x^{3/2})$ & $x^{7/4+\varepsilon}$ \\
$r_{5}\ast r_{4}$ & $V_{5}Z_{4}(\frac52)x^{5/2}+V_{4}Z_{5}(2)x^{2}$ & $x^{7/4+\varepsilon}$ & $\Omega(x^{3/2})$ & $x^{19/10+\varepsilon}$ \\
$r_{i}\ast r_{j}\ast\cdots$, $j\le i-3$ & $V_{i}H(\frac i2)x^{i/2}$ & $x^{i/2-1}$ & $\Omega(x^{i/2-1})$ & -
\end{tabular}
\end{center}
Note that $Z_{2}(2)=4\zeta(2)L(2,\chi_{4})=\frac{2\pi^{2}}{3}G$, with $G$ Catalan's constant. In the last column we write the best exponent given by Section~\ref{sec:4}, that is, by Corollary~\ref{cor:4.5}, by \eqref{eq:3.9} together with Theorem~\ref{thm:4.1}, or by Proposition~\ref{prop:4.10} when there are two factors $Z_{i}$ with $i\ge 3$.
\end{corollary}

\begin{proof}
The cases $r_{4}\ast r_{2}$, $r_{4}\ast d$ and $r_{4}\ast r_{2}\ast d$ are Theorem \ref{thm:5.9}(b) with $\alpha_{H}=1=a-1$ and $\kappa_{H}=1,2,3$. The cases $r_{5}\ast r_{2}$, $r_{5}\ast d$ and the last row are part (a), while $r_{5}\ast r_{3}$ is part (b) with $\kappa_{H}=1$. Finally, for $r_{4}\ast r_{3}$ and $r_{5}\ast r_{4}$ we simply apply Remark \ref{rem:5.10}.
\end{proof}

The following lemma shows that the hyperbola method can be iterated when the maximal index $i\ge 4$ appears several times.

\begin{lemma}[Iterating the hyperbola method]\label{lem:5.12}
Let $i\ge 4$, $a=i/2$ and let $g\ge 0$ be an arithmetic function whose Dirichlet series $G(s)$ extends to a meromorphic function on $\C$ with a finite number of poles in $\Re(s)>0$, the one with largest real part being $s=a$. Suppose that $g$ has admissible parameters $(a,a-c,a-c)$ for some $0<c\le 1$, and let $c'=\frac{c}{1+c}$. Then, for every $\varepsilon>0$, we have that:
\[\sum_{n\le x}(r_{i}\ast g)(n)=\sum_{\Re\rho>a-c'}\Res_{s=\rho}\Big(Z_{i}(s)G(s)\frac{x^{s}}{s}\Big)+O\big(x^{a-c'+\varepsilon}\big),\]
where $\rho$ runs over the poles of $Z_{i}G$. Moreover, $r_{i}\ast g$ has admissible parameters $(a,a-c',a-c')$.
\end{lemma}

\begin{proof}
First of all, recall that $r_{i}$ has admissible parameters $(a,a-1,a-1)$ (see the table of Subsection~\ref{sub:5.1}). Now, let $1\le y\le x$ and $L=x/y$. We apply Lemma~\ref{lem:5.6} with $f=r_{i}$ and $g$, so that $\alpha_{f}=\alpha_{g}=a$, $\eta_{f}=a-1$ and $\eta_{g}=a-c$. We bound the sums trivially by means of the pointwise bounds (A1) and (A2). On the one hand, since $x/m\ge 1$ for $m\le y$ and $c>0$,
\[\sum_{m\le y}r_{i}(m)\Big|E_{g}\Big(\frac{x}{m}\Big)\Big|\ll x^{\varepsilon}\sum_{m\le y}m^{a-1}\Big(\frac{x}{m}\Big)^{a-c}=x^{a-c+\varepsilon}\sum_{m\le y}m^{c-1}\ll x^{a-c+\varepsilon}y^{c}.\]
On the other hand, since $g(l)\ll l^{a-1+\varepsilon}$ by (A1),
\[\sum_{l\le L}g(l)\Big|E_{r_{i}}\Big(\frac{x}{l}\Big)\Big|\ll x^{\varepsilon}\sum_{l\le L}l^{a-1}\Big(\frac{x}{l}\Big)^{a-1}\ll x^{a-1+\varepsilon}L.\]
Moreover, $\mathcal{T}_{f}=x^{\eta_{f}}L^{\alpha_{g}-\eta_{f}}=x^{a-1}L$ and $\mathcal{T}_{g}=x^{\eta_{g}}y^{\alpha_{f}-\eta_{g}}=x^{a-c}y^{c}$, while, by (A2),
\[|E_{r_{i}}(y)E_{g}(L)|\ll x^{\varepsilon}y^{a-1}L^{a-c}=x^{a-1+\varepsilon}L^{1-c}\le x^{a-1+\varepsilon}L.\]
Therefore, since $x^{a-1}L=x^{a}y^{-1}$, Lemma~\ref{lem:5.6} gives
\[\sum_{n\le x}(r_{i}\ast g)(n)=\mathcal{M}(x)+O\big(x^{\varepsilon}(x^{a-c}y^{c}+x^{a}y^{-1})\big),\]
where $\mathcal{M}(x)$ is a finite linear combination of functions $x^{\rho}(\log x)^{k}$, with $\rho$ a pole of $Z_{i}$ or of $G$, which does not depend on $y$. Equating the two terms, $y^{1+c}=x^{c}$, so we take $y=x^{c/(1+c)}\in[1,x]$. Then $x^{a-c}y^{c}=x^{a-c+c^{2}/(1+c)}=x^{a-c'}$, so that
\[\sum_{n\le x}(r_{i}\ast g)(n)=\mathcal{M}(x)+O\big(x^{a-c'+\varepsilon}\big).\]

Finally, the Dirichlet series of $r_{i}\ast g$ is $Z_{i}G$, which converges absolutely in $\Re(s)>a$ by (A1) and has a finite number of poles in $\Re(s)>0$. Thus, Lemma~\ref{lem:5.7} with $e=a-c'+\varepsilon\ge 0$ identifies $\mathcal{M}(x)$ with $\sum_{\Re\rho>e}\Res_{s=\rho}(Z_{i}(s)G(s)x^{s}s^{-1})$ up to an error $O(x^{e}(\log x)^{K})$. Since $\varepsilon>0$ is arbitrary and the residues at the poles with $a-c'<\Re\rho\le a-c'+\varepsilon$ are $\ll x^{a-c'+\varepsilon}(\log x)^{K}$, we obtain the formula of the statement.

\emph{Admissible parameters of $r_{i}\ast g$.} First, we have:
\[(r_{i}\ast g)(n)=\sum_{d\mid n}r_{i}(d)g\Big(\frac{n}{d}\Big)\ll\sum_{d\mid n}d^{a-1+\varepsilon}\Big(\frac{n}{d}\Big)^{a-1+\varepsilon}\ll n^{a-1+\varepsilon},\]
so (A1) holds with $\alpha=a$. Next, $E_{r_{i}\ast g}(t)$ is the difference between $\sum_{n\le t}(r_{i}\ast g)(n)$ and the sum of the residues at all the poles with $\Re\rho>0$; by the formula already proved, this is $O(t^{a-c'+\varepsilon})$ plus the residues at the poles with $0<\Re\rho\le a-c'$, which are $\ll t^{a-c'}(\log t)^{K}$. Hence (A2) holds with $\theta=a-c'$ so (A3) also holds with $\eta=a-c'$, which satisfies $\eta\ge a-1$ since $c'\le 1$.
\end{proof}

\begin{corollary}[Case with a repeated maximal index]\label{cor:5.13}
Let $i\ge 4$, $a=i/2$, $B\ge 1$ and $F=Z_{i}^{B}H$, where $H$ is a product of factors $Z_{j}$ with $2\le j\le i-2$ and $\zeta^{2}$ (including the case $H=1$). Then, for every $\varepsilon>0$, we have that:
\[\sum_{n\le x}a(n)=\Res_{s=a}\Big(F(s)\frac{x^{s}}{s}\Big)+O\big(x^{a-\frac{1}{B}+\varepsilon}\big),\]
and the error is $\Omega(x^{a-1})$.
\end{corollary}

\begin{proof}
Let $h$ be the coefficients of $H$, so that $h\ge 0$, $h(1)>0$ and, since every $Z_{j}$ of $H$ satisfies $j\le i-2$, all the poles of $H$ have real part $\le\alpha_{H}\le a-1$. Let $g_{B}$ be the coefficients of $Z_{i}^{B}H$. We will prove by induction on $B$ that $g_{B}$ has admissible parameters $(a,a-\frac{1}{B},a-\frac{1}{B})$ and that the formula of the statement holds.

For $B=1$, by Theorem~\ref{thm:5.9}(a) or (b), we have that $\sum_{n\le x}g_{1}(n)=V_{i}H(a)x^{a}+O(x^{a-1}(\log x)^{K})$ for some $K\ge 0$, and $V_{i}H(a)x^{a}=\Res_{s=a}(Z_{i}(s)H(s)x^{s}s^{-1})$, since the pole at $s=a$ is simple. Moreover, the residues at the poles of $H$ are $\ll x^{a-1}(\log x)^{K}$, so $E_{g_{1}}(x)\ll x^{a-1+\varepsilon}$. Arguing as in the final part of the proof of Lemma~\ref{lem:5.12}, $g_{1}$ satisfies (A1) with $\alpha=a$ and, therefore, it has admissible parameters $(a,a-1,a-1)$.

Let now $B\ge 2$ and suppose that the claim holds for $B-1$. Since $G=Z_{i}^{B-1}H$ is meromorphic on $\C$, has a finite number of poles in $\Re(s)>0$ and its pole of largest real part is $s=a$, we can apply Lemma~\ref{lem:5.12} with $g=g_{B-1}$ and $c=\frac{1}{B-1}$, for which $c'=\frac{1/(B-1)}{1+1/(B-1)}=\frac{1}{B}$. This gives the admissible parameters $(a,a-\frac{1}{B},a-\frac{1}{B})$ for $g_{B}=r_{i}\ast g_{B-1}$ and the formula
\[\sum_{n\le x}g_{B}(n)=\sum_{\Re\rho>a-1/B}\Res_{s=\rho}\Big(F(s)\frac{x^{s}}{s}\Big)+O\big(x^{a-\frac{1}{B}+\varepsilon}\big).\]
Since the poles of $F$ other than $s=a$ are poles of $H$, with real part $\le a-1<a-\frac{1}{B}$, the only pole in the sum is $s=a$, which completes the induction.

Finally, the lower bound follows from Proposition~\ref{prop:5.8} applied with $h'=g_{B-1}$ in the case $B\ge 2$, since $g_{B}=r_{i}\ast g_{B-1}$, $g_{B-1}\ge 0$ and $g_{B-1}(1)=r_{i}(1)^{B-1}h(1)>0$ (for $B=1$ it is already contained in Theorem~\ref{thm:5.9}(a) and (b)).
\end{proof}

\begin{remark}\label{rem:5.14}
For $H=1$, Corollary~\ref{cor:5.13} gives the exponent $a-1/B$ for $Z_{i}^{B}$, which coincides with that of Sankaranarayanan \cite{sankaranarayanan1995} and, for $B=2$, with that of Lü, Wu and Zhai \cite{lu_wu_zhai2012}, while for $B=3,4$ the latter is better (see Remark~\ref{rem:4.7}(iii)). For $H\ne 1$, these cases are not covered by Theorem~\ref{thm:5.9}, since the maximal index appears several times. When $i=4$, this exponent coincides with the one given by Corollary~\ref{cor:4.11}, which has been obtained by a completely different method. More generally, for every $i\ge 4$ and $B\ge 2$, Proposition~\ref{prop:4.10}(c) gives $a-\frac{a-1}{\nu_{F}(1)}$ with $\nu_{F}(1)\ge B(a-1)$, so its exponent is $\ge a-\frac{1}{B}$, with equality if and only if $H$ does not contain factors $Z_{j}$ with $j\ge 3$. Therefore, Corollary~\ref{cor:5.13} is at least as good as Proposition~\ref{prop:4.10}, and strictly better when $H$ contains some factor $Z_{j}$ with $3\le j\le i-2$. Note also that Lemma~\ref{lem:5.12} can be applied with other admissible exponents; for example, starting from $c=3/4$ (Remark~\ref{rem:5.10}), it gives the exponent $a-\frac{3}{3B+1}$ for $Z_{i}^{B}Z_{i-1}H'$ with $i\ge 5$ and $H'$ as in Remark~\ref{rem:5.10}, but in that case the error is larger than the secondary main term $x^{a-1/2}$ coming from the pole of $Z_{i-1}$, so we do not state it.
\end{remark}

\subsection{The cases with every $i_{l}\le 3$}\label{sub:5.4}

We now consider $F=Z_{2}^{a_{2}}\zeta^{2j}Z_{3}^{B}$, with $A=a_{2}+j$. The hyperbola method only contributes something when there is exactly one factor $Z_{3}$. There are two reasons for this (see Remarks \ref{rem:5.18} and \ref{rem:5.19}).

\begin{theorem}\label{thm:5.15}
Let $F=Z_{3}G$, where $G=Z_{2}^{a_{2}}\zeta^{2j}$ with $A=a_{2}+j\ge 1$, and let $g$ be the function corresponding to the coefficients of $G$. Let $\theta_{G}\in[0,1)$ be an admissible exponent for $E_{g}$ and let $\theta_{3}\in[1/2,1)$ be an admissible exponent for $P_{3}$. Then, for every $\varepsilon>0$, we have:
\[\sum_{n\le x}(r_{3}\ast g)(n)=\frac{4\pi}{3}G\Big(\frac32\Big)x^{3/2}+\Res_{s=1}\Big(F(s)\frac{x^{s}}{s}\Big)+O(x^{\vartheta+\varepsilon}),\qquad \vartheta=\max\Big(\frac{3-\theta_{G}}{2(2-\theta_{G})},\ \frac{2-\theta_{3}}{3-2\theta_{3}}\Big).\]
In particular, $\vartheta<1$ always, so that all the main terms are separated from the error for any number of factors $Z_{2}$ and $\zeta^{2}$.
\end{theorem}

\begin{proof}
Again we apply Lemma \ref{lem:5.6} with $f=r_{3}$ ($\alpha_{f}=3/2$, $\theta_{f}=\theta_{3}$, $\eta_{f}=1/2$ by Theorem \ref{thm:5.2}) and $g$ ($\alpha_{g}=1$, $\theta_{g}=\eta_{g}=\theta_{G}$) with $y=x^{\lambda}$, $\lambda=(1-\theta_{G})/(2-\theta_{G})\in(0,1/2]$ and $L=x/y\ge\sqrt{x}$.
First, the sum $\sum_{m\le y}r_{3}(m)E_{g}(x/m)$ is bounded trivially using the pointwise bounds, giving $\ll x^{\theta_{G}+\varepsilon}y^{3/2-\theta_{G}}$. To deal with the sum $\sum_{l\le L}g(l)E_{f}(x/l)$, we split into dyadic intervals $l_{0}<l\le 2l_{0}$. In each block $l_{0}$ we use the minimum of the two bounds of Lemma \ref{lem:5.5}, which here are $x^{\theta_{3}}l_{0}^{1-\theta_{3}}$ and $(1+l_{0}/\sqrt{x})\,x\,l_{0}^{-1/2}$. On the one hand, if $l_{0}\le\sqrt{x}$, the first one increases, the second one decreases, and they coincide at $l_{0}=x^{(1-\theta_{3})/(3/2-\theta_{3})}\le\sqrt{x}$, where the estimate equals $x^{(2-\theta_{3})/(3-2\theta_{3})}$. On the other hand, if $l_{0}>\sqrt{x}$, the second one is $\asymp x^{1/2}l_{0}^{1/2}\ll x^{\theta_{3}}l_{0}^{1-\theta_{3}}$. Therefore, summing over all the blocks, the sum is $\ll x^{\varepsilon}(x^{(2-\theta_{3})/(3-2\theta_{3})}+x^{1/2}L^{1/2})$ and $x^{1/2}L^{1/2}=xy^{-1/2}$.

For the remaining terms we have that $x^{\varepsilon}\mathcal{T}_{f}=x^{1/2+\varepsilon}L^{1/2}=xy^{-1/2}$; $x^{\varepsilon}\mathcal{T}_{g}=x^{\theta_{G}+\varepsilon}y^{3/2-\theta_{G}}$, that is, the same as the first sum; and $|E_{f}(y)E_{g}(L)|\ll x^{\varepsilon}y^{\theta_{3}}L^{\theta_{G}}=x^{\theta_{G}+\varepsilon}y^{\theta_{3}-\theta_{G}}$, which is absorbed into the error $x^{\theta_{G}+\varepsilon}y^{3/2-\theta_{G}}$.

Finally, let us note that, by the choice of $\lambda$, we have $x^{\theta_{G}}y^{3/2-\theta_{G}}=xy^{-1/2}=x^{1-\lambda/2}=x^{(3-\theta_{G})/(2(2-\theta_{G}))}$, so we have obtained that:
\[\sum_{n\le x}(r_{3}\ast g)(n)=\mathcal{M}(x)+O(x^{\frac{3-\theta_{G}}{2(2-\theta_{G})}+\varepsilon})+O(x^{\frac{2-\theta_{3}}{3-2\theta_{3}}+\varepsilon})=\mathcal{M}(x)+O(x^{\vartheta+\varepsilon}).\]
The poles of $F$ are $s=3/2$, which is simple and, since $\Res_{s=3/2}Z_{3}=\pi^{3/2}/\Gamma(3/2)=2\pi$, we have $\Res_{s=3/2}F(s)x^{s}/s=\frac{4\pi}{3}G(3/2)x^{3/2}$; and $s=1$, of order $a_{2}+2j$. Moreover, note that both have real part greater than $\vartheta<1$. Consequently, it suffices to apply Lemma \ref{lem:5.7} to obtain the result.
\end{proof}

\begin{corollary}\label{cor:5.16}
For every $\varepsilon>0$:
\begin{enumerate}
    \item[(i)] $A=1$ ($r_{2}\ast r_{3}$ and $r_{3}\ast d$): with $\theta_{G}=\theta_{2}=131/416$ (Huxley) and $\theta_{3}=21/32$ (Heath-Brown) we obtain $\vartheta=1117/1402\approx0.79672$. With the conjectural exponents $\theta_{2}=1/4$, $\theta_{3}=1/2$ one would obtain $11/14\approx 0.78571$, which is the limit of the method and which, as can be observed, is not far from what we have achieved.
        \item[(ii)] $A\ge 2$: with the exponent $\theta_{G}$ of Corollary~\ref{cor:4.5}(i) we obtain
    \[\vartheta_{A}=\frac{3-\theta_{G}}{2(2-\theta_{G})}=\begin{cases}5/6 & \text{if } A=2,\\ 6/7 & \text{if } A=3,\\ \dfrac{4A+7}{2(2A+5)} & \text{if } A\ge 4,\end{cases}\]
    that is, $5/6$ for $r_{2}\ast r_{3}\ast d$, $r_{2}\ast r_{2}\ast r_{3}$ and $r_{3}\ast d\ast d$, $6/7\approx 0.857$ for the cases with $A=3$, $23/26$ for $A=4$, etc. In all of them the second term of the maximum in Theorem~\ref{thm:5.15} is smaller, since $\frac{2-\theta_{3}}{3-2\theta_{3}}=\frac{43}{54}<\frac{5}{6}$. On the other hand, in Corollary~\ref{cor:4.5}(ii) we obtained, for $B=1$ and $A\ge 2$, $\theta=\frac{3}{2}-\frac{6}{2A+7}$ (or $13/14$ for $Z_{2}Z_{3}\zeta^{2}$ and $\zeta^{4}Z_{3}$), which is $<1$ only for $A=2$ (for which we obtained $21/22$ or $13/14$, both worse than $5/6$) and is $\ge 1$ for $A\ge 3$ (even with Corollary~\ref{cor:4.11}(ii), which gives exactly $1$). Now the main term of order $x$ is always separated from the error term.
\end{enumerate}
\end{corollary}

\begin{remark}[Recent improvements of $\theta_{2}$ and $\theta_{3}$]\label{rem:5.17}
Theorem~\ref{thm:5.15} holds with any admissible exponents $\theta_{G}$ and $\theta_{3}$, so any improvement in the circle, divisor or sphere problems improves Corollary~\ref{cor:5.16}(i). In the recent preprint \cite{li_yang2023}, Li and Yang obtain the exponent $\theta_{2}=0.314483\ldots$ for both the circle and the divisor problems, and in the preprint \cite{bellotti_kerr2026}, Bellotti and Kerr obtain $\theta_{3}=55/84$ for the sphere problem. With these values, the first term of the maximum in Theorem~\ref{thm:5.15} becomes $0.79664\ldots$ and the second one $\frac{113}{142}=0.79577\ldots$, so that the exponent of Corollary~\ref{cor:5.16}(i) becomes $\vartheta=0.79664\ldots$. In the same way, in Theorem~\ref{thm:5.15} and Corollary~\ref{cor:5.16}(ii), for $A\ge 3$ one can use the better exponents for $d_{2A}$ mentioned in Remark~\ref{rem:4.7}(ii) in the cases in which they apply.
\end{remark}

\begin{remark}[The case without factors $r_{3}$]\label{rem:5.18}
If $F=Z_{2}^{a_{2}}\zeta^{2j}$, then all the factors have $\alpha=1$ and the hyperbola method does not improve Theorem~\ref{thm:4.1}. For example, for $f=r_{2}$ and $g$ of degree $2(A-1)$, Lemma \ref{lem:5.5} for the sum $\sum_{l\le L}g(l)E_{f}(x/l)$ gives, in the block $l_{0}<l\le 2l_{0}$, the minimum of $x^{\theta_{2}}l_{0}^{1-\theta_{2}}$ and $x^{3/4}l_{0}^{-1/4}$, which at their crossing point equals $x^{\theta_{2}+(1-\theta_{2})(3/4-\theta_{2})/(5/4-\theta_{2})}\ge x^{5/8}$, since the function is increasing in $\theta_{2}$ and $\theta_{2}\ge 1/4$. This is already worse than the exponent $1/2$ of Corollary~\ref{cor:4.5}(i) for $A=2$ and, for $A\ge 3$, the analysis is analogous. The intuitive reason is that, when all the factors have the same size, the method of mean values of Section~\ref{sec:4} already exploits the mean of $F$ on the critical line $\Re(s)=1/2$, and there is no ``large'' factor whose average over the fibres can be exploited.
\end{remark}

\begin{remark}[Two or more factors $r_{3}$]\label{rem:5.19}
If $B\ge 2$, any splitting $f\ast g$ leaves a factor $r_{3}$ on each side, with $\alpha_{f},\alpha_{g}\ge 3/2$ and $\eta_{f}\ge \alpha_{f}-1\ge 1/2$, so the second bound provided by Lemma \ref{lem:5.5} is $\gg(1+l_{0}/\sqrt{x})\,x\,l_{0}^{\alpha_{g}-3/2}\ge x$ in all the blocks. Thus, the error is always $\gg x$ and, in general, it does not improve Corollary~\ref{cor:4.5}(ii). For example, for $r_{3}\ast r_{3}$ we have $\theta=1$, as Corollary~\ref{cor:4.6} shows. For this reason, in these cases the best exponents that we obtain are those of Corollary~\ref{cor:4.11}, that is, $\frac{3}{2}-\frac{1}{B}$ for every $A\ge 0$ (Subsection~\ref{sub:4.5}). Note also that the inductive argument of Corollary~\ref{cor:5.13} cannot be carried out with $i=3$, since Lemma~\ref{lem:5.12} needs that the error of the problem for $r_{i}$ be $O(x^{a-1+\varepsilon})$, while for $r_{3}$ the best known exponent is $\theta_{3}=\frac{21}{32}>1/2=a-1$.
\end{remark}

\begin{remark}[Lower bounds]\label{rem:5.20}
For $F=Z_{3}G$ as in Theorem \ref{thm:5.15}, Proposition \ref{prop:5.8} only gives $\Omega(x^{1/2})$, far from the errors obtained in Corollary \ref{cor:5.16}. In Lemma \ref{lem:5.6}, the dominant terms are $\sum_{l\le L}g(l)P_{3}(x/l)$ and $\sum_{m\le y}r_{3}(m)E_{g}(x/m)$. In this way, if the signs of $P_{3}(x/l)$ and of $E_{g}(x/m)$ behaved like independent random variables, one would expect an error of $x^{1/2+\varepsilon}$ in all the cases with a single $r_{3}$. This is the conjecture that we leave proposed. It is worth noting that proving something like this may require estimating sums of the form $\sum_{l}g(l)P_{3}(x/l)$ with methods of exponential sums, something that lies beyond the scope of this section, but that we will treat in the future.
\end{remark}

\subsection{Summary}\label{sub:5.5}

\begin{center}\small
\renewcommand{\arraystretch}{1.25}
\begin{tabular}{c|c|c|c}
Case & Section~\ref{sec:4} & Section~\ref{sec:5} & Lower bound \\ \hline
$r_{2}\ast r_{3}$, $r_{3}\ast d$ & $5/6$ & $1117/1402$ & $1/2$ \\
$r_{3}\ast h$, $\deg h=2A\ge4$ & $\frac{13}{14}$, $\frac{21}{22}$; $1$ if $A\ge 3$ & $\frac{3-\theta_{G}}{2(2-\theta_{G})}$ ($\frac56$, $\frac67$, $\frac{4A+7}{2(2A+5)}$ if $A\ge4$) & $1/2$ \\
$r_{3}\ast\cdots\ast r_{3}$ ($B\ge 2$ factors $r_{3}$) $\ast\, h$ & $\frac32-\frac1B$ & no improvement & $1/2$ \\
$r_{4}\ast r_{2}$, $r_{4}\ast d$, $r_{4}\ast r_{2}\ast d,\dots$ & $\ge 5/4$ & $1$ (with logarithms) & $1$ \\
$r_{4}\ast r_{3}$ & $4/3$ & $5/4$ & $1$ \\
$r_{i}\ast r_{j} \ast \cdots (j\le i-3)$, $i\ge 5$ & $\frac i2-\frac{i-1}{i+j-2}$ \textsuperscript{($\ast$)} & $i/2-1$ (\emph{optimal}) & $i/2-1$ \\
$r_{i}\ast r_{i-2}\ast\cdots$, $i\ge 5$ & $\frac i2-\frac{i-2}{2i-6}$ \textsuperscript{($\ast$)} & $i/2-1$ (with logarithms) & $i/2-1$ \\
$r_{i}\ast r_{i-1}$, $i\ge 5$ & $\frac i2-\frac{i-2}{2i-5}$ & $i/2-3/4$ & $i/2-1$
\end{tabular}
\end{center}
\textsuperscript{($\ast$)} Value for $r_{i}\ast r_{j}$ without further factors. If $j\le 2$ (or $r_{j}$ is replaced by $d$), it is obtained by applying Theorem~\ref{thm:4.1} with $g=\frac{i+j-4}{2}$, which follows from \eqref{eq:3.9} by the Cauchy--Schwarz inequality, and equals $\frac i2-\frac{i-1}{i+j-2}$. If $j\ge 3$, Proposition~\ref{prop:4.10}(c) gives the better value $\frac i2-\frac{i-2}{i+j-4}$, which is the one written for $j=i-2$ and $j=i-1$ (and the one that should be read in the row above when $3\le j\le i-3$).

\begin{remark}[Improvements under GRH]\label{rem:5.21}
To finish, let us comment which of the errors obtained in this paper improve if one has the generalized Riemann hypothesis, as we seem to have now. Under GRH, the Lindel\"of hypothesis holds both for $\zeta$ and for $L(s,\chi_{4})$, that is, $\zeta(\sigma+it)\ll |t|^{\varepsilon}$ and $L(\sigma+it,\chi_{4})\ll |t|^{\varepsilon}$ for $\sigma\ge 1/2$, so that $\zeta^{2}$ and $Z_{2}$ are $\ll |t|^{\varepsilon}$ on $\Re(s)\ge 1/2$. Moreover, since $Z_{4}(s)=8(1-4^{1-s})\zeta(s)\zeta(s-1)$ and, by the functional equation of $\zeta$, $|\zeta(-1/2+it)|\asymp |t|\,|\zeta(3/2-it)|\asymp |t|$, we also have $Z_{4}(1/2+it)\ll |t|^{1+\varepsilon}$. More generally, for $1/2\le\sigma\le 1$, the same argument gives $Z_{4}(\sigma+it)\ll|t|^{3/2-\sigma+\varepsilon}$, since $|\zeta(\sigma-1+it)|\asymp|t|^{3/2-\sigma}|\zeta(2-\sigma-it)|$ and $2-\sigma\ge 1$. Introducing these bounds in Theorem~\ref{thm:4.1} on the lines $\Re(s)=\sigma_{0}$ with $1/2\le\sigma_{0}<1$, as in Subsection~\ref{sub:4.5}, that is, taking $\nu_{Z_{2}}=\nu_{\zeta^{2}}=0$, $\nu_{Z_{4}}(\sigma)=\max(0,3/2-\sigma)$ and keeping $\nu_{Z_{3}}(\sigma)=\max(0,3/2-\sigma)$, the factors $\zeta^{2}$ and $Z_{2}$ no longer contribute. Then, arguing as in the proofs of Propositions~\ref{prop:4.4} and \ref{prop:4.10}, we apply the Cauchy--Schwarz inequality with Lemma~\ref{lem:4.9}(a) to two factors $Z_{3}$, which saves a factor $U$ with respect to the pointwise bound, or to $Z_{3}$ and $Z_{4}$, which only saves $U^{1/2}$, since now the pointwise bound of $Z_{4}$ is smaller than its mean square (two factors $Z_{4}$ save nothing), and we bound the rest pointwise. In all cases $\nu(\sigma_{0})\le 1+g$, and $\theta(\sigma_{0})$ turns out to be monotone in $\sigma_{0}$, so the optimum is attained at $\sigma_{0}=1/2$ or as $\sigma_{0}\to 1^{-}$. In the notation and order of Corollary~\ref{cor:4.5}, this gives:
\begin{enumerate}
    \item[(i)] $\theta=1/2$ for every $A\ge 1$. For $F=\zeta^{2A}$ this is the classical fact that the Lindel\"of hypothesis implies $\alpha_{k}\le 1/2$ for every $k$ (see \cite[Chapter~XIII]{titchmarsh1986}).
    \item[(ii)] $\theta=5/6$ if $B=1$ and $\theta=\frac{3}{2}-\frac{1}{B}$ if $B\ge 2$, for every $A\ge 0$. If, in addition, one assumes the Lindel\"of hypothesis for $Z_{3}$ on its critical line $\Re(s)=3/4$, which by the functional equation gives $Z_{3}(1/2+it)\ll |t|^{1/2+\varepsilon}$, then on $\Re(s)=1/2$ one can take $g=B/2$ for every $A\ge 0$ and $B\ge 1$, obtaining $\theta=\frac{3}{2}-\frac{2}{B+2}$, which is better for $B\ge 3$.
    \item[(iii)] $\theta=\frac{5}{4}$ if $C=1$ and $B=0$; $\theta=2-\frac{2}{C+2}$ if $B\le 1$ and $B+C\ge 2$; and $\theta=2-\frac{2}{B+C}$ if $B\ge 2$, all of them for every $A\ge 0$ and $C\ge 1$. The first one is obtained on $\Re(s)=1/2$ with $g=1$, and the other two as $\sigma_{0}\to 1^{-}$, where $1+g=\frac{C+2}{2}$ and $1+g=\frac{B+C}{2}$, respectively (for $B=0$ and $C=2$ both lines give $3/2$).
\end{enumerate}
That is, the parameter $A$ disappears from the exponents and, moreover, the factors $Z_{4}$ benefit from the bound $Z_{4}(\sigma+it)\ll|t|^{3/2-\sigma+\varepsilon}$. Comparing with the unconditional exponents of Section~\ref{sec:4} (Corollaries~\ref{cor:4.5} and \ref{cor:4.11}), the exponent improves in (i) for $A\ge 3$, in (ii) only for $B=1$ and $A\ge 2$ (for $B\ge 2$ it already was $\frac{3}{2}-\frac{1}{B}$), and in (iii) for $A\ge 2$ if $C=1$ and $B=0$, while for $B+C\ge 2$ it improves exactly when $C\ge 3$ if $B=0$, $C\ge 2$ if $B=1$, and for every $C\ge 1$ if $B\ge 2$. For example, we obtain $8/5$ instead of $5/3$ for $Z_{4}^{3}$, $3/2$ instead of $8/5$ for $Z_{3}Z_{4}^{2}$ and $4/3$ instead of $3/2$ for $Z_{3}^{2}Z_{4}$, while for $Z_{4}^{2}$ and $Z_{3}Z_{4}$ (and for any $A$) the exponents $3/2$ and $4/3$ do not change. On the other hand, in the cases with a single factor $Z_{4}$ and without $Z_{3}$ ($C=1$, $B=0$), as well as for $r_{4}\ast r_{3}$, $r_{4}\ast r_{3}\ast d$ and $r_{4}\ast r_{3}\ast r_{2}$, the exponents of Section~\ref{sec:5} (namely, $1$ up to logarithms, $5/4$ and $3089/2388$) are still better, and for $Z_{4}^{2}Z_{2}^{a_{2}}\zeta^{2j}$ Corollary~\ref{cor:5.13} gives the same exponent $3/2$, whereas for $Z_{4}^{C}Z_{2}^{a_{2}}\zeta^{2j}$ with $C\ge 3$ the exponent $2-\frac{2}{C+2}$ is better than the exponent $2-\frac{1}{C}$ of Corollary~\ref{cor:5.13}. Moreover, under GRH part (i) gives the admissible exponents $\theta_{G}=\eta_{G}=1/2$ for every $A\ge 2$, so Theorem~\ref{thm:5.15} gives $\vartheta=\max\big(\frac{5}{6},\frac{43}{54}\big)=\frac{5}{6}$ for every $A\ge 2$, which improves Corollary~\ref{cor:5.16}(ii) for $A\ge 3$. For $A=1$ ($r_{2}\ast r_{3}$ and $r_{3}\ast d$), the bottleneck is the first term of the maximum in Theorem~\ref{thm:5.15}, which only depends on the exponent $\theta_{2}$ of the circle and divisor problems and, as far as we know, GRH does not provide any improvement of it, so Corollary~\ref{cor:5.16}(i) does not change. Neither does Corollary~\ref{cor:5.11}: parts (a) and (b) of Theorem~\ref{thm:5.9} only use the pointwise bounds of Theorem~\ref{thm:5.2}(ii) and are already optimal up to logarithms, while for $r_{4}\ast r_{3}$ the exponent $5/4=\vartheta_{\mathrm{m}}$ only depends on the mean square of $P_{3}$ and $\vartheta_{\mathrm{p}}=1+\frac{1}{5-2\theta_{3}}\ge\frac{5}{4}$ for every $\theta_{3}\ge 1/2$. Finally, the exponents of the truncated formula of Section~\ref{sec:2} (Remark~\ref{rem:2.4}) do not change either, since they come from the trivial bound of the dual sum and only use bounds for $F$ on the lines $\Re(s)=b$ and $\Re(s)=-c$, where the size of $F$ is given by the absolute convergence of the series and by the functional equation, respectively.
\end{remark}

\section*{Acknowledgements}

The author would like to thank his thesis advisor Fernando Chamizo, as well as Adri\'an Ubis and Carlos Cervi\~no, for their help throughout the whole process and for many interesting conversations that led to the content of this paper. The author would also like to thank his family for all their support and trust.

\section*{Declaration of AI use}
During this research, the author used Claude (Anthropic; model Opus 5.5)
for the explicit evaluation of the dual integral in Subsection~\ref{sub:2.6}.
In particular, Claude suggested using H\"ormander's result on the stationary phase
theorem and proved the results of that subsection, building on the
truncated summation formula previously obtained by the author
(Theorem~\ref{thm:2.2}). Claude was also used to search the literature for the
results presented in Subsection~\ref{sub:5.1} and helped with the notation
introduced there. The author has independently verified these arguments
and references and takes full responsibility for the content of the
article.

\bibliographystyle{amsplain}
\bibliography{references}

@book{iwaniec_kowalski2004,
  author    = {Iwaniec, Henryk and Kowalski, Emmanuel},
  title     = {Analytic Number Theory},
  series    = {American Mathematical Society Colloquium Publications},
  volume    = {53},
  publisher = {American Mathematical Society},
  address   = {Providence, RI},
  year      = {2004},
  isbn      = {978-0-8218-3633-0}
}

@article{ingham1926,
  author  = {Ingham, A. E.},
  title   = {Mean-value theorems in the theory of the {R}iemann zeta-function},
  journal = {Proc. London Math. Soc. (2)},
  volume  = {27},
  number  = {1},
  year    = {1926},
  pages   = {273--300},
  doi     = {10.1112/plms/s2-27.1.273}
}

@misc{nist_dlmf,
  title        = {{NIST} Digital Library of Mathematical Functions},
  author       = {{National Institute of Standards and Technology}},
  howpublished = {\url{https://dlmf.nist.gov/16.17}}
}

@book{ivic1985riemann,
  title     = {The {R}iemann Zeta-Function: Theory and Applications},
  author    = {Ivi{\'c}, Aleksandar},
  year      = {1985},
  publisher = {John Wiley \& Sons},
  address   = {New York}
}

@article{huxley2003,
  author  = {Huxley, Martin N.},
  title   = {Exponential sums and lattice points. {III}},
  journal = {Proceedings of the London Mathematical Society (3)},
  volume  = {87},
  number  = {3},
  pages   = {591--609},
  year    = {2003}
}

@article{heath_brown1978,
  author  = {Heath-Brown, D. R.},
  title   = {The twelfth power moment of the {R}iemann zeta-function},
  journal = {The Quarterly Journal of Mathematics. Oxford. Second Series},
  volume  = {29},
  number  = {4},
  pages   = {443--462},
  year    = {1978}
}

@incollection{heath_brown1999,
  author    = {Heath-Brown, D. R.},
  title     = {Lattice points in the sphere},
  booktitle = {Number Theory in Progress, Vol. 2},
  pages     = {883--892},
  publisher = {de Gruyter},
  address   = {Berlin},
  year      = {1999}
}

@article{cramer1922,
  author  = {Cram{\'e}r, Harald},
  title   = {{\"U}ber zwei {S}{\"a}tze des {H}errn {G}. {H}. {H}ardy},
  journal = {Mathematische Zeitschrift},
  volume  = {15},
  number  = {1},
  pages   = {201--210},
  year    = {1922}
}

@article{landau1923,
  author  = {Landau, Edmund},
  title   = {{\"U}ber die {G}itterpunkte in einem {K}reise ({V}ierte {M}itteilung)},
  journal = {Nachrichten von der Gesellschaft der Wissenschaften zu G{\"o}ttingen, Mathematisch-Physikalische Klasse},
  pages   = {58--65},
  year    = {1923}
}

@article{jarnik1931a,
  author  = {Jarn{\'\i}k, Vojt{\v{e}}ch},
  title   = {{\"U}ber die {M}ittelwerts{\"a}tze der {G}itterpunktlehre},
  journal = {Mathematische Zeitschrift},
  volume  = {33},
  number  = {1},
  pages   = {62--84},
  year    = {1931}
}

@article{jarnik1931b,
  author  = {Jarn{\'\i}k, Vojt{\v{e}}ch},
  title   = {{\"U}ber die {M}ittelwerts{\"a}tze der {G}itterpunktlehre. {Z}weite {A}bhandlung},
  journal = {Mathematische Zeitschrift},
  volume  = {33},
  number  = {1},
  pages   = {85--97},
  year    = {1931}
}

@article{jarnik1931c,
  author  = {Jarn{\'\i}k, Vojt{\v{e}}ch},
  title   = {{\"U}ber die {M}ittelwerts{\"a}tze der {G}itterpunktlehre},
  journal = {V{\v{e}}stn{\'\i}k Kr{\'a}lovsk{\'e} {\v{C}}esk{\'e} Spole{\v{c}}nosti Nauk, T{\v{r}}{\'\i}da Matematicko-P{\v{r}}{\'\i}rodov{\v{e}}deck{\'a}},
  year    = {1931},
  note    = {No.~XX, 17 pp.}
}

@article{ramanujan1916,
  author  = {Ramanujan, Srinivasa},
  title   = {Some formulae in the analytic theory of numbers},
  journal = {Messenger of Mathematics},
  volume  = {45},
  pages   = {81--84},
  year    = {1916}
}

@book{titchmarsh1986,
  author    = {Titchmarsh, Edward C.},
  title     = {The Theory of the {R}iemann Zeta-Function},
  edition   = {2},
  note      = {Edited and with a preface by D. R. Heath-Brown},
  publisher = {Oxford University Press},
  address   = {New York},
  year      = {1986},
  isbn      = {978-0-19-853369-6}
}

@article{jarnik1940,
  author  = {Jarn{\'\i}k, Vojt{\v{e}}ch},
  title   = {{\"U}ber die {M}ittelwerts{\"a}tze der {G}itterpunktlehre. {V}. {A}bhandlung},
  journal = {{\v{C}}asopis pro P{\v{e}}stov{\'a}n{\'\i} Matematiky a Fysiky},
  volume  = {69},
  pages   = {148--174},
  year    = {1940}
}

@article{walfisz1924,
  author  = {Walfisz, Arnold},
  title   = {{\"U}ber {G}itterpunkte in mehrdimensionalen {E}llipsoiden},
  journal = {Mathematische Zeitschrift},
  volume  = {19},
  pages   = {300--307},
  year    = {1924}
}

@article{landau1924,
  author  = {Landau, Edmund},
  title   = {{\"U}ber {G}itterpunkte in mehrdimensionalen {E}llipsoiden},
  journal = {Mathematische Zeitschrift},
  volume  = {21},
  pages   = {126--132},
  year    = {1924}
}

@article{walfisz1927,
  author  = {Walfisz, Arnold},
  title   = {Teilerprobleme},
  journal = {Mathematische Zeitschrift},
  volume  = {26},
  pages   = {66--88},
  year    = {1927}
}

@article{walfisz1960,
  author  = {Walfisz, Arnold},
  title   = {{\"U}ber {G}itterpunkte in vierdimensionalen {E}llipsoiden},
  journal = {Mathematische Zeitschrift},
  volume  = {72},
  pages   = {259--278},
  year    = {1959/60},
  doi     = {10.1007/BF01162953}
}

@article{tong1956,
  author  = {Tong, Kwang-Chang},
  title   = {On divisor problems. {III}},
  journal = {Acta Mathematica Sinica},
  volume  = {6},
  pages   = {515--541},
  year    = {1956},
  note    = {In Chinese}
}

@article{katai1965,
  author  = {K{\'a}tai, Imre},
  title   = {The number of lattice points in a circle},
  journal = {Annales Universitatis Scientiarum Budapestinensis de Rolando E{\"o}tv{\"o}s Nominatae, Sectio Mathematica},
  volume  = {8},
  pages   = {39--60},
  year    = {1965}
}

@article{friedlander_iwaniec2005,
  author  = {Friedlander, John B. and Iwaniec, Henryk},
  title   = {Summation formulae for coefficients of {$L$}-functions},
  journal = {Canadian Journal of Mathematics},
  volume  = {57},
  number  = {3},
  pages   = {494--505},
  year    = {2005},
  doi     = {10.4153/CJM-2005-021-5}
}

@book{hormander1990,
  author    = {H{\"o}rmander, Lars},
  title     = {The Analysis of Linear Partial Differential Operators {I}},
  edition   = {2},
  series    = {Grundlehren der mathematischen Wissenschaften},
  volume    = {256},
  publisher = {Springer-Verlag},
  address   = {Berlin},
  year      = {1990}
}

@misc{dlmf_bessel,
  title        = {{NIST} Digital Library of Mathematical Functions, {C}hapter 10: {B}essel Functions},
  author       = {{National Institute of Standards and Technology}},
  howpublished = {\url{https://dlmf.nist.gov/10}}
}

@article{chandrasekharan_narasimhan1962,
  author  = {Chandrasekharan, K. and Narasimhan, Raghavan},
  title   = {Functional equations with multiple gamma factors and the average order of arithmetical functions},
  journal = {Annals of Mathematics (2)},
  volume  = {76},
  number  = {1},
  pages   = {93--136},
  year    = {1962}
}

@article{chandrasekharan_narasimhan1963,
  author  = {Chandrasekharan, K. and Narasimhan, Raghavan},
  title   = {The approximate functional equation for a class of zeta-functions},
  journal = {Mathematische Annalen},
  volume  = {152},
  pages   = {30--64},
  year    = {1963}
}

@misc{lelechenko2018,
  author       = {Lelechenko, Andrew V.},
  title        = {Dirichlet divisor problem on {G}aussian integers},
  howpublished = {Preprint, arXiv:1808.02583},
  year         = {2018}
}

@article{sankaranarayanan1995,
  author  = {Sankaranarayanan, A.},
  title   = {On a divisor problem related to the {E}pstein zeta-function},
  journal = {Archiv der Mathematik},
  volume  = {65},
  number  = {4},
  pages   = {303--309},
  year    = {1995}
}

@article{lu_wu_zhai2012,
  author  = {L{\"u}, Guangshi and Wu, Jie and Zhai, Wenguang},
  title   = {On a divisor problem related to the {E}pstein zeta-function, {IV}},
  journal = {Acta Arithmetica},
  volume  = {154},
  number  = {3},
  pages   = {307--324},
  year    = {2012}
}

@article{sono2013,
  author  = {Sono, Keiju},
  title   = {On the fourth moment of the {E}pstein zeta functions and the related divisor problem},
  journal = {Tokyo Journal of Mathematics},
  volume  = {36},
  number  = {1},
  pages   = {269--287},
  year    = {2013}
}

@misc{li_yang2023,
  author       = {Li, Xiaochun and Yang, Xuerui},
  title        = {An improvement on {G}auss's circle problem and {D}irichlet's divisor problem},
  howpublished = {Preprint, arXiv:2308.14859},
  year         = {2023}
}

@misc{bellotti_kerr2026,
  author       = {Bellotti, Chiara and Kerr, Bryce},
  title        = {On the {G}auss sphere problem},
  howpublished = {Preprint, arXiv:2610.29636},
  year         = {2026}
}

@misc{dlmf_gamma,
  title        = {{NIST} Digital Library of Mathematical Functions, {C}hapter 5: {G}amma Function},
  author       = {{National Institute of Standards and Technology}},
  howpublished = {\url{https://dlmf.nist.gov/5.11}}
}

\end{document}